\RequirePackage{fix-cm}
\RequirePackage{amsthm}
\documentclass[pdflatex,sn-mathphys-num]{sn-jnl}

\usepackage[justification=raggedright,singlelinecheck=true,tableposition=top]{caption} 
\usepackage{graphicx}
\usepackage{subfigure}
\usepackage{epstopdf}
\usepackage{mathtools}

\usepackage{amssymb}

\usepackage{amsmath}
\usepackage{amsfonts}
\usepackage{amsthm}
\usepackage{mathrsfs}
\input{ursfs.fd}
\DeclareFontShape{U}{rsfs}{m}{n}{<->rsfs10}{}
\AtBeginDocument{%
  \let\origsubequations\subequations
  \def\subequations{\origsubequations
    \edef\theHparentequation{\theHsection.\arabic{parentequation}}%
    \def\theHequation{\theHparentequation.\alph{equation}}}%
}

\usepackage{marginnote}
\usepackage{color,soul}
\usepackage{setspace}
\usepackage{multirow}
\usepackage{url}
\usepackage{colortbl} 
\usepackage{bm} 
\usepackage{enumerate}
\usepackage{isomath} 
\usepackage{setspace}
\usepackage{dblfloatfix} 

\usepackage[title]{appendix}%
\usepackage{xcolor}%
\usepackage{textcomp}%
\usepackage{manyfoot}%
\usepackage{booktabs}%
\usepackage{algorithm}%
\usepackage{algorithmicx}%
\usepackage{algpseudocode}%
\usepackage{listings}%

\newcommand{\eref}[1]{(\ref{#1})}
\newcommand{\fref}[1]{Fig.~\ref{#1}}
\newcommand{\tref}[1]{Table~\ref{#1}}
\newcommand{\sref}[1]{Section~\ref{#1}}
\newcommand{\vm}[1]{\bm{#1}} 
\newcommand{\bsym}[1]{\bm{#1}}

\renewcommand{\Re}{{\rm{I\!R}}}
\newcommand{\diffx}{d\vm{x}}
\newcommand{\diffs}{ds}
\newcommand{\transpose}{\mathsf{T}}

\newcommand{\cons}{\mathrm{c}}
\newcommand{\stab}{\mathrm{s}}
\newcommand{\trace}[1]{\mathrm{tr}{\left(#1\right)}}
\newcommand{\smat}[2][ccccccccccccccccccccccccccccccccccccccccccccccccccc]{\left
[\arraycolsep=3.0pt\def\arraystretch{1.2}\begin{array}{#1}#2 \\ \end{array} \right]}

\newcommand{\cmat}[2][ccccccccccccccccccccccccccccccccccccccccccccccccccc]{\left
\{\arraycolsep=0.4pt\def\arraystretch{1.2}\begin{array}{#1}#2 \\ \end{array} \right\}}

\AtBeginDocument{%
\theoremstyle{thmstyleone}%
\theoremstyle{thmstyletwo}%

\theoremstyle{thmstylethree}%
}%

\begin{document}

\title[A node-based uniform strain virtual element method for non-Newtonian Stokes flow simulations]{A node-based uniform strain virtual element method for non-Newtonian Stokes flow simulations}

\author[1]{\fnm{Edgardo} \sur{Olate-Sanzana}}\email{edgardo.olate@ing.uchile.cl}
\author*[1]{\fnm{Alejandro} \sur{Ortiz-Bernardin}}\email{aortizb@uchile.cl}
\author[3]{\fnm{Edoardo} \sur{Artioli}}\email{eartioli@unimore.it}

\affil[1]{\orgdiv{Computational and Applied Mechanics Laboratory, Department of Mechanical Engineering}, 
           \orgname{Universidad de Chile}, 
           \orgaddress{\street{Av. Beauchef 851}, \city{Santiago}, \postcode{8370456}, \country{Chile}}}

\affil[3]{\orgdiv{Dipartimento di Ingegneria ``Enzo Ferrari''}, 
          \orgname{Universit\`a degli Studi di Modena e Reggio Emilia}, 
          \orgaddress{\street{Via Pietro Vivarelli 10}, \city{Modena}, \postcode{41125}, \country{Italy}}}


\abstract{
A node-based uniform strain virtual element method (NVEM) is developed for incompressible
non-Newtonian Stokes flows on general polygonal meshes. Incompressibility is enforced
through a penalty formulation that eliminates the pressure field, resulting in a purely
velocity-based nonlinear system with strain-rate-dependent viscosity. The framework
accommodates a range of standard rheological models, including the Glen--Nye, Norton--Hoff,
and Carreau laws, and incorporates an analytically derived consistent tangent operator
for Newton-type iterations. Projection and stabilization operators are constructed over
nodal patches, leading to a fully node-centered discretization that preserves linear
polynomial consistency. To mitigate volumetric locking in the incompressible limit,
a $D$-recipe stabilization is introduced, derived from the viscous component of the
constitutive matrix. The resulting nonlinear system is solved using a unified solver
framework encompassing standard Newton, Picard, and hybrid Picard--Newton schemes.
Numerical assessments of these algorithms show that the hybrid Picard--Newton scheme,
combined with backtracking, provides the best balance of convergence performance and
computational efficiency. The accuracy, robustness, and versatility of the proposed
formulation are further demonstrated through a suite of benchmarks comprising a manufactured
solution, aluminum billet extrusion, lid-driven cavity flow, and glacier flow over a
frozen bed.
}


\maketitle

\section{Introduction}
\label{sec:intro}

Incompressible flows of fluids whose viscosity depends nonlinearly on the strain
rate, often referred to as non-Newtonian (or generalized) Stokes flows when inertia is
negligible, arise in a broad range of engineering and geophysical applications.
Examples include the creeping flow of glacier ice, described by the Glen--Nye
law~\cite{Glen:1952,Nye:1953}; the viscoplastic flow of metals at high
temperature in hot-forming processes such as extrusion, commonly described by the
Norton--Hoff law~\cite{Temam:1986,Favier:2014,Greco-Filice-Peco-Arroyo:2015,Costa-Belinha-NatalJorge-Rodrigues:2021};
and the flow of pseudoplastic materials such as polymers and polymer-thickened
lubricants, for which Carreau-type laws are widely used~\cite{Carreau:1972}.
The mathematical theory of these problems is well developed for constitutive laws
with a power-law structure, for which existence, uniqueness and a priori
error estimates have been established~\cite{Malek-Rajagopal-Ruzicka:1995,Barrett-Liu:1994,Belenki-Berselli-Diening-Ruzicka:2012,Hirn:2013}.

The numerical solution of generalized Stokes flows poses two main difficulties.
The first is the incompressibility constraint. Mixed velocity--pressure formulations
require inf-sup stable pairs of approximation spaces~\cite{Brezzi:1974,Boffi-Brezzi-Fortin:2013}
or additional pressure stabilization~\cite{Hughes-Franca-Balestre:1986,John:2016}, whereas
velocity-based formulations, in which the pressure is eliminated through a penalty approach,
are attractive for their simplicity and are the classical choice in the flow formulation of
metal forming~\cite{Zienkiewicz-Taylor-Nithiarasu:2014,Demarco-Dvorkin:2001}.
Velocity-based formulations, however, are prone to volumetric locking in the incompressible
limit and must be equipped with a suitable treatment of the volumetric response. Selective
and reduced integration and $B$-bar methods~\cite{Malkus-Hughes:1978,Hughes:1980,Elguedj-Bazilevs-Calo-Hughes:2008,Park-Chi-Paulino:2021},
as well as nodal integration
techniques~\cite{Bonet-Burton:1998,Dohrmann-Heinstein-Jung-Key-Witkowski:2000,Bonet-Marriott-Hassan:2001,Puso-Solberg:2006,Krysl-Zhu:2008,Puso-Chen-Zywicz-Elmer:2008,Broccardo-Micheloni-Krysl:2009,Castellazzi-Krysl:2012,Krysl-Kagey:2012},
are widely employed to this end. The second difficulty is the nonlinear solver.
For strongly shear-thinning fluids the viscosity varies over several orders of
magnitude within the domain~\cite{Bird:1987} and, for power-law-type models, it is unbounded as the strain rate vanishes~\cite{Bercovier-Engelman:1980}. As a consequence, the Newton method, even when equipped with the consistent tangent operator, may converge slowly, stagnate, or diverge~\cite{Gartling-PhanThien:1984,Hirn:2013b,Saramito:2016}. Fixed-point (Picard) iterations, in which the viscosity is evaluated at
the previous iterate, are slower but considerably more robust, and they were the
iteration of choice in early incompressible flow solvers~\cite{Cuvelier-Segal-vanSteenhoven:1986,Codina:1993}. Strategies that combine Picard and Newton iterations have been proposed to retain robustness while recovering fast convergence, for instance in geodynamic applications~\cite{Fraters-Bangerth-Thieulot-Glerum-Spakman:2019,Ferziger-Peric-Street:2020}.

Polygonal and polyhedral discretizations provide additional geometric flexibility
for these problems. The virtual element method
(VEM)~\cite{BeiraoDaVeiga-Brezzi-Cangiani-Manzini-Marini-Russo:2013},
which can be regarded as a generalization of the finite element method to
arbitrary polytopal meshes, has been successfully applied to solid and fluid
mechanics. In the context of incompressible flows, virtual element formulations
have been developed for the Stokes and Navier--Stokes
equations~\cite{BeiraoDaVeiga-Lovadina-Vacca:2018,Gatica-Munar-Sequeira:2018,Chen-Wang:2019,Chernov-Marcati-Mascotto:2021}
and, more recently, for non-Newtonian pseudoplastic Stokes flows~\cite{Antonietti-daVeiga-Botti-Vacca-Verani:2024}.
Related polytopal technologies, such as the hybrid high-order method, have also been
analyzed for creeping flows of non-Newtonian
fluids~\cite{Botti-CastanonQuiroz-DiPietro-Harnist:2021}.

The node-based uniform strain virtual element method (NVEM), a particular instance of
nodal integration applied to the virtual element method, was introduced
in~\cite{Ortiz-Silva-Salinas-Hitschfeld-Luza-Rebolledo:2023} for
compressible and nearly incompressible elasticity and later extended to
elastoplasticity in~\cite{Silva-Ortiz-Artioli:2025}. In these works, the NVEM was
shown to be locking-free in the incompressible limit. Instead of constructing the
projection and stabilization operators element by element, the NVEM builds them over
nodal patches, which yields a fully node-centered discretization compatible with nodally
integrated weak forms and with methods that track state and history-dependent variables
at nodes (particle methods). Because the nodal quantities are derived from the VEM projection,
the method preserves the polynomial consistency and stability of the VEM, which distinguishes
it from nodal integration techniques based on strain smoothing.

In this paper, the NVEM is extended to generalized Stokes flows. Incompressibility
is enforced through a penalty approach with a viscosity-dependent penalty
parameter, which results in a nonlinear velocity-based formulation. Glen--Nye,
Norton--Hoff and Carreau--Yasuda laws are considered. The
consistent tangent operator is derived for Newton iterations, and a
variant of the $D$-recipe stabilization, built from the viscous part of the
constitutive matrix, is adopted to preserve
the locking-free behavior of the method. To address the convergence difficulties
discussed above, the discrete problem is solved with a unified nonlinear solver
that encompasses the Newton method, Picard iterations, and hybrid Picard--Newton schemes.
The formulation is assessed through a convergence study using a manufactured solution
on quadrilateral and general polygonal meshes, alongside three benchmark problems
corresponding to each constitutive law: the extrusion of an aluminum billet through
a square die (Norton--Hoff), the lid-driven cavity flow of a strongly shear-thinning
fluid (Carreau), and the flow of a glacier over a frozen bed (Glen--Nye). These numerical
tests demonstrate that the NVEM is locking-free, convergent, and stable, while delivering
smooth pressure fields.

The remainder of this paper is organized as follows. The governing equations of
the generalized Stokes problem, the constitutive models and the linearized weak
form are presented in \sref{sec:goveqns}. The NVEM formulation is described in
\sref{sec:nvem}, together with the unified nonlinear solver. The numerical assessment
is presented in \sref{sec:numexamples}, and the main conclusions are summarized
in \sref{sec:conclusions}.

\section{Non-Newtonian Stokes flow}
\label{sec:goveqns}

We consider the flow of an incompressible non-Newtonian fluid, where the velocity 
and pressure fields are denoted by $\vm{v}$ and $p$, respectively. The strain rate 
tensor is defined as the symmetric gradient of the velocity field,
\begin{equation}
\label{eqn:strainrate}
\bsym{\varepsilon}=\frac{1}{2}\bigl(\vm{v}\otimes\bsym{\nabla}+\bsym{\nabla}\otimes\vm{v}\bigr).
\end{equation}
The viscosity of the fluid is assumed to depend nonlinearly on the strain rate under isothermal 
conditions and is taken as a function of the invariant $\bsym{\varepsilon}:\bsym{\varepsilon}$.
For brevity, we denote the viscosity
by $\mu(\bsym{\varepsilon})\equiv\mu(\bsym{\varepsilon}:\bsym{\varepsilon})$.
This viscosity will enter the constitutive definition of the Cauchy stress introduced below.

By enforcing incompressibility via a penalty formulation,
\begin{equation}
\label{eqn:incompress}
\bsym{\nabla}\cdot\vm{v} + \frac{p}{\eta} = 0, 
\end{equation}
where $\eta$ is a sufficiently large positive parameter, the pressure can be eliminated as
\begin{equation}
\label{eqn:pressure}
p = -\eta\,\bsym{\nabla}\cdot\vm{v}.
\end{equation}
In the present study, the penalty parameter is taken as
\begin{equation}
\label{eqn:eta}
\eta = \beta\mu(\bsym{\varepsilon}),
\end{equation}
where $\beta$ is a dimensionless scaling factor selected in the range $10^4$--$10^7$, 
consistent with values commonly adopted in penalty formulations reported in 
the literature~\cite{hughes:2000,Demarco-Dvorkin:2001,Zienkiewicz-Taylor-Nithiarasu:2014}.

The Cauchy stress is written in the classical form as $\bsym{\sigma} = -p\,\vm{I} + 2\mu(\bsym{\varepsilon})\bsym{\varepsilon}$, 
where $\vm{I}$ denotes the second-order identity tensor. Substituting the pressure expression given
in~\eref{eqn:pressure} yields the following constitutive relation adopted throughout this work:
\begin{equation}
\label{eqn:stress}
\bsym{\sigma} = \eta\,\bigl(\bsym{\nabla}\cdot\vm{v}\bigr)\vm{I} + 2\mu(\bsym{\varepsilon})\bsym{\varepsilon}.
\end{equation}

\subsection{Strong form}
\label{sec:strongform}
Let an incompressible non-Newtonian fluid occupy an open domain
$\Omega \subset \Re^2$ with boundary $\Gamma$. The outward unit 
normal to $\Gamma$ is denoted by $\vm{n}_{\Gamma}$.
The boundary is decomposed into Dirichlet and Neumann components, 
denoted by $\Gamma_D$ and $\Gamma_N$, respectively, such that
$\Gamma_D\cap\Gamma_N=\emptyset$ and $\Gamma=\Gamma_D\cup\Gamma_N$.
The closure of the domain is $\overline{\Omega}=\Omega\cup\Gamma$.
A point $\vm{x}$ of the fluid is identified with its position vector
emanating from the origin of $\Re^2$.

Using the above definitions, the strong form is posed as follows. Given a body force
per unit volume $\vm{b}(\vm{x}):\Omega\rightarrow\Re^2$,
prescribed velocities $\vm{v}_D(\vm{x}):\Gamma_D\rightarrow \Re^2$,
and a surface force vector $\vm{t}_N(\vm{x}):\Gamma_N\rightarrow \Re^2$,
the steady nonlinear Stokes problem reads: find $\vm{v}(\vm{x}): \overline{\Omega} \rightarrow \Re^2$
such that
\begin{subequations}\label{eq:strongform}
\begin{align}
 -\bsym{\nabla} \cdot \bsym{\sigma} = -\eta\,\bsym{\nabla}\bigl(\bsym{\nabla}\cdot\vm{v}\bigr)
 - 2\bsym{\nabla}\cdot\bigl(\mu(\bsym{\varepsilon})\bsym{\varepsilon(\vm{v})}\bigr)  &= \vm{b}  \quad \mathrm{in}\,\,\Omega, \\
\vm{v} &= \vm{v}_D \quad \mathrm{on}\,\,\Gamma_D, \\ 
\bsym{\sigma} \cdot \vm{n}_{\Gamma} &= \vm{t}_N \quad \mathrm{on}\,\,\Gamma_N.
\end{align}
\end{subequations}

\subsection{Weak form}
\label{sec:weakform}
The Galerkin weak formulation 
of problem~\eref{eq:strongform} reads: find $\vm{v}(\vm{x})\in \mathcal{V}$ 
such that
\begin{equation}\label{eq:weakform}
\begin{split}
a(\vm{v},\vm{w}) = \ell(\vm{w}) \quad &\forall \vm{w}(\vm{x})\in \mathcal{W}, \\
a(\vm{v},\vm{w}) =\int_{\Omega}\eta\,\bigl(\bsym{\nabla}\cdot\vm{v}\bigr)\bigl(\bsym{\nabla}\cdot\vm{w}\bigr)\,\diffx
                 & + \int_{\Omega}2\mu(\bsym{\varepsilon})\,\bsym{\varepsilon}(\vm{v}):\bsym{\varepsilon}(\vm{w})\,\diffx,\\
\ell(\vm{w}) = \int_{\Omega}\vm{b}\cdot\vm{w}\,\diffx &+ \int_{\Gamma_N}\vm{t}_N\cdot\vm{w}\,\diffs,
\end{split}
\end{equation}
where $\mathcal{V}$ denotes the space of trial solutions 
and $\mathcal{W}$ the space of test functions. 

Eq.~\eref{eq:weakform} defines a velocity-based formulation in which the evaluation
of $\bsym{\nabla}\cdot\vm{v}$ must be treated carefully to avoid volumetric locking in
the incompressible limit. To this end, techniques such as $B$-bar
methods~\cite{Hughes:1980,Elguedj-Bazilevs-Calo-Hughes:2008,Park-Chi-Paulino:2021}
and nodal integration~\cite{Bonet-Burton:1998,Dohrmann-Heinstein-Jung-Key-Witkowski:2000,Bonet-Marriott-Hassan:2001,Puso-Solberg:2006,Krysl-Zhu:2008,Puso-Chen-Zywicz-Elmer:2008,Broccardo-Micheloni-Krysl:2009,Castellazzi-Krysl:2012,Krysl-Kagey:2012,Artioli-Castellazzi-Krysl:2014}
are widely employed. In the present work, we adopt an approach belonging to the latter class.

\subsection{Constitutive models}
\label{sec:constitutive}

Three constitutive models that define $\mu(\bsym{\varepsilon})$ for isothermal
non-Newtonian fluids are considered in this work.
\begin{itemize}
\item Glen--Nye model (commonly employed in ice sheet dynamics~\cite{Glen:1952,Nye:1953}): 
  \begin{equation}
   \label{eqn:glen}
   \mu(\bsym{\varepsilon}) = \frac{1}{2}B\left(\frac{1}{2}\bsym{\varepsilon}:\bsym{\varepsilon}\right)^{\frac{1-n}{2n}},
  \end{equation}
  where $B>0$ and $n\ge 1$ are material parameters. 
\item Norton--Hoff model (widely adopted for modeling ``creeping'' behavior in metals under high heat~\cite{Temam:1986,Favier:2014}):
  \begin{equation}
   \label{eqn:norton}
   \mu(\bsym{\varepsilon}) = \mu_0\left(2\,\bsym{\varepsilon}:\bsym{\varepsilon}\right)^{\frac{n-1}{2}},
  \end{equation}
  where $\mu_0>0$ denotes viscosity at zero shear rate, and $0 < n \leq 1$ is a dimensionless parameter.
\item Carreau model (widely adopted for modeling pseudo-plastic materials such as polymers 
and polymer-thickened lubricants~\cite{Carreau:1972}):
  \begin{equation}
   \label{eqn:carreau}
   \mu(\bsym{\varepsilon}) = \mu_\infty + (\mu_0-\mu_\infty)\left(1+  
   \bigl(\lambda\sqrt{2\,\bsym{\varepsilon}:\bsym{\varepsilon}}\bigr)^2\right)^{\frac{n-1}{2}},
  \end{equation}
  where $\mu_0>0$ and $0\leq\mu_\infty<\mu_0$ denote viscosities at zero and infinite 
  shear rates, respectively; $\lambda>0$ is the relaxation time, and $0 < n \leq 1$ (shear-thinning behavior) is a 
  dimensionless parameter.
\end{itemize}

Because the viscosity depends on the scalar invariant $\bsym{\varepsilon}:\bsym{\varepsilon}$, 
the quantity $\frac{\partial\mu}{\partial\bsym{\varepsilon}}$ will be needed in the derivation 
of the consistent tangent operator associated with the linearization of the weak form. For any 
of the constitutive models considered herein, the chain rule yields
\begin{equation}
\label{eqn:dmude}
\frac{\partial\mu}{\partial\bsym{\varepsilon}} = G(\bsym{\varepsilon})\,\bsym{\varepsilon},
\end{equation}
where
\begin{equation}
\label{eqn:gglen}
G(\bsym{\varepsilon}) = \mu(\bsym{\varepsilon})\,\frac{1-n}{n\,[\bsym{\varepsilon}:\bsym{\varepsilon}]}
\quad\textrm{for the Glen--Nye model},
\end{equation}
\begin{equation}
\label{eqn:gnorton}
G(\bsym{\varepsilon}) = \mu(\bsym{\varepsilon})\,\frac{n-1}{[\bsym{\varepsilon}:\bsym{\varepsilon}]}
\quad\textrm{for the Norton--Hoff model, and}
\end{equation}
\begin{equation}
\label{eqn:gcarreau}
G(\bsym{\varepsilon}) = [\mu(\bsym{\varepsilon})-\mu_\infty]\,
\frac{2\lambda^2(n-1)}{\left[1+2\lambda^2\,\bsym{\varepsilon}:\bsym{\varepsilon}\right]}
\quad\textrm{for the Carreau model}.
\end{equation}

\subsection{Linearized weak form}
\label{sec:linweakform}

The linearization of the weak form~\eref{eq:weakform} is required 
to solve for the velocity field $\vm{v}$ iteratively using the 
Newton method. To this end, the weak form is recast in
residual form as
\begin{equation}
\label{eqn:residualform}
\Psi(\vm{v},\vm{w}) = a(\vm{v},\vm{w})-\ell(\vm{w}).
\end{equation}
Considering a trial solution $\vm{v}^*$, a first-order linearization of this residual 
in the direction of an admissible increment $d\vm{v}$ can be obtained as follows:
\begin{equation}
\label{eqn:linearization}
\Psi(\vm{v}^*,\vm{w})+D\Psi(\vm{v}^*,\vm{w})[d\vm{v}]=\vm{0},
\end{equation}
which leads to the usual form of the Newton-Raphson scheme:
\begin{equation}
\label{eqn:nrscheme}
D\Psi(\vm{v}^*,\vm{w})[d\vm{v}]=-\Psi(\vm{v}^*,\vm{w}),
\end{equation}
where $D\Psi(\vm{v}^*,\vm{w})[d\vm{v}]$ is the directional derivative.
The development of this derivative is facilitated by expressing 
the stress~\eref{eqn:stress} in the form
\begin{equation}
\label{eqn:stress2}
\bsym{\sigma} = \vm{\mathcal{C}}:\bsym{\varepsilon},\quad \vm{\mathcal{C}} =
\eta\,\vm{I}\otimes\vm{I}+\mu(\bsym{\varepsilon})\bigl(\vm{\mathcal{I}}+
\widetilde{\vm{\mathcal{I}}}\bigr),\quad \eta=\beta\mu(\bsym{\varepsilon}),
\end{equation}
so that in~\eref{eq:weakform}, 
$a(\vm{v},\vm{w})=\int_{\Omega}\bsym{\sigma}(\bsym{\varepsilon}):\bsym{\varepsilon}(\vm{w})\,\diffx$.
In~\eref{eqn:stress2}, $\vm{I}$ is the second-order identity tensor given by $I_{ij}=\delta_{ij}$,
$\vm{\mathcal{I}}$ is the fourth-order identity tensor with components 
$\mathcal{I}_{ijkl}=\delta_{ik}\delta_{jl}$, and $\widetilde{\vm{\mathcal{I}}}$
is the transposition tensor defined by $\widetilde{\mathcal{I}}_{ijkl}=\delta_{il}\delta_{jk}$.

Finally, the directional derivative of the residual is given by
\begin{equation}
\label{eqn:dirderivative}
D\Psi(\vm{v}^*,\vm{w})[d\vm{v}]=
\int_{\Omega}\left.\frac{\partial\bsym{\sigma}}{\partial\bsym{\varepsilon}}
\right|_{\bsym{\varepsilon}(\vm{v}^*)}:\bsym{\varepsilon}(d\vm{v}):\bsym{\varepsilon}(\vm{w})\,\diffx,
\end{equation}
where the fourth-order tensor $\frac{\partial\bsym{\sigma}}{\partial\bsym{\varepsilon}}$
denotes the consistent tangent modulus and is obtained as
\begin{equation}
\label{eqn:tangenmodulusdef}
\frac{\partial\bsym{\sigma}}{\partial\bsym{\varepsilon}} 
= \vm{\mathcal{C}}:\frac{\partial\bsym{\varepsilon}}{\partial\bsym{\varepsilon}}
+ \frac{\partial\vm{\mathcal{C}}}{\partial\bsym{\varepsilon}}:\bsym{\varepsilon},
\quad \frac{\partial\bsym{\varepsilon}}{\partial\bsym{\varepsilon}} = \vm{\mathcal{I}},
\end{equation}
where 
\begin{equation}
\label{eqn:dcde}
\frac{\partial\vm{\mathcal{C}}}{\partial\bsym{\varepsilon}} =
\bigl[\beta\,\vm{I}\otimes\vm{I}+\vm{\mathcal{I}}+\widetilde{\vm{\mathcal{I}}}\bigr]
\otimes\frac{\partial\mu}{\partial\bsym{\varepsilon}}.
\end{equation}

Substituting~\eref{eqn:dcde} into \eref{eqn:tangenmodulusdef}, and after 
algebraic manipulations, the consistent tangent modulus can be expressed as
\begin{equation}
\label{eqn:tangenmodulus}
\frac{\partial\bsym{\sigma}}{\partial\bsym{\varepsilon}} 
= \vm{\mathcal{C}}+\beta G(\bsym{\varepsilon})\,\trace{\bsym{\varepsilon}}\,\vm{I}\otimes\bsym{\varepsilon}
+2\,G(\bsym{\varepsilon})\,\bsym{\varepsilon}\otimes\bsym{\varepsilon}.
\end{equation}

\section{Node-based uniform strain virtual element method}
\label{sec:nvem}

This section presents the main ingredients of the node-based uniform strain virtual 
element method (NVEM), originally proposed in~\cite{Ortiz-Silva-Salinas-Hitschfeld-Luza-Rebolledo:2023} 
for linear elastostatics and later extended to elastoplasticity in~\cite{Silva-Ortiz-Artioli:2025}. 
Unlike classical element-based VEM formulations, in which projection and stabilization 
operators are constructed at the element level, the proposed approach defines both operators 
over nodal patches, resulting in a fully node-centered discretization compatible with 
nodally integrated weak formulations. Despite this modification, the formulation preserves 
the polynomial consistency and stability properties of standard VEM approaches,
since the nodal quantities are derived from a projection-based VEM framework.
This characteristic distinguishes the present method from nodal integration 
techniques that rely on strain smoothing. 

In Refs.~\cite{Ortiz-Silva-Salinas-Hitschfeld-Luza-Rebolledo:2023,Silva-Ortiz-Artioli:2025}, 
it was shown that the NVEM can perform well in the incompressible limit, a common 
feature of nodally integrated methods, since the number of incompressibility constraints 
is reduced to the number of mesh nodes. This yields the optimal 2:1 
degrees-of-freedom-to-constraints ratio for two-dimensional incompressible problems~\cite{hughes:2000}.

The NVEM formulation proceeds as follows. The computational domain $\Omega$ is partitioned into 
nonoverlapping polygonal elements with an arbitrary number of edges, which may be convex or 
nonconvex. Within the NVEM framework, these elements are treated as first-degree virtual elements. 
The partition, herein referred to as the mesh, is denoted by $\mathcal{T}_h$, 
where $h$ represents the maximum element diameter. 

\begin{figure}[!bth]
\centering
\includegraphics[width=0.5\linewidth]{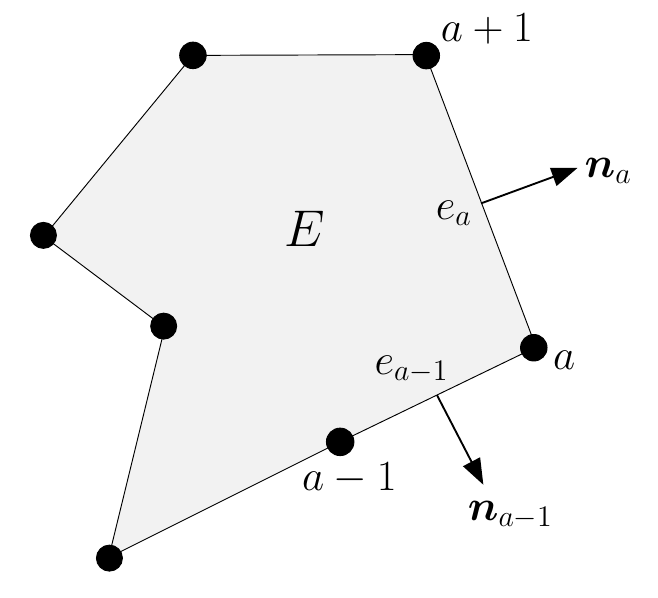}
\caption{Schematic representation of a polygonal element with seven edges ($N_E^V=7$)}
\label{fig:polyelement}
\end{figure}

An element in the mesh is denoted by $E$, its boundary by $\partial E$, and its area by $|E|$. 
The number of nodes (or edges) of element $E$ is denoted by $N_E^V$. The outward unit normal 
vector along the element boundary is indicated by $\vm{n}=[n_1 \quad n_2]^\transpose$.
\fref{fig:polyelement} illustrates a polygonal element with seven edges ($N_E^V=7$).
The edges $e_a$ and $e_{a-1}$, with lengths $|e_a|$ and $|e_{a-1}|$, respectively, 
are incident to node $a$, and $\vm{n}_a$ and $\vm{n}_{a-1}$ denote their outward unit normals.

For each node in the mesh, a nodal patch is constructed to define a representative 
nodal area and a patch-averaged nodal strain, termed the node-based uniform strain. 
These quantities are subsequently employed to construct the nodal stiffness matrix and 
nodal force vector, which are assembled node by node into the global system. These steps 
are elaborated in the following subsections.

\subsection{Nodal patch}
\label{sec:nodalpatch}

The construction of the nodal patch is as follows. For node $I$, the nodal patch, 
denoted by $\mathcal{T}_I$, is formed by the elements connected to that node (see~\fref{fig:nodalpatch}). 

\subsection{Representative nodal area}
\label{sec:nodalvolume}
\begin{figure}[!bth]
\centering
\includegraphics[width=0.5\linewidth]{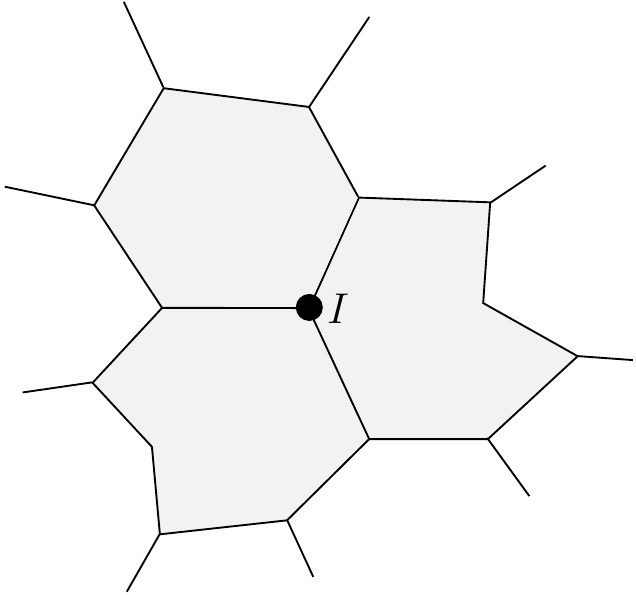}
\caption{Nodal patch $\mathcal{T}_I$ (shaded elements) formed by the virtual elements
that are connected to node $I$}
\label{fig:nodalpatch}
\end{figure}

The area of an element $E \in \mathcal{T}_I$ is uniformly distributed among 
its nodes; namely, each node of this element is assigned
the area $\frac{1}{N_E^V}|E|$. Hence, the area contribution from an 
element $E \in \mathcal{T}_I$ to node $I$ is $\frac{1}{N_E^V}|E|$.
The representative nodal area, denoted by $|I|$, is therefore obtained
by summing the contributions assigned to node $I$ from all the elements
in $\mathcal{T}_I$, as follows:
\begin{equation}\label{eq:nodal_area}
|I|=\sum_{E\in\mathcal{T}_I}\frac{1}{N_E^V}|E|.
\end{equation}
Note that $|I|$ is smaller than the total area of the shaded region shown 
in~\fref{fig:nodalpatch}. 

\subsection{Node-based uniform strain}
\label{sec:nodalstrain}
The nodal strain associated with node $I$ is obtained by averaging the strains 
of the elements belonging to the nodal patch $\mathcal{T}_I$. The strain 
corresponding to an element $E \in \mathcal{T}_I$ is evaluated using the virtual 
element method following the notation in~\cite{Gain-Talischi-Paulino:2014}. 
The virtual element strain formulation is described next.

For virtual elements of degree 1, a projection operator $\Pi$ onto the space of first-order 
polynomials is introduced. Let $[\mathcal{P}(E)]^2$ represents the space of affine polynomials 
over element $E$. The  projection operator $\Pi$ is defined as
\begin{equation}\label{eq:projection_operator}
\Pi: \mathscr{V}_h|_E  \to [\mathcal{P}(E)]^2, \,
\Pi\vm{p}=\vm{p} \quad \forall \vm{p}\in [\mathcal{P}(E)]^2,
\end{equation}
where $\mathscr{V}_h|_E :=\left\{\vm{v}_h(\vm{x}): \vm{v}_h \in \mathcal{V}(E)\right\}$
is the local virtual element space. $\Pi$ is used to decompose the discrete
velocity field $\vm{v}_h$, as follows:
\begin{equation}\label{eq:vem_decomp}
\vm{v}_h=\Pi\vm{v}_h+(\vm{v}_h-\Pi\vm{v}_h),
\end{equation}
where $\Pi\vm{v}_h$ represents the polynomial component and the 
remaining term contains higher-order or nonpolynomial 
contributions. The expression of $\Pi\vm{v}_h$ is obtained from 
the orthogonality condition: $\forall\vm{p}\in [\mathcal{P}(E)]^2$,
\begin{equation}\label{eq:ortho_condition}
a_E(\vm{v}_h-\Pi\vm{v}_h,\vm{p}) = a_E(\vm{p},\vm{w}_h-\Pi\vm{w}_h) = 0, 
\end{equation}
where $a_E(\cdot,\cdot)$ is the bilinear form in~\eref{eq:weakform}
at the element level. Solving~\eref{eq:ortho_condition} 
gives~\cite{Gain-Talischi-Paulino:2014,Ortiz-Russo-Sukumar:2017,Ortiz-Alvarez-Hitschfeld-Russo-Silva-Olate:2019,Silva-Ortiz-Sukumar-Artioli-Hitschfeld:2020}
\begin{equation}\label{eq:operator}
\Pi\vm{v}_h =
\smat{(x_1-\bar{x}_1) & 0 & \frac{(x_2-\bar{x}_2)}{2} & 1 & 0 & \frac{(x_2-\bar{x}_2)}{2}\\
       0 & (x_2-\bar{x}_2) & \frac{(x_1-\bar{x}_1)}{2} & 0 & 1 & \frac{(\bar{x}_1-x_1)}{2}}
\cmat{\widehat{\varepsilon}_{11} \\ \widehat{\varepsilon}_{22} 
       \\ 2\,\widehat{\varepsilon}_{12} \\ \bar{v}_{1} \\ \bar{v}_{2}
       \\ 2\,\widehat{\omega}_{12} },
\end{equation}
where $\bar{x}_1$ and $\bar{x}_2$ are the components of the mean of the values that
the position vector $\vm{x}=\left[x_1 \quad x_2\right]^\transpose$ takes over 
the vertices of the element; i.e.,
\begin{equation}\label{eq:bar_x}
\bar{\vm{x}}=\cmat{\bar{x}_1 \\ \bar{x}_2}=\frac{1}{N_E^V}\sum_{a=1}^{N_E^V}\vm{x(\vm{x}_a)}=\frac{1}{N_E^V}\sum_{a=1}^{N_E^V}\vm{x}_a,
\end{equation}
where $\vm{x}_a=\left[x_{1a} \quad x_{2a}\right]^\transpose$
are the coordinates of node $a$; $\bar{v}_{1}$ and $\bar{v}_{2}$ are the components 
of the mean of the values that the velocity approximation $\vm{v}_h=\left[v_{1h} \quad v_{2h}\right]^\transpose$ 
takes over the vertices of the element; i.e.,
\begin{equation}\label{eq:bar_disp}
\bar{\vm{v}}=\cmat{\bar{v}_{1} \\ \bar{v}_{2}}=\frac{1}{N_E^V}\sum_{a=1}^{N_E^V}\vm{v}_h(\vm{x}_a)=\frac{1}{N_E^V}\sum_{a=1}^{N_E^V}\vm{v}_a,
\end{equation}
where the VEM approximation has been assumed to be interpolatory 
so that we get $\vm{v}_a = \vm{v}_h(\vm{x}_a)$, which represents the nodal degrees of freedom. 
Hence, the quantities $\bar{\vm{x}}$ and $\bar{\vm{v}}$ denote, respectively, 
the centroid of the element and the element mean nodal velocity vector;
the term $\widehat{\omega}_{12}$ is the component of the element average
\begin{equation}\label{eq:avg_skewstrain}
\widehat{\bsym{\omega}}(\vm{v}_h) = \frac{1}{|E|}\int_E \bsym{\omega}(\vm{v}_h)\,\diffx\\
=\frac{1}{2|E|}\int_{\partial E}\left(\vm{v}_h\otimes\vm{n}-\vm{n}\otimes\vm{v}_h\right)\,\diffs,
\end{equation}
where $\bsym{\omega}(\vm{v}_h)$ is the spin tensor;
and finally the terms $\widehat{\varepsilon}_{ij}$ are the components of the element average
\begin{equation}\label{eq:avg_strain}
\widehat{\bsym{\varepsilon}}(\vm{v}_h) = \frac{1}{|E|}\int_E \bsym{\varepsilon}(\vm{v}_h)\,\diffx
= \frac{1}{2|E|}\int_{\partial E}\left(\vm{v}_h\otimes\vm{n}+\vm{n}\otimes\vm{v}_h\right)\,\diffs,
\end{equation}
which is referred to as the virtual element strain. Both $\widehat{\bsym{\omega}}(\vm{v}_h)$ 
and $\widehat{\bsym{\varepsilon}}(\vm{v}_h)$ are constant over the element and are 
exactly computed along the element boundary in terms of the degrees of freedom using 
a trapezoidal rule. This together with~\eref{eq:bar_disp} ensures that the 
projection operator~\eref{eq:operator} is explicitly computable from the degrees 
of freedom without even computing basis functions.

Finally, the nodal strain averaging procedure is performed as follows. 
Since $\widehat{\bsym{\varepsilon}}(\vm{v}_h)$ is constant over the element, each node 
of $E \in \mathcal{T}_I$ is uniformly assigned the 
strain $\frac{1}{N_E^V}\widehat{\bsym{\varepsilon}}(\vm{v}_h)$. The strain 
contribution from $E \in \mathcal{T}_I$ to node $I$ 
is the weighted strain $\frac{|E|}{|I|}\frac{1}{N_E^V}\widehat{\bsym{\varepsilon}}(\vm{v}_h)$.
The nodal strain, denoted by $\bsym{\varepsilon}_I(\vm{v}_h)$, 
is hence obtained by summing the contributions assigned to node $I$ from all the elements
in $\mathcal{T}_I$, as follows:
\begin{equation}\label{eq:nodal_strain}
\bsym{\varepsilon}_I(\vm{v}_h)=
\frac{1}{|I|}\sum_{E\in\mathcal{T}_I}|E|\frac{1}{N_E^V}\widehat{\bsym{\varepsilon}}(\vm{v}_h).
\end{equation}
The nodal strain~\eref{eq:nodal_strain} is known as the \textit{node-based uniform strain},
and can be written in operator form as
\begin{equation}\label{eq:nodal_strain2}
\bsym{\varepsilon}_I(\vm{v}_h)=\pi_I[\,\widehat{\bsym{\varepsilon}}(\vm{v}_h)\,],
\end{equation}
where
\begin{equation}\label{eq:nodal_avg_operator}
\pi_I[\,\cdot\,]=\frac{1}{|I|}\sum_{E\in\mathcal{T}_I}|E|\frac{1}{N_E^V}[\,\cdot\,]_{{}_E}
\end{equation}
is referred to as the nodal averaging operator. In this operator, $[\,\cdot\,]_{{}_E}$ 
denotes evaluation over element $E$ within the nodal patch $\mathcal{T}_I$.

\subsection{Discrete weak form}
\label{sec:discweakform}

Using the VEM approximation~\eref{eq:vem_decomp}, the orthogonality 
condition~\eref{eq:ortho_condition}, and the nodal averaging 
operator~\eref{eq:nodal_avg_operator}, the weak form~\eref{eq:weakform}
is sampled at the mesh nodes resulting in the following global (assembled) discrete weak form:
\begin{equation}\label{eq:nodal_vemweakform_disc}
\begin{split}
\sum_{I\in\mathcal{T}_h} &\biggl[a_I\bigl(\pi_I[\Pi\vm{v}_h],\pi_I[\Pi\vm{w}_h]\bigr)
+ s_I\bigl(\pi_I[\vm{v}_h-\Pi\vm{v}_h],\pi_I[\vm{w}_h-\Pi\vm{w}_h]\bigr) \biggr]\\
&= \sum_{I\in\mathcal{T}_h} \ell_I\bigl(\pi_I[\Pi\vm{w}_h]\bigr).
\end{split}
\end{equation}

Regarding this equation, a few remarks are in order. First, the NVEM retains the standard 
VEM structure, in which the bilinear form is decomposed into a consistency term $a_I(\cdot,\cdot)$ 
and a stability term $s_I(\cdot,\cdot)$. Second, due to the node-centered construction of NVEM,
the operators $a_I$, $s_I$, and $\ell_I$ give rise to local matrices evaluated at mesh nodes, 
herein referred to as nodal matrices. This feature makes NVEM naturally suited for 
particle-type approaches. The following subsection presents the resulting nodal matrices.

\subsection{NVEM nodal stiffness matrix and nodal force vector}
\label{sec:nodstiffness}

For node $I$, the left-hand side of~\eref{eq:nodal_vemweakform_disc} yields
the following algebraic form:
\begin{equation}\label{eq:nvem_nodal_stiff}
a_I \bigl(\pi_I[\Pi\vm{v}_h],\pi_I[\Pi\vm{w}_h]\bigr) 
+ s_I\bigl(\pi_I[\vm{v}_h-\Pi\vm{v}_h],\pi_I[\vm{w}_h-\Pi\vm{w}_h]\bigr) 
= \vm{q}^\transpose \vm{K}_I \vm{d},
\end{equation}
where $\vm{d}$ and $\vm{q}$ are column vectors of nodal velocities 
and nodal values associated with $\vm{w}_h$, respectively; $\vm{K}_I$
is the NVEM nodal stiffness matrix given by
\begin{equation}\label{eq:nvem_nodal_stiff_matrix}
\vm{K}_I = \vm{K}_I^\cons + \vm{K}_I^\stab,\quad
\vm{K}_I^\cons=|I|\,\vm{B}_I^\transpose\,\breve{\vm{C}}\,\vm{B}_I,\quad
\vm{K}_I^\stab = (\vm{I}-\vm{P})_I^\transpose\,\breve{\vm{S}}\,(\vm{I}-\vm{P})_I,
\end{equation}
where $\breve{\vm{C}}$ is the constitutive matrix --- the Voigt notation of
the fourth-order tensor $\vm{\mathcal{C}}$ defined in~\eref{eqn:stress2};
$\breve{\vm{S}}$ is a stability matrix to be discussed later in Section~\ref{sec:equilibrium};
and $\vm{B}_I=\pi_I[\,\vm{B}\,]$ and $(\vm{I}-\vm{P})_I=\pi_I[\,\vm{I}-\vm{P}\,]$,
where $\vm{I}$ is the identity $(2N_E^V \times 2N_E^V)$ matrix.
In~\eref{eq:nvem_nodal_stiff_matrix}, $\breve{\vm{C}}$ and $\breve{\vm{S}}$ depend on the solution through $\mu(\bsym{\varepsilon}_I)$, which requires evaluation at the nodal
strain rate $\bsym{\varepsilon}_I(\vm{v}_h)=\vm{B}_I\vm{d}_I$, where $\vm{d}_I$ is the
solution vector of nodal velocities of the elements that belong to the nodal
patch $\mathcal{T}_I$. The matrices $\vm{B}$ and $\vm{P}$ are defined as
\begin{equation}\label{eq:matrix_B}
\vm{B}=\smat{
\vm{B}_1 & \cdots & \vm{B}_a & \cdots & \vm{B}_{N_E^V}}, \quad
\vm{B}_a = \smat{q_{1a} & 0 \\ 0 & q_{2a} \\ q_{2a} & q_{1a}},
\end{equation}
where $q_{ia}=\frac{1}{|E|}\int_{\partial E}\phi_a(\vm{x})n_i\,\diffs$
and can be exactly computed on the element boundary using a trapezoidal
rule giving the following algebraic expression:
\begin{equation}\label{eq:qia}
q_{ia}=\frac{1}{2|E|}\left(|e_{a-1}| n_{i(a-1)}+|e_a| n_{ia}\right),\quad i=1,2,
\end{equation}
where $n_{ia}$ is the $i$-th component of $\vm{n}_a$, and $|e_a|$ denotes the length of
the edge incident to node $a$ (see \fref{fig:polyelement});
\begin{equation}\label{eq:pimatrix}
\vm{P}=\vm{H}\vm{B}+\vm{G}\vm{R},
\end{equation}
where
\begin{equation}\label{eq:matrix_H}
\vm{H}=\smat{\vm{H}_1 & \cdots & \vm{H}_a & \cdots & \vm{H}_{N_E^V}}^\transpose, \quad
\vm{H}_a = \smat{(x_{1a}-\bar{x}_1) & 0 \\ 0 & (x_{2a}-\bar{x}_2) \\ \frac{1}{2}(x_{2a}-\bar{x}_2) & \frac{1}{2}(x_{1a}-\bar{x}_1)}^\transpose;
\end{equation}
\begin{equation}\label{eq:matrix_G}
\vm{G}=\smat{
\vm{G}_1 & \cdots & \vm{G}_a & \cdots & \vm{G}_{N_E^V}}^\transpose, \quad
\vm{G}_a = \smat{1 & 0 \\ 0 & 1 \\ \frac{1}{2}(x_{2a}-\bar{x}_2) & \frac{1}{2}(\bar{x}_1-x_{1a})}^\transpose;
\end{equation}
and
\begin{equation}\label{eq:matrix_R}
\vm{R}=\smat{
\vm{R}_1 & \cdots & \vm{R}_a & \cdots & \vm{R}_{N_E^V}}, \quad
\vm{R}_a = \smat{\frac{1}{N_E^V} & 0 \\ 0 & \frac{1}{N_E^V} \\ q_{2a} & -q_{1a}}.
\end{equation}

The NVEM nodal force vector is obtained analogously from the right-hand side 
of~\eref{eq:nodal_vemweakform_disc}:
\begin{equation}\label{eq:nvem_nodforce}
 \ell_I\bigl(\pi_I[\Pi\vm{w}_h]\bigr) = \vm{q}^\transpose \vm{f}_I,
\end{equation}
where $\vm{q}$ is the column vector of nodal values associated with $\vm{w}_h$,
and $\vm{f}_I$ is the NVEM nodal force vector associated with 
body and surface forces and is defined as
\begin{equation}\label{eq:nvem_nodal_forcevector}
\vm{f}_I = \vm{f}_I^b + \vm{f}_I^t,\quad
\vm{f}_I^b=|I|\,\vm{N}_I^\transpose\vm{b}_I,\quad
\vm{f}_I^t = |I_\Gamma|\,\vm{N}_{\Gamma,I}^\transpose\vm{t}_{N,I}.
\end{equation}

For computing the nodal body force vector $\vm{f}_I^b$ in~\eref{eq:nvem_nodal_forcevector}, 
$\vm{N}_I=\pi_I[\,\bar{\vm{N}}\,]$ and $\vm{b}_I=\pi_I[\,\widehat{\vm{b}}\,]$,
where
\begin{equation}\label{eq:bar_N}
\bar{\vm{N}} = \smat{\bar{\vm{N}}_1 & \cdots & \bar{\vm{N}}_a & \cdots & \bar{\vm{N}}_{N_E^V}},\quad
\bar{\vm{N}}_a = \smat{\frac{1}{N_E^V} & 0 \\ 0 & \frac{1}{N_E^V}};
\end{equation}
and
\begin{equation}\label{eq:hat_bodyforce}
\widehat{\vm{b}}=\frac{1}{|E|}\int_E\vm{b}\,\diffx.
\end{equation}

For a constant body force, Eq.~\eref{eq:hat_bodyforce} is computed as the average of the
values of the body force at the vertices of $E$. If the body force varies strongly
inside the elements, or is singular at their vertices, Eq.~\eref{eq:hat_bodyforce} is
evaluated by numerical cubature over $E$. For the latter, the polygon is triangulated
and a default Gauss rule of seven points is assigned to the triangles.

Regarding the nodal surface force vector $\vm{f}_I^t$ in~\eref{eq:nvem_nodal_forcevector},
the nodal components are now computed with respect to the one-dimensional domain
on the Neumann boundary; that is, the representative nodal area reduces to a representative
nodal length $|I_\Gamma|=\sum_{e\in\mathcal{T}_I}\frac{1}{2}|e|$, where $e$ is
an element edge located on the Neumann boundary and $|e|$ denotes its length; $\mathcal{T}_I$ now 
represents the set of edges connected to node $I$ on the Neumann boundary.
Using the preceding definitions, the nodal averaging operator on the Neumann boundary 
is defined as
\begin{equation}\label{eq:nodal_avg_operator_neumann}
\pi_{I,\Gamma}[\,\cdot\,]=\frac{1}{|I_\Gamma|}\sum_{e\in\mathcal{T}_I}|e|\frac{1}{2}[\,\cdot\,]_e,
\end{equation}
where $[\,\cdot\,]_e$ denotes evaluation over the edge $e$. The remainder nodal matrices 
are then obtained as $\vm{N}_{\Gamma,I}=\pi_{I,\Gamma}\bigl[\bar{\vm{N}}_\Gamma\bigr]$
and $\vm{t}_{N,I}=\pi_{I,\Gamma}\bigl[\,\widehat{\vm{t}}_{N}\bigr]$, where
\begin{equation}\label{eq:nodal_N_gamma}
\bar{\vm{N}}_\Gamma =
\smat{\frac{1}{2} & 0 & \frac{1}{2} & 0 \\ 0 & \frac{1}{2} & 0 & \frac{1}{2}},
\end{equation}
and
\begin{equation}\label{eq:nodal_traction}
\widehat{\vm{t}}_{N}=\frac{1}{|e|}\int_e\vm{t}_N\,\diffs.
\end{equation}

\subsection{NVEM equilibrium equations}
\label{sec:equilibrium}

Using the NVEM nodal stiffness matrix~\eref{eq:nvem_nodal_stiff_matrix} and NVEM nodal
force vector~\eref{eq:nvem_nodal_forcevector} in the discrete weak
form~\eref{eq:nodal_vemweakform_disc} leads to the following system of nonlinear
equations:
\begin{equation}\label{eq:nlsystem}
\sum_{I\in\mathcal{T}_h} \biggl[|I|\,\vm{B}_I^\transpose\,\breve{\vm{C}}\,\vm{B}_I
+ (\vm{I}-\vm{P})_I^\transpose\,\breve{\vm{S}}\,(\vm{I}-\vm{P})_I\biggr]\vm{d} = \sum_{I\in\mathcal{T}_h} \vm{f}_I,
\end{equation}
where $\breve{\vm{S}}$ is given in~\eref{eq:nvemstab}. The Picard iteration method
operates directly on \eref{eq:nlsystem}. On the other hand, the linearization of this
system leads to the discrete form of the Newton scheme~\eref{eqn:nrscheme},
which is used to compute the equilibrium
state $\vm{d}_{n+1}^{(k)}=\vm{d}_{n+1}^{(k-1)}+\Delta\vm{d}^{(k)}$ 
at time~\footnote{Here, time is introduced solely as a load parameter; the time increment, therefore, 
represents a load step rather than physical time evolution.} 
$t_{n+1}$ with a time increment $\Delta t = t_{n+1}-t_n$. Doing this gives
\begin{equation}\label{eq:nl_equilibrium_nrscheme}
\begin{split}
\sum_{I\in\mathcal{T}_h}&\biggl[|I|\,\vm{B}_I^\transpose\,\breve{\vm{C}}_T\,\vm{B}_I
+ (\vm{I}-\vm{P})_I^\transpose\,\breve{\vm{S}}_T\biggr]_{n+1}^{(k-1)}\Delta\vm{d}^{(k)} \\
&= - \sum_{I\in\mathcal{T}_h} \biggl[|I|\,\vm{B}_I^\transpose\,\breve{\bsym{\sigma}}
+ (\vm{I}-\vm{P})_I^\transpose\,\breve{\vm{S}}\,(\vm{I}-\vm{P})_I\,\vm{d}- \vm{f}_I\biggr]_{n+1}^{(k-1)},
\end{split}
\end{equation}
where $\breve{\vm{C}}_T$, $\breve{\vm{S}}_T$, and $\breve{\bsym{\sigma}}$
are the consistent tangent modulus, the stability tangent matrix (defined
in~\eref{eq:nvemstab_tangent}), and the nonlinear stress, respectively, evaluated
at $\bsym{\varepsilon}_I(\vm{v}_h)$.

Using~\eref{eqn:tangenmodulus}, $\breve{\vm{C}}_T$ can be written as the sum of a penalty
part ($\mathrm{pen}$), which stems from the term $\beta\mu(\bsym{\varepsilon})\,\vm{I}\otimes\vm{I}$
of $\vm{\mathcal{C}}$, and a viscous part ($\mathrm{vis}$), which stems from the term
$\mu(\bsym{\varepsilon})\bigl(\vm{\mathcal{I}}+\widetilde{\vm{\mathcal{I}}}\bigr)$:
\begin{equation}\label{eq:tanmod}
\breve{\vm{C}}_T = 
\left.\frac{\partial\bsym{\sigma}}{\partial\bsym{\varepsilon}}\right|_{\bsym{\varepsilon}_I}
= \breve{\vm{C}}_T^{\mathrm{pen}} + \breve{\vm{C}}_T^{\mathrm{vis}},
\end{equation}
where
\begin{equation}\label{eq:tanmod_pen}
\breve{\vm{C}}_T^{\mathrm{pen}} =
\beta\,\mu(\bsym{\varepsilon}_I)\,[\vm{m}\,\vm{m}^\transpose]
+ \beta\,G(\bsym{\varepsilon}_I)\,[\vm{m}^\transpose\bsym{\varepsilon}_I]
\,\vm{m}\,(\vm{W}\bsym{\varepsilon}_I)^\transpose,
\end{equation}
and
\begin{equation}\label{eq:tanmod_vis}
\breve{\vm{C}}_T^{\mathrm{vis}} =
\mu(\bsym{\varepsilon}_I)\vm{I}_0 
+ G(\bsym{\varepsilon}_I)\,(\vm{I}_0\bsym{\varepsilon}_I)
\,(\vm{W}\bsym{\varepsilon}_I)^\transpose.
\end{equation}
The matrices $\vm{m}$, $\vm{I}_0$ and $\vm{W}$ are given, respectively, by
\begin{equation}\label{eq:mtxm}
\vm{m} =
\smat{1 & 1 & 0}^\transpose,
\end{equation}
and
\begin{equation}\label{eq:mtxI0}
\vm{I}_0 =
\smat{2 & 0 & 0 \\ 0 & 2 & 0 \\ 0 & 0 & 1},
\end{equation}
and
\begin{equation}\label{eq:mtxW}
\vm{W} =
\smat{1 & 0 & 0 \\ 0 & 1 & 0 \\ 0 & 0 & \tfrac{1}{2}}.
\end{equation}
Since $\bsym{\varepsilon}_I=[\varepsilon_{11}\quad\varepsilon_{22}\quad 2\varepsilon_{12}]^\transpose$
contains the engineering shear strain rate, the invariant of the constitutive models is
$\bsym{\varepsilon}:\bsym{\varepsilon}=\bsym{\varepsilon}_I^\transpose\vm{W}\bsym{\varepsilon}_I$,
and~\eref{eqn:dmude} reads $\partial\mu/\partial\bsym{\varepsilon}_I = G(\bsym{\varepsilon}_I)\,\vm{W}\bsym{\varepsilon}_I$.

Using~\eref{eqn:stress}, $\breve{\bsym{\sigma}}$ is written as
\begin{equation}
\label{eqn:stresssolution}
\breve{\bsym{\sigma}} = \bsym{\sigma}(\bsym{\varepsilon}_I) =
\Bigl[\beta\,\mu(\bsym{\varepsilon}_I)\,[\vm{m}\,\vm{m}^\transpose]
+\mu(\bsym{\varepsilon}_I)\vm{I}_0\Bigr]\vm{B}_I\vm{d}_I.
\end{equation}

The selection of the stability matrix $\breve{\vm{S}}$ is a critical aspect of
the NVEM formulation. The generalized Stokes problem considered herein corresponds 
to an incompressible fluid. Although nodal integration is well suited for incompressible 
formulations~\cite{Puso-Chen-Zywicz-Elmer:2008}, stabilization may introduce excessive 
stiffness and degrade locking-free performance. This behavior originates from 
the stabilization contribution associated with incompressible modes. 
Previous studies~\cite{Puso-Solberg:2006,Puso-Chen-Zywicz-Elmer:2008} proposed increasing 
the compressibility of this component. In the present work, a different strategy is 
adopted: a variant of the $D$-recipe stabilization
technique~\cite{BeiraoDaVeiga-Dassi-Russo:2017,Mascotto:2018} that is built from the
viscous part $\mu(\bsym{\varepsilon}_I)\vm{I}_0$ of the constitutive matrix.
Hence, the stability matrix used is the following diagonal matrix:
\begin{equation}\label{eq:nvemstab}
\bigl(\breve{\vm{S}}\bigr)_{i,i}=
\max{\left(\kappa\,\mu_{\mathrm{ref}},\,\mu(\bsym{\varepsilon}_I)\,a_i\right)},\quad
a_i=\Bigl[|I|\,\vm{B}_I^\transpose\,\vm{I}_0\,\vm{B}_I\Bigr]_{i,i},
\end{equation}
where $\mu_{\mathrm{ref}}$ is a reference viscosity of the fluid and $\kappa=0.01$.
We take $\mu_{\mathrm{ref}}=\mu_0$ for the Norton--Hoff and Carreau models, and $\mu_{\mathrm{ref}}=B/2$ for the Glen--Nye model.
For the power-law models, $\mu_{\mathrm{ref}}$ has units of viscosity only when the power
index is one, so $\kappa\,\mu_{\mathrm{ref}}$ is a lower bound expressed in the unit
system of the problem. Since $\breve{\vm{S}}$ depends on the solution
through $\mu(\bsym{\varepsilon}_I)$, its contribution to the tangent
in~\eref{eq:nl_equilibrium_nrscheme} is the derivative of
$\breve{\vm{S}}\,(\vm{I}-\vm{P})_I\,\vm{d}_I$ with respect to $\vm{d}_I$:
\begin{equation}\label{eq:nvemstab_tangent}
\breve{\vm{S}}_T=\breve{\vm{S}}\,(\vm{I}-\vm{P})_I
+\bigl(\hat{\vm{a}}\circ\vm{z}\bigr)\,G(\bsym{\varepsilon}_I)\,(\vm{W}\bsym{\varepsilon}_I)^\transpose\vm{B}_I,
\quad \vm{z}=(\vm{I}-\vm{P})_I\,\vm{d}_I,
\end{equation}
where $\circ$ denotes the entrywise product, and $\hat{\vm{a}}$ is the vector with entries
$\hat a_i=a_i$ when the second argument of the maximum in~\eref{eq:nvemstab} is the larger
one, so that $(\breve{\vm{S}})_{i,i}=\mu(\bsym{\varepsilon}_I)\,a_i$ varies with the
solution, and $\hat a_i=0$ when the lower bound $\kappa\,\mu_{\mathrm{ref}}$ is active,
so that $(\breve{\vm{S}})_{i,i}$ is constant.

The nonlinear system is solved with the hybrid Picard--Newton scheme of
Algorithm~\ref{alg:hybrid-picard-nr} (notation in \tref{tab:notation}). Each load step
starts with Picard iterations, which converge from a poor initial guess but only
linearly, and switches automatically to Newton iterations, which converge
quadratically near the solution: the switch takes place as soon as the relative residual
$e_R$ falls below $\mathrm{tol}_R^{\mathrm{NR}} = f_{\mathrm{NR}}\,\mathrm{tol}_R$, and the
Newton iterations start from that Picard iterate. If the Newton
iterations stop making progress ($n_{\mathrm{bad}}^{\max}$ consecutive iterations without
reducing the lowest residual of the stage by the factor $\rho$), the scheme returns to
Picard iterations, and the next switch requires a residual ten times lower than the one
at which the failed Newton stage began. A load step that converges in the
Picard stage hands over to Newton iterations at the next load step. The
Newton increment may be scaled by a step-control/line-search; without
it, $\tau=1$. With $f_{\mathrm{NR}}=0$ the switch condition is never met, and
Algorithm~\ref{alg:hybrid-picard-nr} reduces to Picard iterations --- this is how the Picard
solutions in Section~\ref{sec:numexamples} are computed.

In the numerical campaign that we pursue in the next section, the parameters of
the unified solver are set as follows. The tolerance on the displacement increment
is set to $\text{tol}_U = 10^{-3}$, while the residual tolerance is defined as
$\text{tol}_R = \text{tol}_R^\text{nom}\sqrt{\beta / 10^4}$ with a
nominal residual tolerance of $\text{tol}_R^\text{nom} = 10^{-6}$. This choice is
motivated by practical observations during the numerical campaign: problems with a larger
penalty coefficient, typically $\beta > 10^4$ ($\beta = 10^4$ and $10^6$ are used
in the examples), can exhibit residual stagnation around $10^{-6}$ even when the
displacement increment has already reached machine precision.
Consequently, for $\beta = 10^6$ we obtain $\text{tol}_R = 10^{-5}$, and
for $\beta = 10^4$ we obtain $\text{tol}_R = 10^{-6}$. The switching factor from
Picard iterations to the Newton stage is calculated as
$f_{\mathrm{NR}} = \mathrm{tol}_R^{\mathrm{NR}}/\mathrm{tol}_R$, where we
define $\mathrm{tol}_R^{\mathrm{NR}} = 10^{-2}$, which means that the switch
occurs when the residual error falls below $10^{-2}$. The remainder parameters
are $n_{\mathrm{bad}}^{\max}=3$ and $\rho=0.9$.

\begin{table*}[!t]
\centering
\small
\caption{Notation used in Algorithm~\ref{alg:hybrid-picard-nr}}
\label{tab:notation}
\begin{tabular}{@{}l p{0.80\linewidth}@{}}
\toprule
Symbol & Description \\
\midrule
$n_{\mathrm{steps}}$, $\lambda$ & Number of load steps, and load factor $\lambda = step/n_{\mathrm{steps}}$ \\
$\bar{\mathbf u}_{D}$ & Prescribed Dirichlet values \\
$\mathbf f_{\mathrm{ext}}$ & External (Neumann) force vector at the load factor $\lambda$ \\
$\mathbf u$, $\Delta\mathbf u$ & Global solution vector and its last increment \\
$\mathbf K$ & Picard secant matrix $\mathbf K_P(\mathbf u)$ or Newton consistent tangent $\mathbf K_T(\mathbf u)$, depending on the stage \\
$\mathbf R$ & Residual (out-of-balance force) vector $\mathbf f_{\mathrm{ext}} + \mathbf f_b - \mathbf f_{\mathrm{int}}(\mathbf u)$, before the Dirichlet conditions are enforced \\
$(\cdot)_f$, $(\cdot)_d$ & Restriction to the free and to the Dirichlet degrees of freedom \\
$e_R$, $e_U$ & Relative residual $\|\mathbf R_f\|/\|\mathbf R_d\|$ and relative increment $\|\Delta\mathbf u_f\|/\|\mathbf u_f\|$ \\
$\mathrm{tol}_R$, $\mathrm{tol}_U$ & Convergence tolerances on $e_R$ and $e_U$ \\
$\mathrm{maxIter}$, $nit$ & Maximum number of iterations (linear solves) per load step, and iteration counter \\
$newton$ & Stage flag: \textsc{False} in the Picard stage, \textsc{True} in the Newton stage \\
$f_{\mathrm{NR}}$, $\mathrm{tol}_R^{\mathrm{NR}}$ & Switching factor, and residual below which the Picard stage switches to Newton \\
$e_R^{0}$, $e_R^{\mathrm{best}}$ & Relative residual at the start of the current Newton stage, and the lowest one reached in it \\
$n_{\mathrm{bad}}$, $n_{\mathrm{bad}}^{\max}$, $\rho$ & Consecutive Newton iterations with $e_R > \rho\, e_R^{\mathrm{best}}$, the number of them that sends the scheme back to Picard, and the required reduction factor \\
$\tau$ & Step length of the Newton increment \\
$\mathcal I_{\mathrm{pre}}$, $\mathcal I_{\mathrm{cur}}$ & Internal variables at the previous and current load step \\
\bottomrule
\end{tabular}
\end{table*}

\begin{algorithm*}[!t]
\caption{Hybrid Picard--Newton solver for non-Newtonian Stokes flow}
\label{alg:hybrid-picard-nr}
\begin{algorithmic}[1]
\Require $\bar{\mathbf u}_{D}$; $n_{\mathrm{steps}}$; $\mathrm{tol}_{R}$, $\mathrm{tol}_{U}$;
  $\mathrm{maxIter}$; $f_{\mathrm{NR}}$, $n_{\mathrm{bad}}^{\max}$, $\rho$
\Ensure Solution $\mathbf u$ at every load step
\State Initialize $(\mathcal I_{\mathrm{pre}}, \mathcal I_{\mathrm{cur}})$; \ $\mathbf u \gets \mathbf 0$; \ $newton \gets \Call{False}{}$
\For{$step = 1, \dots, n_{\mathrm{steps}}$}
  \State $\lambda \gets step/n_{\mathrm{steps}}$; \ $\mathbf f_{\mathrm{ext}} \gets \Call{ApplyNeumannBC}{\lambda}$
  \State $nit \gets 0$; \ $converged \gets \Call{False}{}$; \ $\mathrm{tol}_R^{\mathrm{NR}} \gets f_{\mathrm{NR}}\,\mathrm{tol}_R$;
         \ $e_R^{0}, e_R^{\mathrm{best}} \gets \infty$; \ $n_{\mathrm{bad}} \gets 0$
  \Loop
    \If{$newton$}
      \State $(\mathbf K_T, \mathbf R, \mathcal I_{\mathrm{cur}}) \gets \Call{AssembleTangent}{\mathbf u, \mathcal I_{\mathrm{pre}}, \lambda}$; \ $\mathbf K \gets \mathbf K_T$
    \Else
      \State $(\mathbf K_P, \mathbf R, \mathcal I_{\mathrm{cur}}) \gets \Call{AssembleSecant}{\mathbf u, \mathcal I_{\mathrm{pre}}, \lambda}$; \ $\mathbf K \gets \mathbf K_P$
    \EndIf
    \If{$nit > 0$} \Comment{check the iterate $\mathbf u$}
      \State $e_R \gets \|\mathbf R_f\|/\|\mathbf R_d\|$; \ $e_U \gets \|\Delta\mathbf u_f\|/\|\mathbf u_f\|$
      \If{$e_R < \mathrm{tol}_R$ \textbf{and} $e_U < \mathrm{tol}_U$}
        \State $converged \gets \Call{True}{}$; \ \textbf{break}
      \EndIf
      \If{\textbf{not} $newton$ \textbf{and} $e_R < \mathrm{tol}_R^{\mathrm{NR}}$} \Comment{Picard $\to$ Newton}
        \State $newton \gets \Call{True}{}$; \ $e_R^{0}, e_R^{\mathrm{best}} \gets e_R$; \ $n_{\mathrm{bad}} \gets 0$; \ \textbf{continue}
      \EndIf
      \If{$newton$}
        \State \textbf{if} $e_R^{0} = \infty$ \textbf{then} $e_R^{0} \gets e_R$ \Comment{stage started with the load step}
        \If{$\mathbf u$ comes from a Newton update}
          \State $n_{\mathrm{bad}} \gets n_{\mathrm{bad}} + 1$ \textbf{if} $e_R > \rho\, e_R^{\mathrm{best}}$, \textbf{else} $n_{\mathrm{bad}} \gets 0$
        \EndIf
        \State $e_R^{\mathrm{best}} \gets \min(e_R^{\mathrm{best}}, e_R)$
        \If{$n_{\mathrm{bad}} \geq n_{\mathrm{bad}}^{\max}$} \Comment{Newton $\to$ Picard}
          \State $\mathrm{tol}_R^{\mathrm{NR}} \gets 0.1\, e_R^{0}$; \ $newton \gets \Call{False}{}$
          \State $e_R^{0}, e_R^{\mathrm{best}} \gets \infty$; \ $n_{\mathrm{bad}} \gets 0$; \ \textbf{continue}
        \EndIf
      \EndIf
    \EndIf
    \State \textbf{if} $nit = \mathrm{maxIter}$ \textbf{then break}
    \State Enforce the Dirichlet conditions on $(\mathbf K, \mathbf R)$: $\mathbf R_d \gets \lambda\bar{\mathbf u}_D - \mathbf u_d$
    \State $nit \gets nit + 1$; \ Solve $\mathbf K\,\Delta\mathbf u = \mathbf R$
    \State $\tau \gets \Call{LineSearch}{\mathbf u, \Delta\mathbf u, \lambda}$ \textbf{if} $newton$, \textbf{else} $\tau \gets 1$
    \State $\Delta\mathbf u \gets \tau\,\Delta\mathbf u$; \ $\mathbf u \gets \mathbf u + \Delta\mathbf u$
  \EndLoop
  \State $newton \gets \Call{True}{}$ \textbf{if} $converged$ \textbf{and} $f_{\mathrm{NR}} > 0$ \Comment{next step: Newton}
  \State $\mathcal I_{\mathrm{pre}} \gets \mathcal I_{\mathrm{cur}}$
\EndFor
\end{algorithmic}
\end{algorithm*}

\section{Numerical examples}
\label{sec:numexamples}
\label{sec:numexp}

Four examples are presented: a convergence study with a manufactured solution
(Section~\ref{sec:convergence}), the extrusion of an aluminum billet
(Section~\ref{sec:extrusion}), the lid-driven cavity flow of a shear-thinning
fluid (Section~\ref{sec:cavity}) and the flow of a glacier over a frozen bed
(Section~\ref{sec:glacier}). The first one assesses the
accuracy of the NVEM against an exact solution. The extrusion and the cavity are
deliberately severe, since the strongly
shear-thinning viscosity makes the nonlinear problem hard to solve, rather than
meant to showcase accuracy under favorable conditions; the glacier is a physical
problem that is adequate for the Glen--Nye constitutive model. The NVEM is
compared with the 9-node $B$-bar quadrilateral finite element
(FEM Q9 $B$-bar)~\cite{Simo-Hughes:1998}, which serves as the reference
discretization throughout this work. The examples have two purposes: to assess the
accuracy of the NVEM, through the convergence study (Section~\ref{sec:convergence}),
and through the comparison of the delivered velocity and pressure fields against those of the reference element (Sections~\ref{sec:extrusion}, \ref{sec:cavity}
and~\ref{sec:glacier}); and to compare the nonlinear solvers
(Section~\ref{sec:solver-comparison}), which demonstrates the benefit of the hybrid
Picard--Newton strategy of Algorithm~\ref{alg:hybrid-picard-nr}.

Regarding the penalty coefficient $\beta$ in~\eref{eqn:eta}, which is taken within the range
$10^4$--$10^7$, a default value of $\beta=10^6$ is used unless otherwise stated.
All examples are executed in a single load step to prevent load incrementation from
masking the behavior of the nonlinear solver. Iteration counts for the
examples are reported in Section~\ref{sec:solver-comparison}, where a comprehensive comparison
among the solvers is documented.

\subsection{Convergence study with a manufactured solution}
\label{sec:convergence}

We first assess the accuracy of the NVEM and its convergence rates against an exact
solution. We consider Test~1 of Antonietti et al.~\cite{Antonietti-daVeiga-Botti-Vacca-Verani:2024},
a smooth solution of the incompressible problem on the unit square $\Omega=(0,1)^2$:
\begin{equation}
\label{eqn:manufactured}
\vm{v}=\begin{bmatrix}
\sin\bigl(\tfrac{\pi}{2}x_1\bigr)\cos\bigl(\tfrac{\pi}{2}x_2\bigr)\\[2pt]
-\cos\bigl(\tfrac{\pi}{2}x_1\bigr)\sin\bigl(\tfrac{\pi}{2}x_2\bigr)
\end{bmatrix},\qquad
p=-\sin\bigl(\tfrac{\pi}{2}x_1\bigr)\sin\bigl(\tfrac{\pi}{2}x_2\bigr)+\frac{4}{\pi^2}.
\end{equation}
The velocity is divergence free and the pressure has zero mean. The velocity is
prescribed on the whole boundary, and the body force used is obtained by evaluating
$\vm{b}=-\bsym{\nabla}\cdot\bigl(2\mu(\bsym{\varepsilon})\bsym{\varepsilon}(\vm{v})\bigr)+\bsym{\nabla}p$
at the exact solution~\eref{eqn:manufactured}.

In this example, a more convenient mathematical convention for the constitutive equation
is adopted: a Carreau--Yasuda law in which the rheological power index $n$ is converted to a
power index $r$ by means of $r=n+1$. The viscosity then becomes
\begin{equation}
\label{eqn:carreau-yasuda}
\mu(\bsym{\varepsilon}) = \mu_0\Bigl(\delta^m +
\left(\sqrt{\bsym{\varepsilon}:\bsym{\varepsilon}}\right)^m\Bigr)^{\frac{r-2}{m}},
\end{equation}
where $r>0$, $m\geq 1$ and $\delta\geq 0$. This definition is widely adopted in
mathematical analysis (for instance, see~\cite{Malek-Rajagopal-Ruzicka:1995,Hirn:2013,Antonietti-daVeiga-Botti-Vacca-Verani:2024})
because it leads to a weak form that resembles the $p$-Laplacian, for which the
mathematical analysis, such as existence, coercivity, and monotonicity, is written in
terms of the index $p$ ($r$ is adopted herein to avoid confussion with the pressure).
The material parameters used are $\mu_0=1/2$ and $m=1$, so that the deviatoric stress is
$\bigl(\delta+\sqrt{\bsym{\varepsilon}:\bsym{\varepsilon}}\bigr)^{r-2}\bsym{\varepsilon}$,
which is the model used in Ref.~\cite{Antonietti-daVeiga-Botti-Vacca-Verani:2024}. The results are
obtained for $r=2$ (Newtonian fluid), $r=1.5$ and $r=1.25$, and for two values of the
degeneracy parameter: $\delta=1$, for which the viscosity varies little and the problem is
smooth, and $\delta=0$, which gives a power law whose viscosity is unbounded where the strain
rate vanishes (for $r=2$ the viscosity is constant and both values of $\delta$ give the same
problem).

\begin{figure}[!bth]
\centering
\subfigure[Quads: $8\times8$ quadrilaterals]
{\includegraphics[width=0.32\linewidth]{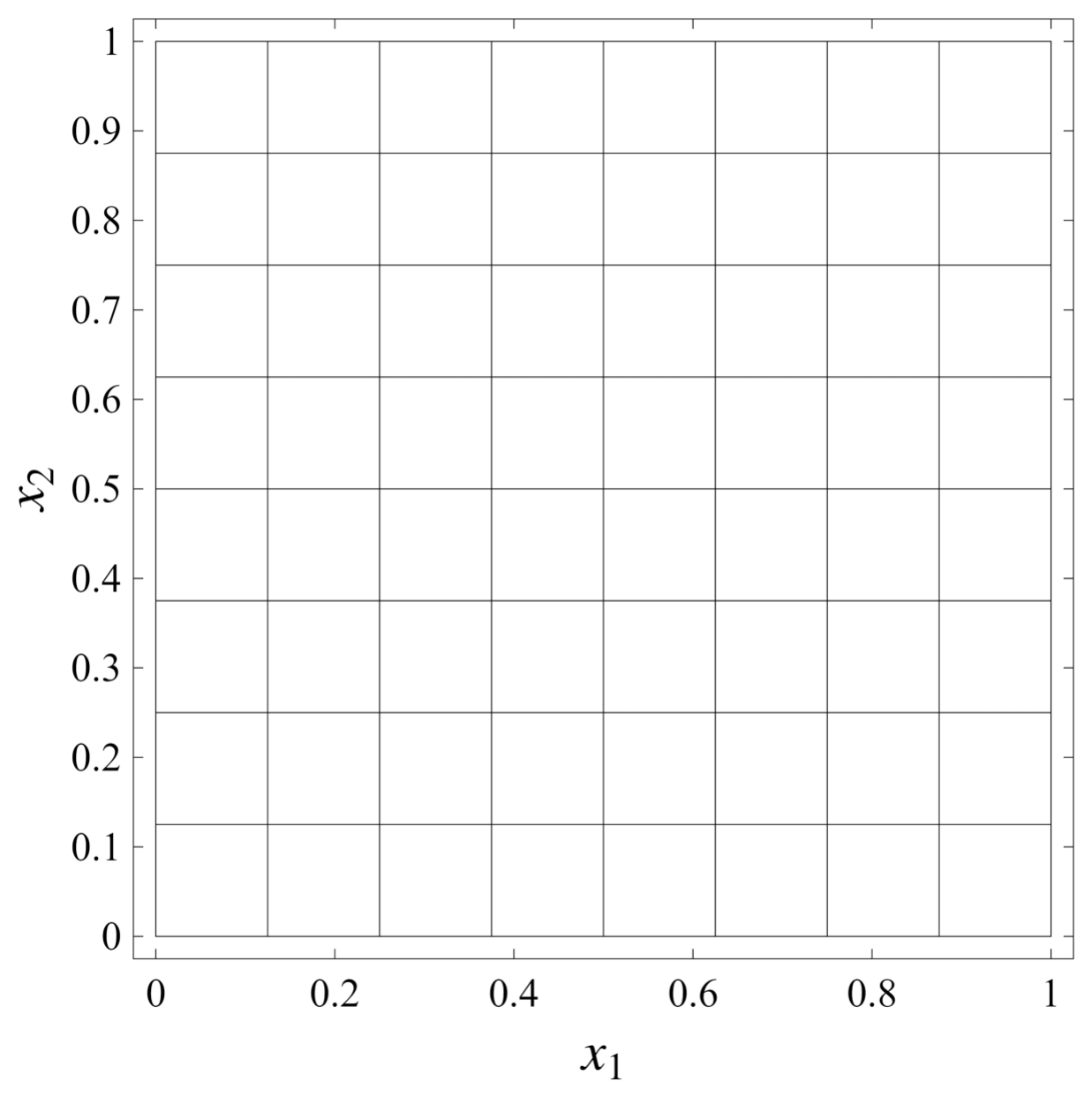}}
\subfigure[Tripoly: 87 polygons]
{\includegraphics[width=0.32\linewidth]{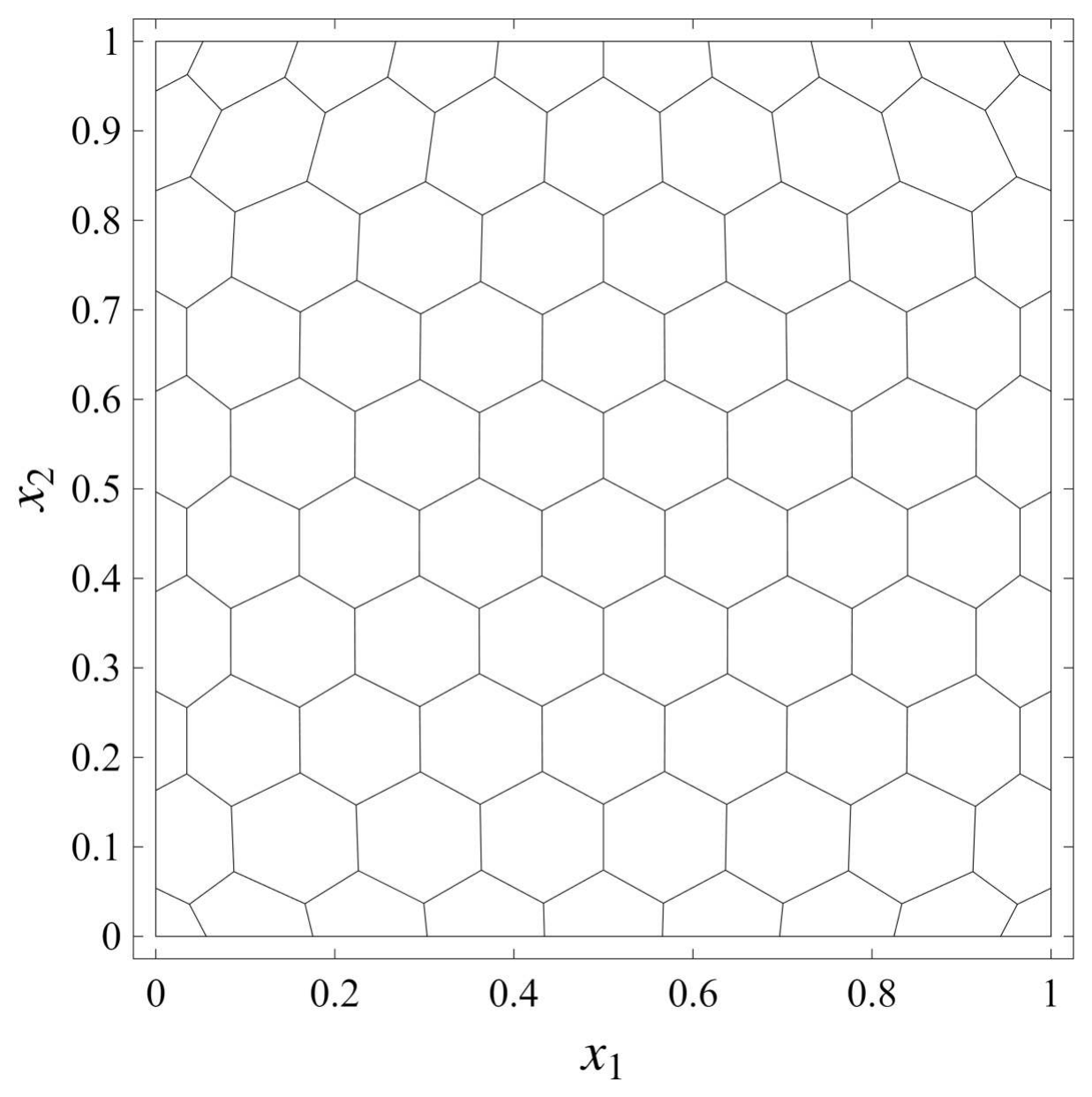}}
\subfigure[Polylla: 120 polygons]
{\includegraphics[width=0.32\linewidth]{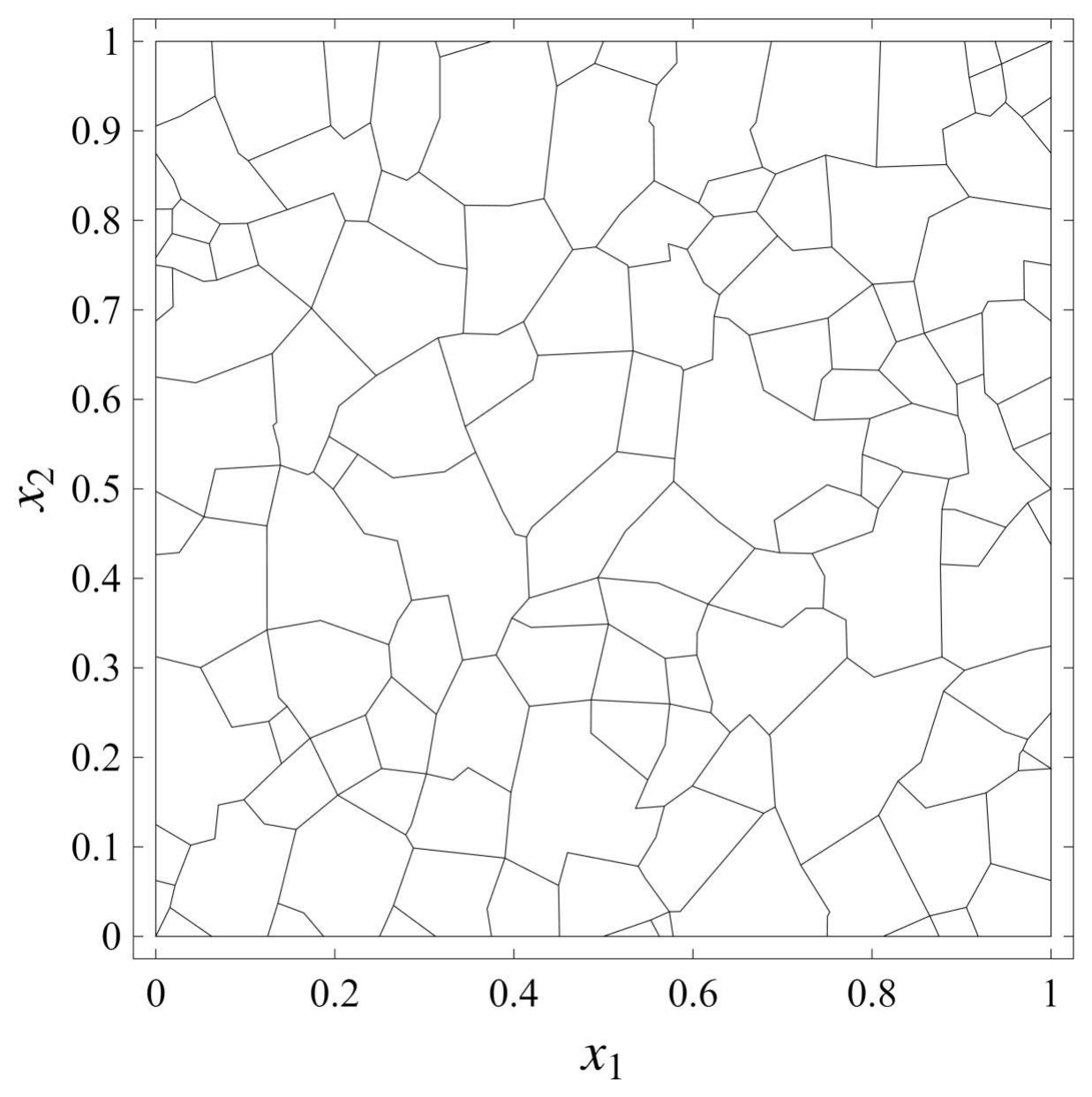}}
\caption{Representative meshes for the convergence study.}
\label{fig:convergence-meshes}
\end{figure}

Three families of meshes are used (\fref{fig:convergence-meshes}), each one with a
boundary node spacing $h_n=1/n$, $n=4,8,16,32,64$. \emph{Quads} are meshes of $n\times n$
square cells. \emph{Tripoly} meshes are made of the dual cells of the nodes of a nearly
equilateral triangular mesh generated with distmesh~\cite{Persson-Strang:2004}.
\emph{Polylla} meshes are made of polygons obtained with the
Polylla algorithm~\cite{Salinas-Hitschfeld-Ortiz-Si:2022} with random interior points,
so that the cells have irregular size and shape. The FEM Q9 $B$-bar reference is solved
on the geometry of Quads, with $n\times n$ 9-node elements.

In the NVEM the velocity is linear (the strain rate is constant in
every nodal cell) and the pressure, which is computed from the volumetric strain rate, is
constant (one value per node). The optimal rates are therefore $2$ for the $L^2$ error of
the velocity, $1$ for the $H^1$ error of the velocity and $1$ for the $L^2$ error of the
pressure. In the FEM Q9 $B$-bar the velocity is biquadratic, and the volumetric strain rate
and the pressure are linear in every element and discontinuous between elements, so the
optimal rates are $3$, $2$ and $2$, respectively.

The error of the velocity is measured by the relative $L^2$ norm and by the relative $H^1$
seminorm defined, respectively, through the strain rate as
\begin{equation}
\label{eqn:errors-velocity}
e_{\vm{v}}^{L^2}=\frac{\|\vm{v}-\vm{v}_h\|_{L^2(\Omega)}}{\|\vm{v}\|_{L^2(\Omega)}},\qquad
e_{\vm{v}}^{H^1}=\frac{\|\bsym{\varepsilon}(\vm{v})-\bsym{\varepsilon}_h\|_{L^2(\Omega)}}{\|\bsym{\varepsilon}(\vm{v})\|_{L^2(\Omega)}}.
\end{equation}

On meshes whose boundary nodes are not symmetrically distributed the prescribed
boundary velocity has a small nonzero discrete net flux
$\int_\Omega\bsym{\nabla}\cdot\vm{v}_h\,\diffx = \int_{\partial\Omega}\vm{v}_h\cdot\vm{n}\,\diffs = Q$.
The penalty method enforces incompressibility as
$\bsym{\nabla}\cdot\vm{v}_h = -p_h / (\beta\mu_\mathrm{eff})$, so a nonzero $Q$ forces
the mean of $\bsym{\nabla}\cdot\vm{v}_h$ to be
$\int_\Omega\bsym{\nabla}\cdot\vm{v}_h\,\diffx/|\Omega| = Q/|\Omega|$,
and the method answers with a constant pressure of
$\int_\Omega p_h\,\diffx/|\Omega| = -\beta\mu_\mathrm{eff}\,Q/|\Omega|$.
In this example, this is relevant only for the Polylla meshes since the other meshes
are mostly regular. Hence, the error of the pressure has to be measured by the
relative $L^2$ norm after subtracting the mean of $p-p_h$:
\begin{equation}
\label{eqn:errors-pressure}
e_p^{L^2}=\frac{\|p-p_h-m_p\|_{L^2(\Omega)}}{\|p\|_{L^2(\Omega)}},\qquad
m_p=\frac{1}{|\Omega|}\int_{\Omega}(p-p_h)\,\diffx,
\end{equation}
where $\bsym{\varepsilon}_h$ and $p_h$ are the strain rate and the penalty pressure
\eref{eqn:pressure} of the discretization.

For the NVEM, the integrals involved in the
norms are evaluated by nodal integration using the nodal strain rates and pressures
with the volumes of the nodal cells as weights. For the FEM Q9 $B$-bar, the integrals
are evaluated by Gauss cubature. The errors are plotted against a characteristic
mesh dimension defined as $h=\sqrt{A}$, where $A$ is the average area of the cells.
The hybrid Picard--Newton solver is used.

\subsubsection{Smooth case (\texorpdfstring{$\delta=1$}{delta=1})}
\label{sec:convergence-smooth}

\begin{figure}[!bth]
\centering
\includegraphics[width=\linewidth]{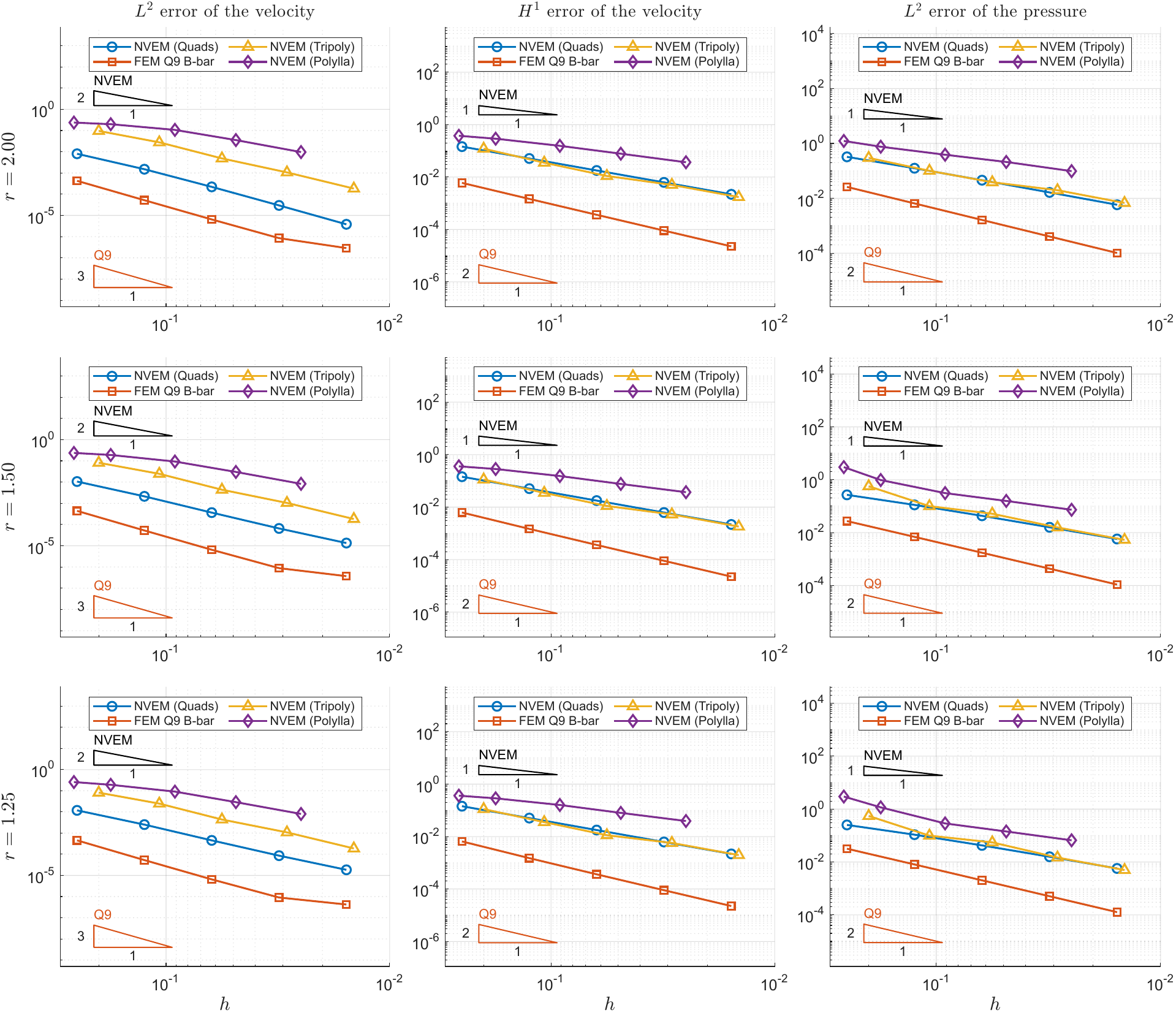}
\caption{Convergence study for $\delta = 1$: relative errors versus characteristic mesh dimension.}
\label{fig:convergence}
\end{figure}

\fref{fig:convergence} shows the errors for the three values of $r$. The three rows are
almost identical: with $\delta=1$ the viscosity varies little and the problem is smooth,
so the power index has a small effect on the errors and on the rates. We observe that the
NVEM converges with approximately the optimal convergence rates for the Polylla meshes,
while typically slightly above the optimal convergence rates for the Quads and Tripoly meshes.
The FEM Q9 $B$-bar converges faster than the NVEM, as expected from a quadratic element, and
the optimal convergence rates are achieved. The only exception appears in the last interval
of the $L^2$ error of the velocity because the penalty error of the incompressibility
constraint ($\sim 1/\beta$) has been reached, degrading the convergence on
the finest mesh.

\subsubsection{Degenerate case (\texorpdfstring{$\delta=0$}{delta=0})}
\label{sec:convergence-degenerate}

For $\delta=0$ the constitutive model reduces to the power law
$\mu=\mu_0\,(\bsym{\varepsilon}:\bsym{\varepsilon})^{(r-2)/2}$, whose viscosity is unbounded
where the strain rate vanishes. For the manufactured solution~\eref{eqn:manufactured} the
strain rate is
$\varepsilon_{11}=-\varepsilon_{22}=\tfrac{\pi}{2}\cos\bigl(\tfrac{\pi}{2}x_1\bigr)\cos\bigl(\tfrac{\pi}{2}x_2\bigr)$
and $\varepsilon_{12}=0$, so it vanishes on the sides $x_1=1$ and $x_2=1$ of the domain,
which belong to the Dirichlet boundary: there the viscosity is infinite for $r<2$ and the
exact body force is singular. Hence, the NVEM uses the cubature to evaluate the body
force because the average of the values at the vertices could not be used on that part
of the boundary. For $r=2$ the viscosity is constant and the problem becomes one of the
smooth case, so only $r=1.5$ and $r=1.25$ are considered.

\begin{figure}[!bth]
\centering
\includegraphics[width=\linewidth]{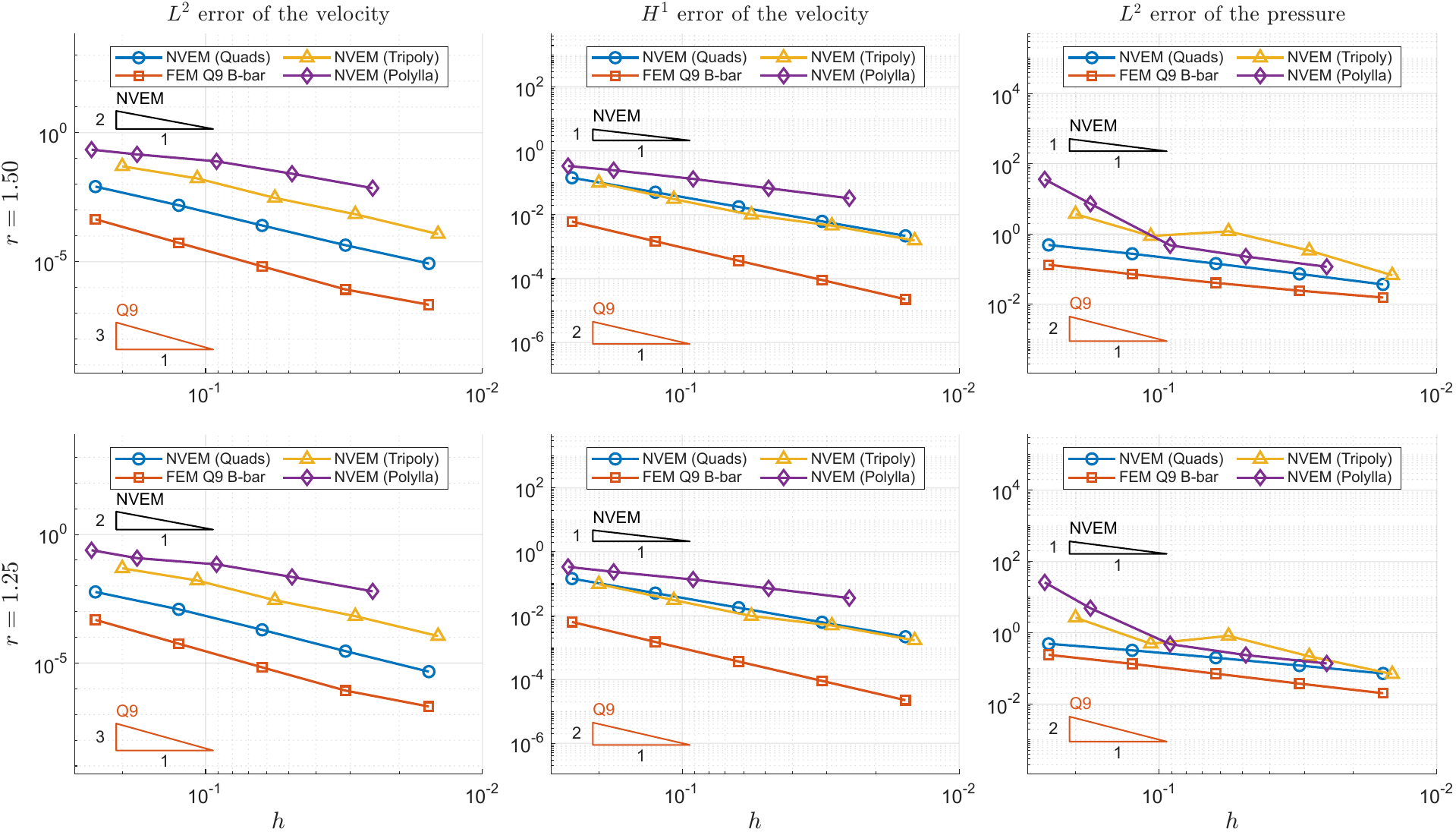}
\caption{Convergence study for $\delta=0$: relative errors versus characteristic mesh dimension.}
\label{fig:convergence-delta0}
\end{figure}

\fref{fig:convergence-delta0} depicts the errors for the degenerate case. We notice that
the methods converge at lower rates than those of the smooth case. This behavior is expected,
since the degenerate case cannot achieve a higher
convergence rate than the smooth case~\cite{Antonietti-daVeiga-Botti-Vacca-Verani:2024}.
On Tripoly and Polylla meshes, pressure errors are large at coarse resolutions but
diminish steadily with mesh refinement.

\subsection{Extrusion of an aluminum billet through a square die}
\label{sec:extrusion}

In this example, we consider the two-dimensional isothermal extrusion of an aluminum billet
through a square die, a benchmark used to study viscoplastic flow in metal
forming~\cite{Greco-Filice-Peco-Arroyo:2015,Costa-Belinha-NatalJorge-Rodrigues:2021}.
The domain is a square of side $L=D=300$~mm. A horizontal inflow velocity
$v_1=3$~mm/s is prescribed on the left boundary, $v_2=0$ is imposed on the top
and bottom boundaries, and on the right boundary, $v_1=0$ is enforced everywhere
except at a narrow exit orifice in the upper portion, spanning $3/8$ of the boundary's
height, where the material exits the domain freely. The flow must therefore turn
approximately $90^\circ$ as it is squeezed into the exit channel, which
produces sharp velocity and pressure gradients near the die corners. The
viscosity follows the Norton--Hoff model~\eref{eqn:norton} with
$\mu_0=150$~MPa$\,\cdot\,$s and $n=0.2$, representative of aluminum alloys
under hot-forming conditions. This strongly shear-thinning response yields an
ill-conditioned tangent operator and makes the problem a demanding test for the
nonlinear solver.

\begin{figure}[!bth]
\centering
\subfigure[NVEM: 12960 polygons]
{\includegraphics[width=0.49\linewidth]{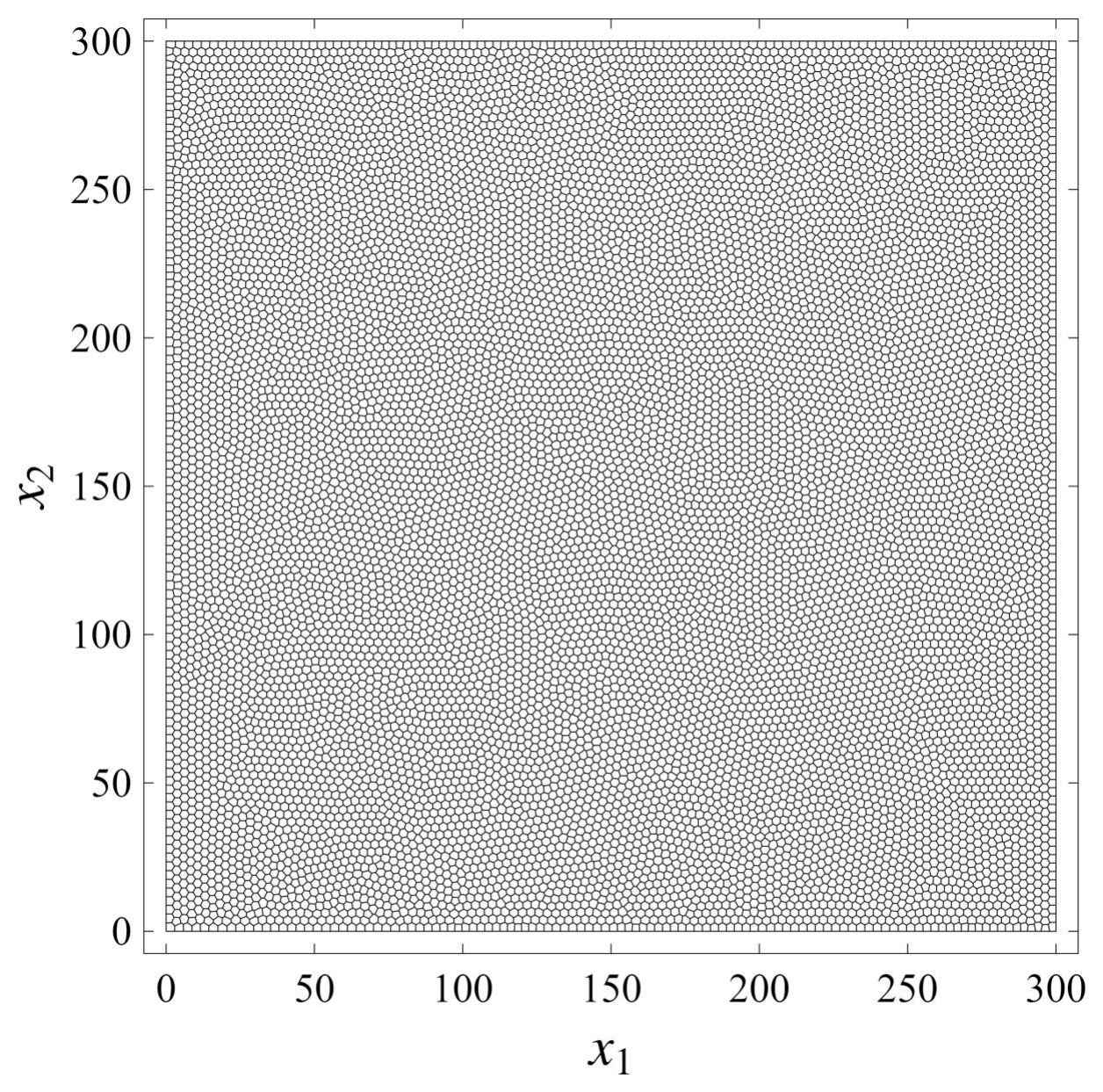}}
\subfigure[FEM Q9 $B$-bar: 6400 9-node quadrilaterals]
{\includegraphics[width=0.49\linewidth]{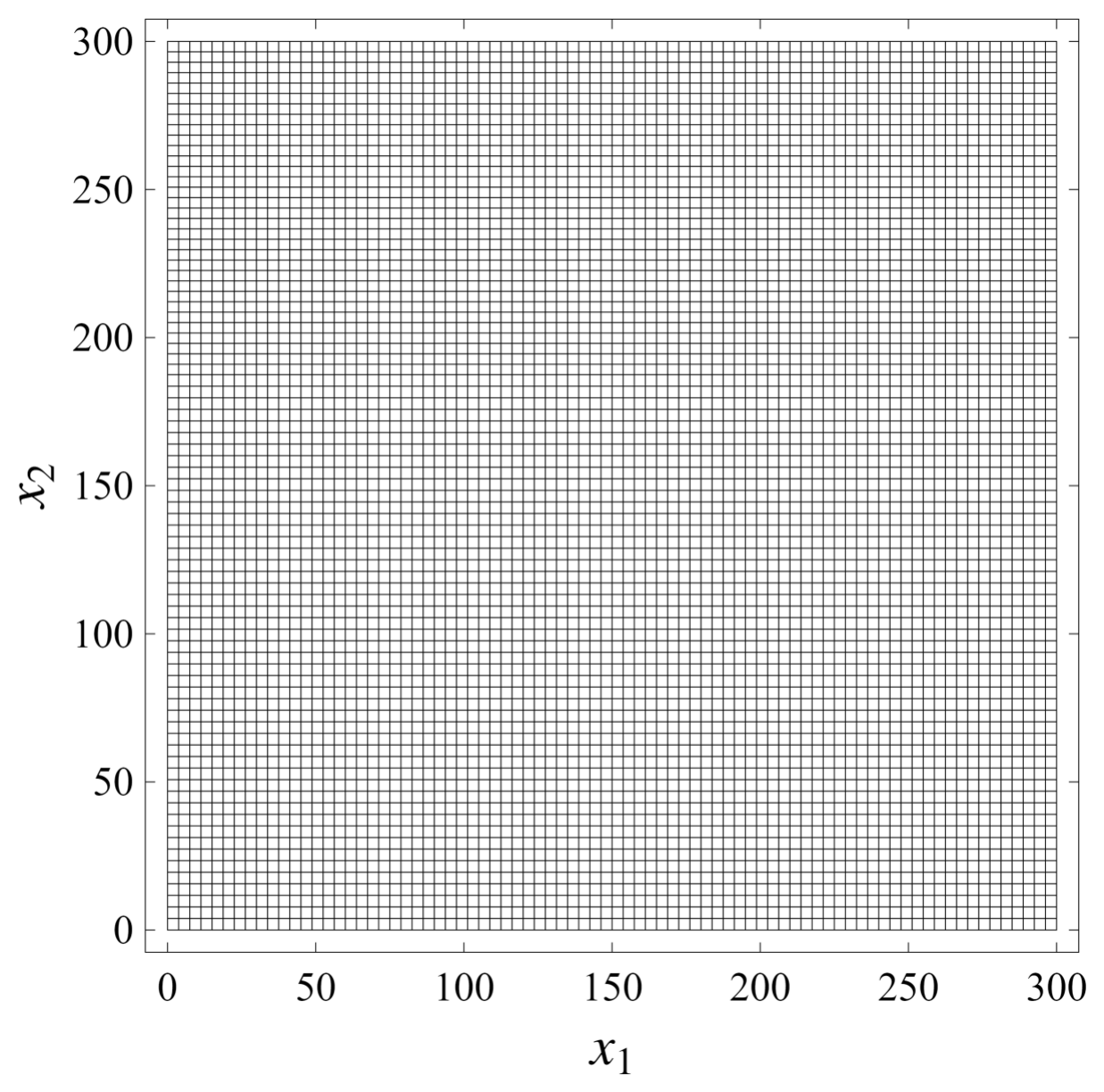}}
\caption{Meshes for the extrusion problem (dimensions in mm).}
\label{fig:extrusion-meshes}
\end{figure}

The meshes used in this example are shown in \fref{fig:extrusion-meshes}.
Because the polygonal mesh (51,844 DOFs) and the 9-node quadrilateral mesh (51,842 DOFs)
yield nearly identical system sizes, they provide a fair basis for comparison.

\begin{figure}[!bth]
\centering
\subfigure[NVEM]
{\includegraphics[width=0.49\linewidth]{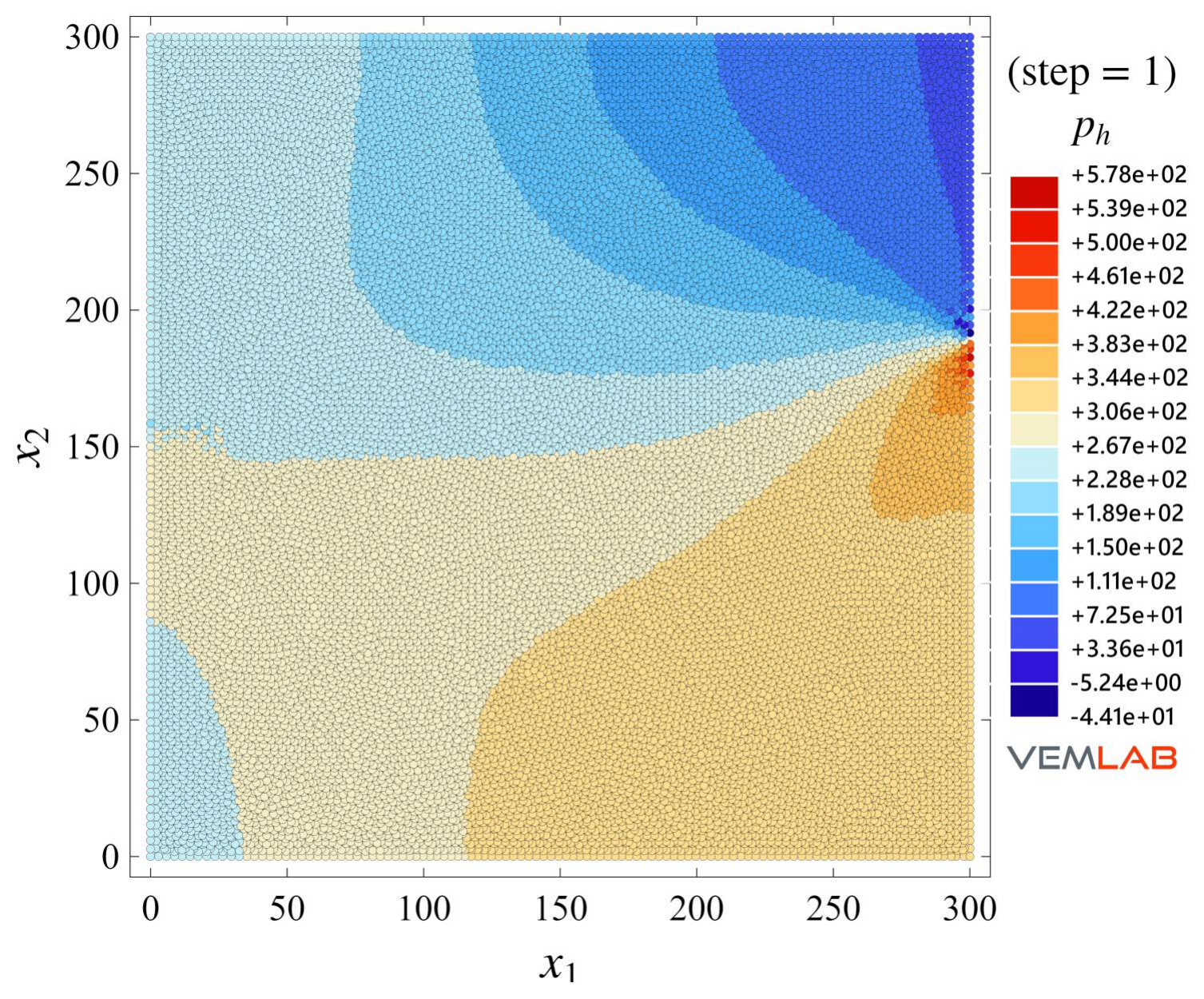}}
\subfigure[FEM Q9 $B$-bar]
{\includegraphics[width=0.49\linewidth]{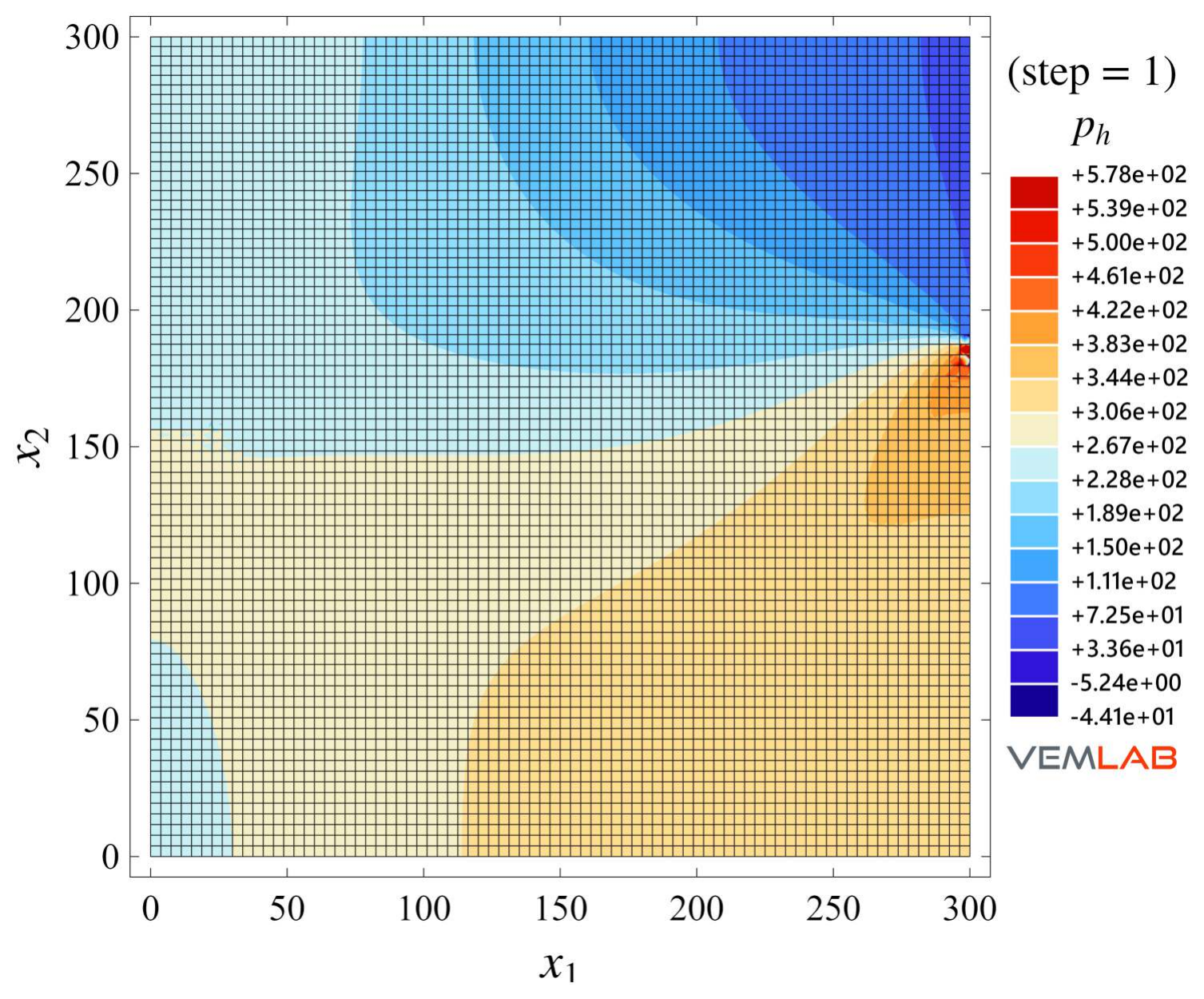}}
\caption{Pressure field $p_h$ (in MPa) for the converged solution of the extrusion problem.}
\label{fig:extrusion-pressure}
\end{figure}

\begin{figure}[!bth]
\centering
\subfigure[NVEM]
{\includegraphics[width=0.49\linewidth]{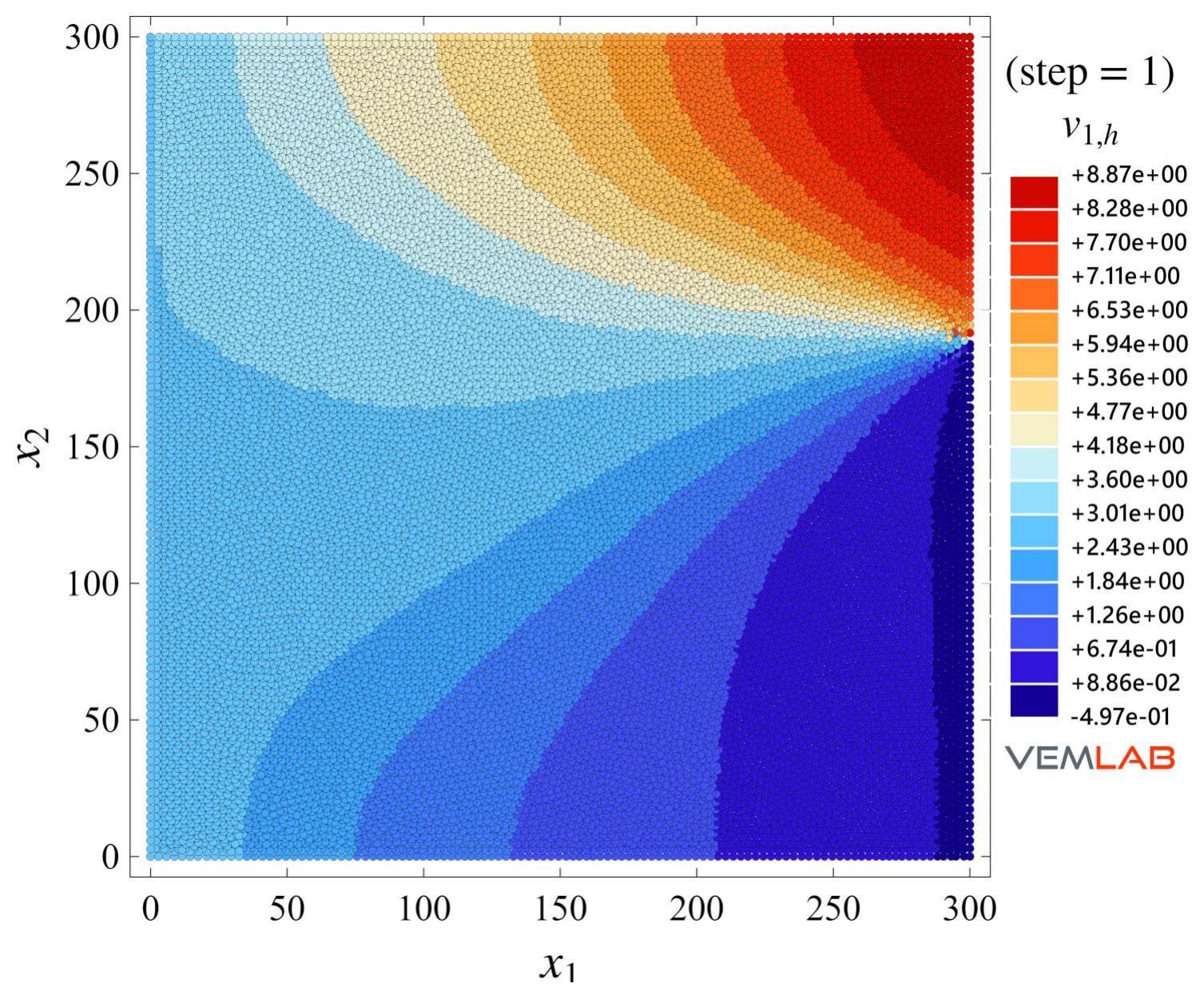}}
\subfigure[FEM Q9 $B$-bar]
{\includegraphics[width=0.49\linewidth]{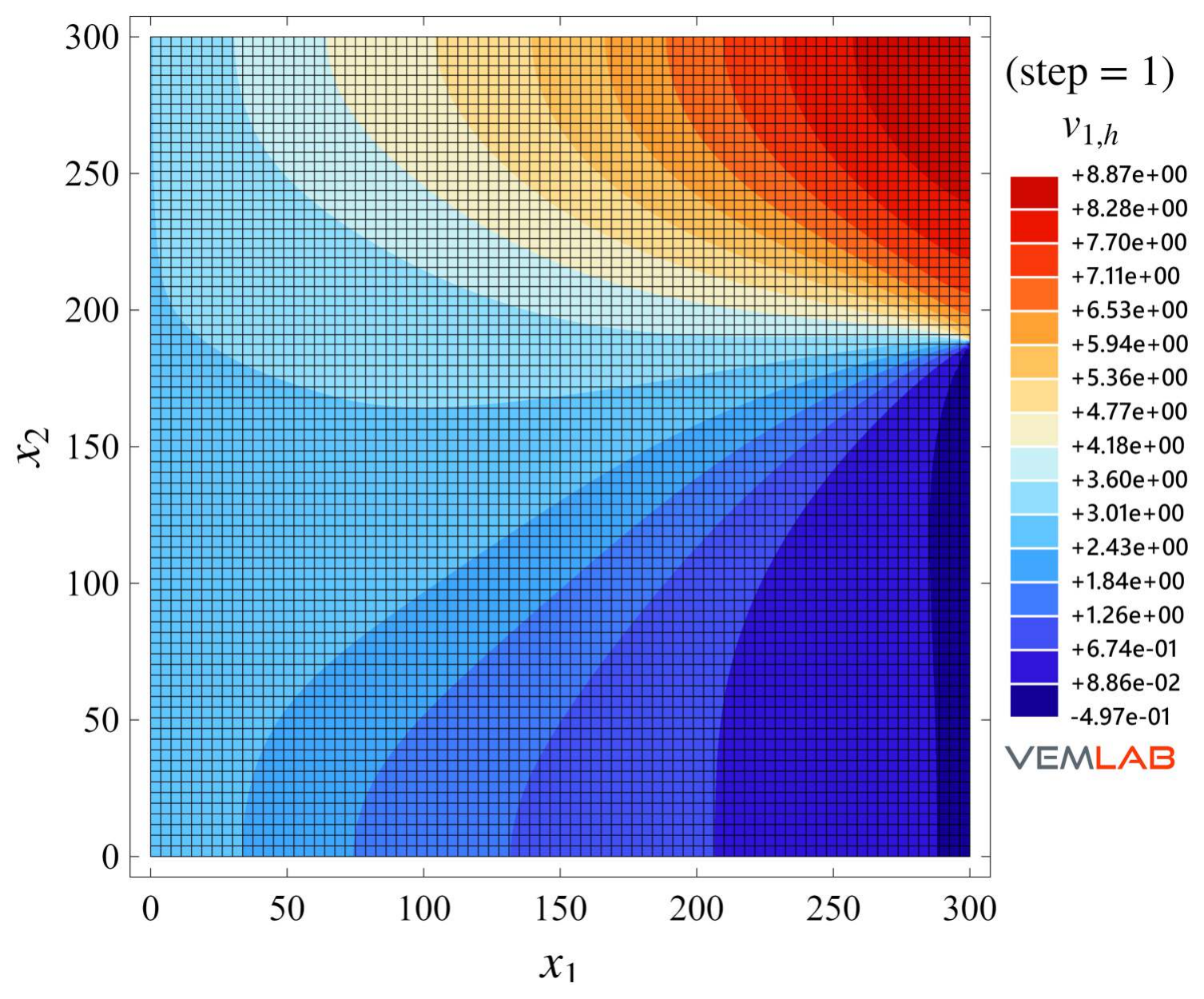}}

\subfigure[NVEM]
{\includegraphics[width=0.49\linewidth]{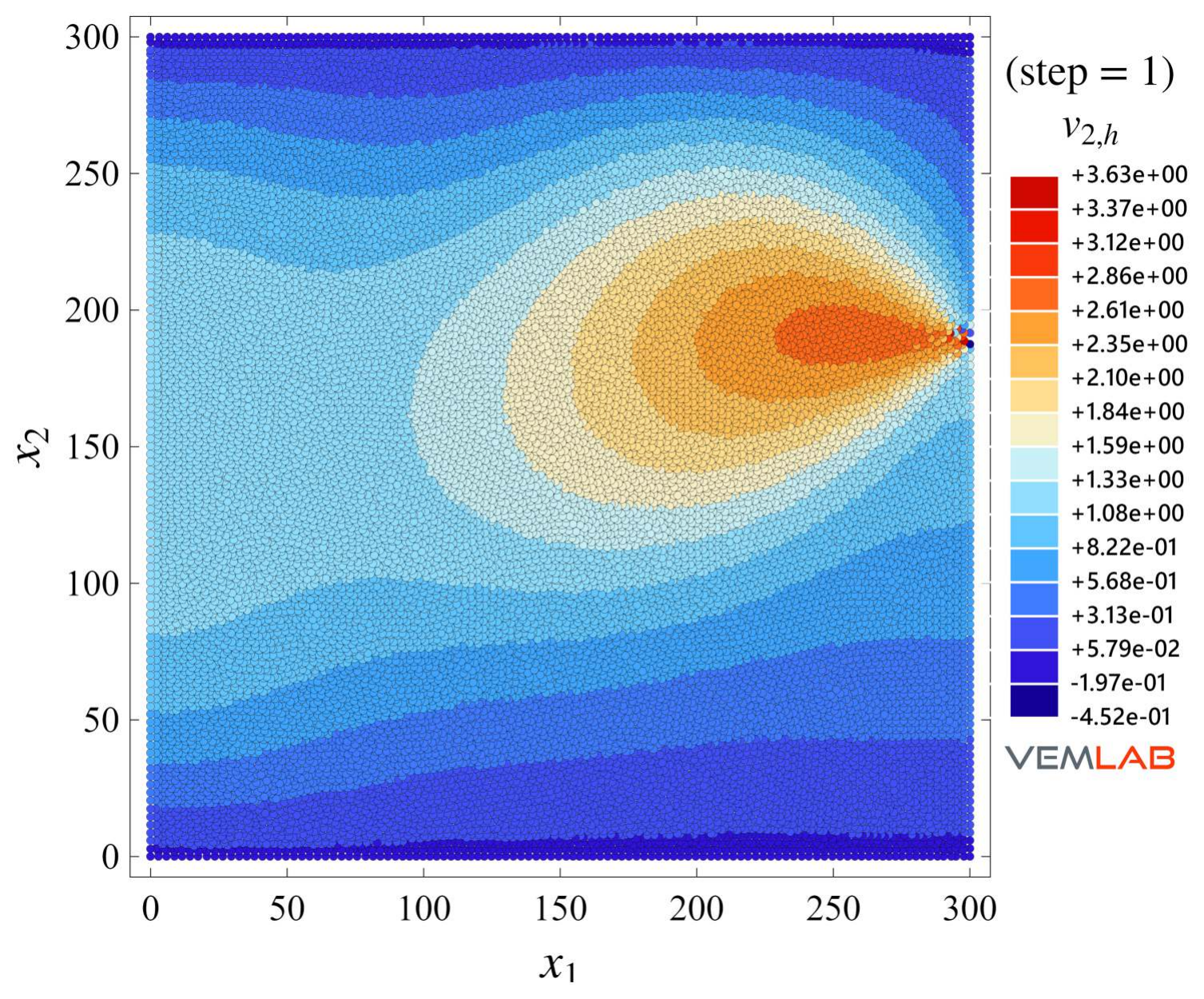}}
\subfigure[FEM Q9 $B$-bar]
{\includegraphics[width=0.49\linewidth]{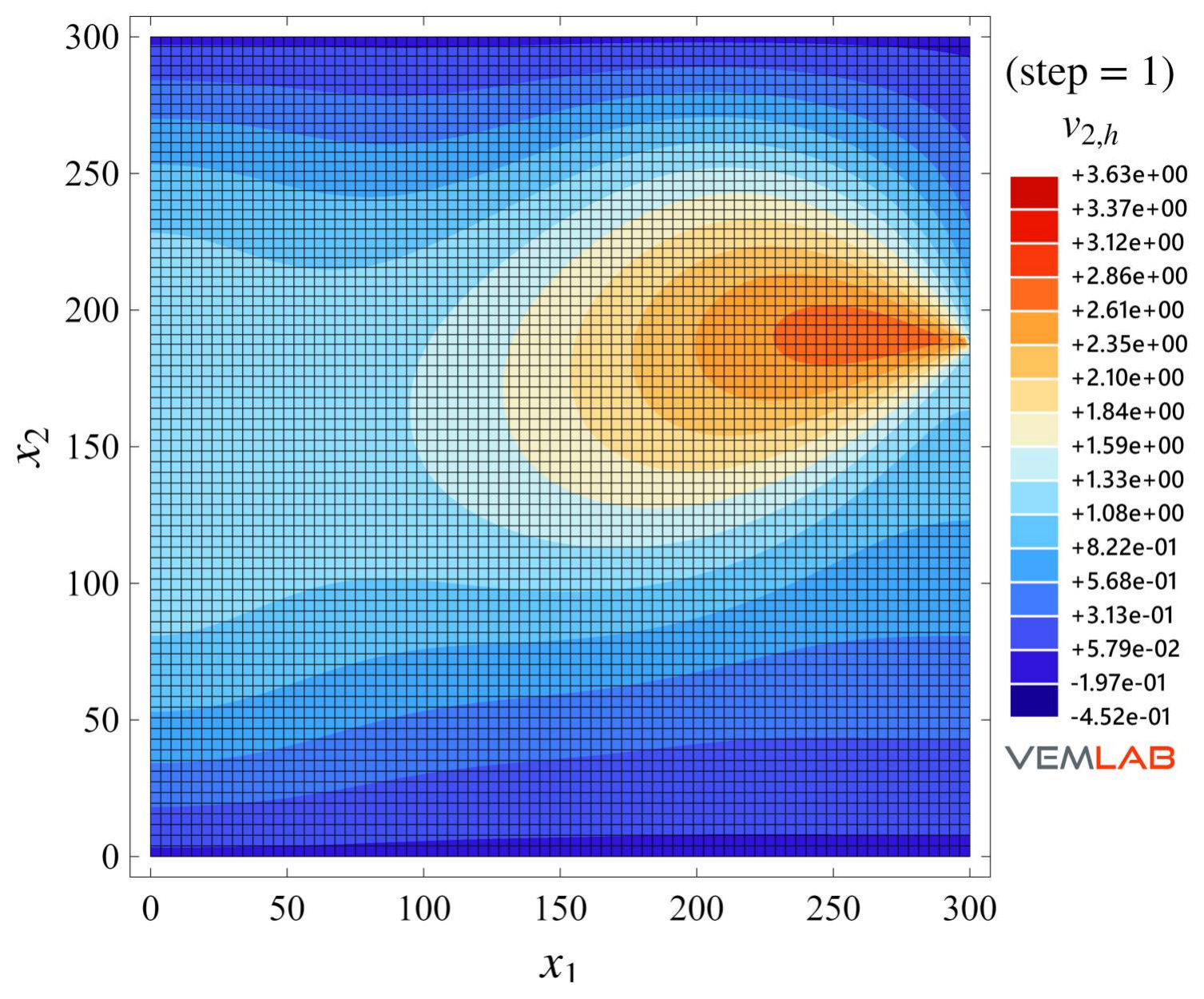}}
\caption{Horizontal (top row) and vertical (bottom row) velocity components (in mm/s)
for the converged solution of the extrusion problem.}
\label{fig:extrusion-velocity}
\end{figure}

The converged solutions are compared in Figs.~\ref{fig:extrusion-pressure} and
\ref{fig:extrusion-velocity}. Both discretizations predict
practically identical fields; the pressure field, for instance,
is shown in \fref{fig:extrusion-pressure}. The pressure ranges from about $-44$ to $578$~MPa,
concentrating sharply at the die corner. Away from this singular point, the pressure
predicted by both models remains smooth. Similarly, the horizontal velocity grows from
zero in the billet to a maximum of about $8.9$~mm/s in the exit channel.

The only notable difference lies in the vertical velocity of the NVEM at the nodes
adjacent to the re-entrant corner of the die, where it reaches $3.6$~mm/s, compared to
a peak of $2.75$~mm/s for the FEM Q9 $B$-bar. This represents a local nodal overshoot of the
NVEM at the singularity, which diminishes with mesh refinement and is independent
of $\beta$. Away from this singular point, both methods exhibit excellent agreement.

\subsection{Lid-driven cavity flow of a shear-thinning fluid}
\label{sec:cavity}

This example is the lid-driven cavity flow used in Botti et
al.~\cite{Botti-CastanonQuiroz-DiPietro-Harnist:2021} to
assess a hybrid high-order method for non-Newtonian fluids. We consider the most
demanding case of that study, the strongly shear-thinning exponent $r=1.25$. The
domain is the unit square $\Omega=(0,1)^2$, with the tangential velocity
$\mathbf v=(1,0)$ imposed on the lid ($x_2=1$) and no-slip conditions on the other
three edges; the lid velocity is discontinuous at the upper corners, which makes
the problem singular there. The fluid follows the Carreau--Yasuda model
\eref{eqn:carreau-yasuda} with $\mu_0=2.0$, $\delta=0$, $m=1$ and $r=1.25$.
The viscosity is thus $\mu=2\,(\bsym{\varepsilon}:\bsym{\varepsilon})^{-0.375}$, which is
unbounded as the strain rate vanishes (degenerate case).

\begin{figure}[!bth]
\centering
\subfigure[NVEM: regular 4-node quadrilaterals]
{\includegraphics[width=0.32\linewidth]{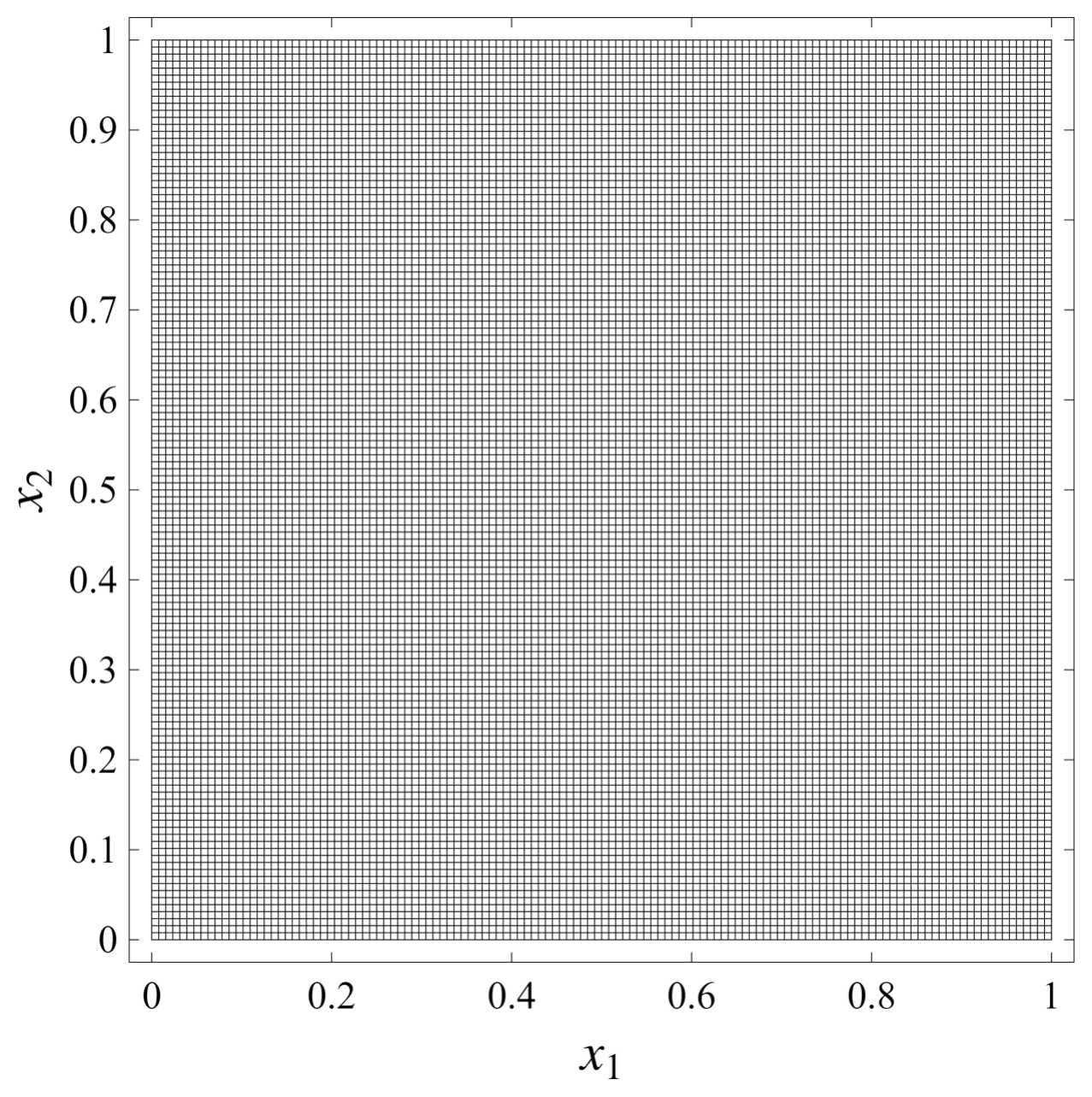}}
\subfigure[NVEM: distorted polygons]
{\includegraphics[width=0.32\linewidth]{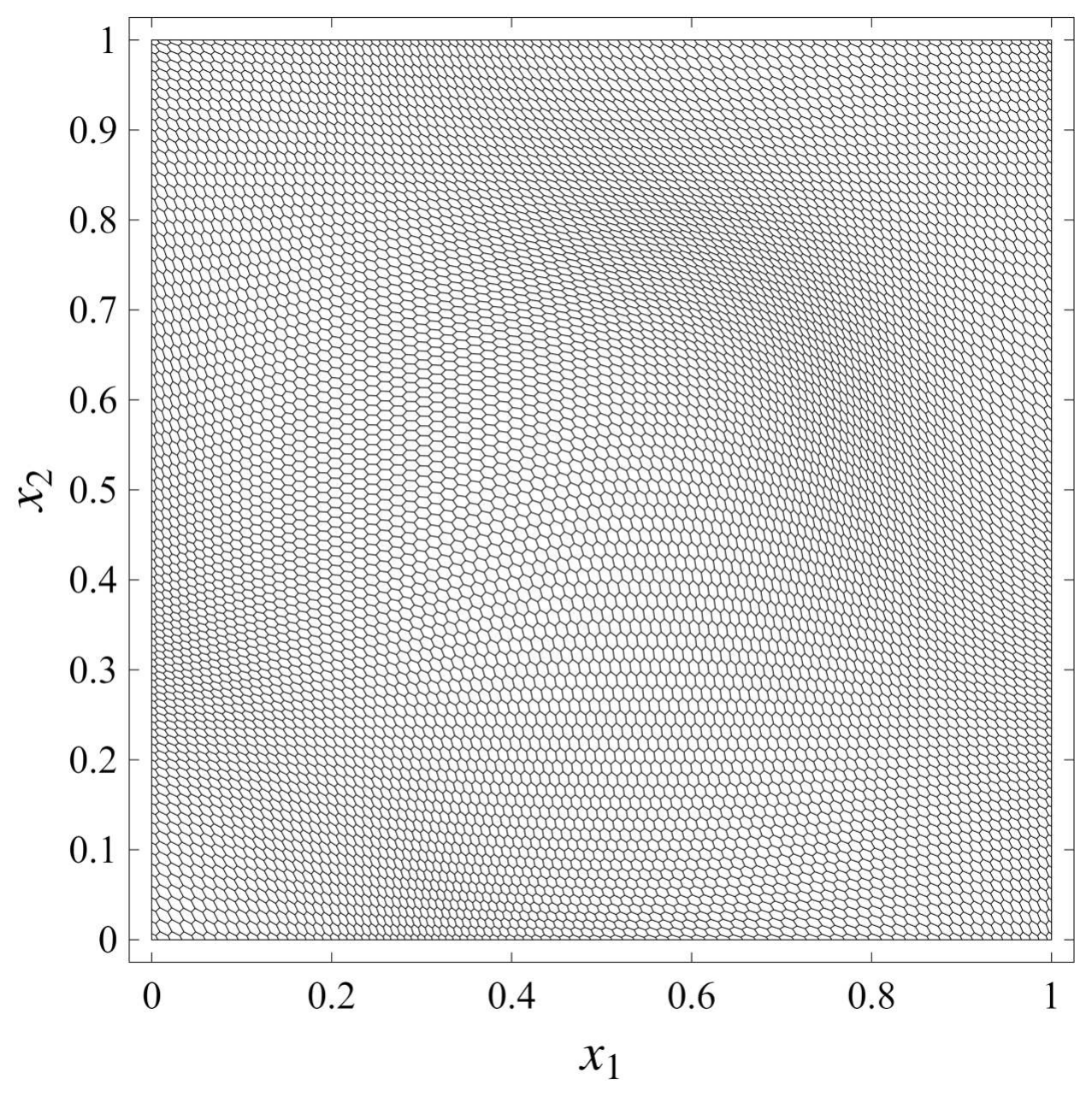}}
\subfigure[FEM Q9 $B$-bar: regular 9-node quadrilaterals]
{\includegraphics[width=0.32\linewidth]{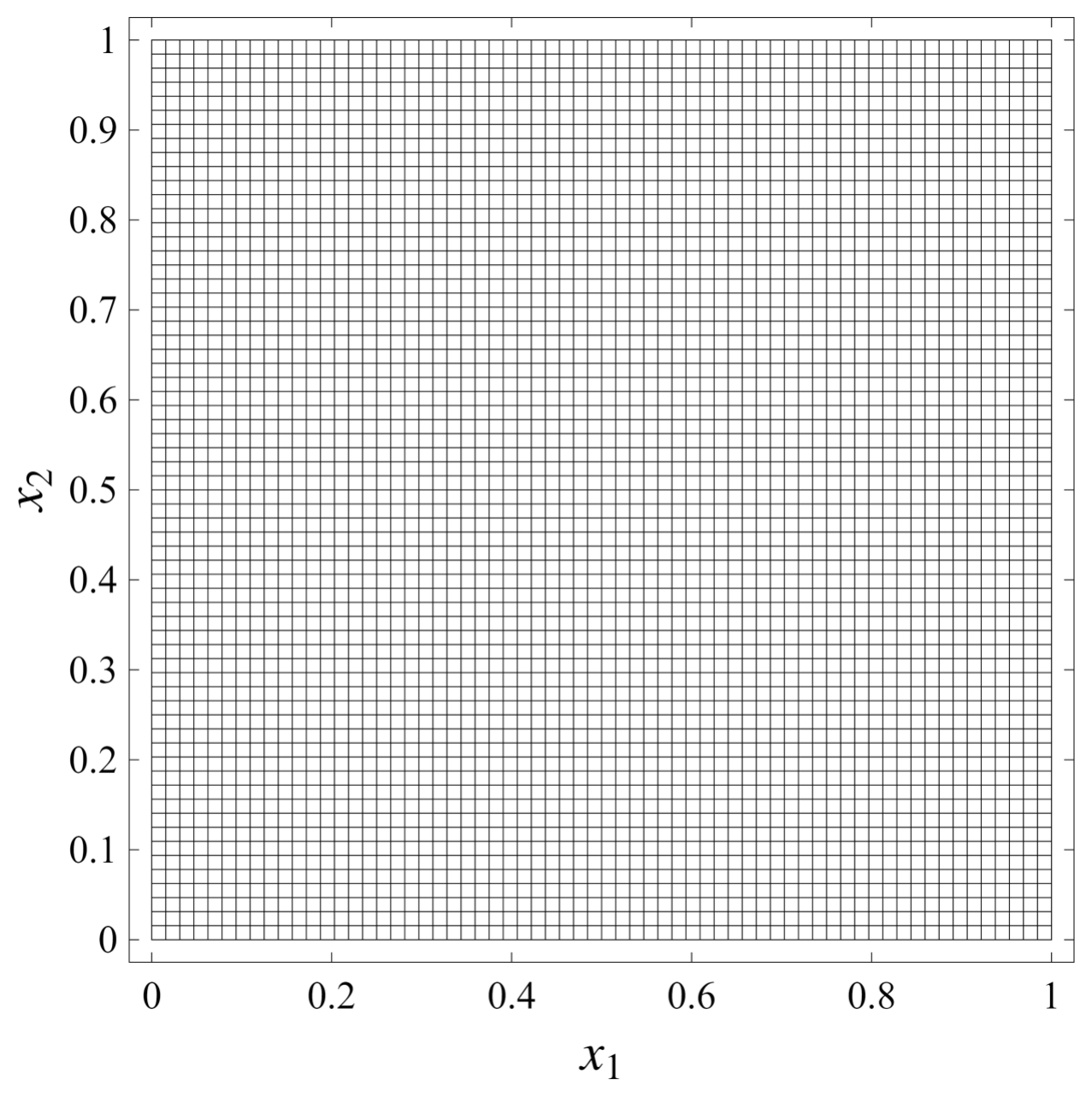}}
\caption{Meshes for the lid-driven cavity problem.}
\label{fig:cavity-meshes}
\end{figure}

The NVEM is assessed on two meshes: a uniform $128\times128$ mesh of quadrilaterals
(33,282 DOFs, \fref{fig:cavity-meshes}a), and a distorted polygonal mesh of 8464
elements (33,860 DOFs, \fref{fig:cavity-meshes}b). For the FEM Q9 $B$-bar, a uniform
$64\times64$ mesh of 9-node quadrilaterals (33,282 DOFs, \fref{fig:cavity-meshes}c)
is used. With a similar number of DOFs, these discretizations allow for a direct comparison.

In contrast with the previous examples, a penalty parameter of $\beta=10^4$ is used
in this case. This value performs well across all three meshes. For $\beta>10^5$, the solution still
converges, but the pressure field deteriorates.

\begin{figure}[!bth]
\centering
\subfigure[NVEM: regular 4-node quadrilaterals]
{\includegraphics[width=0.49\linewidth]{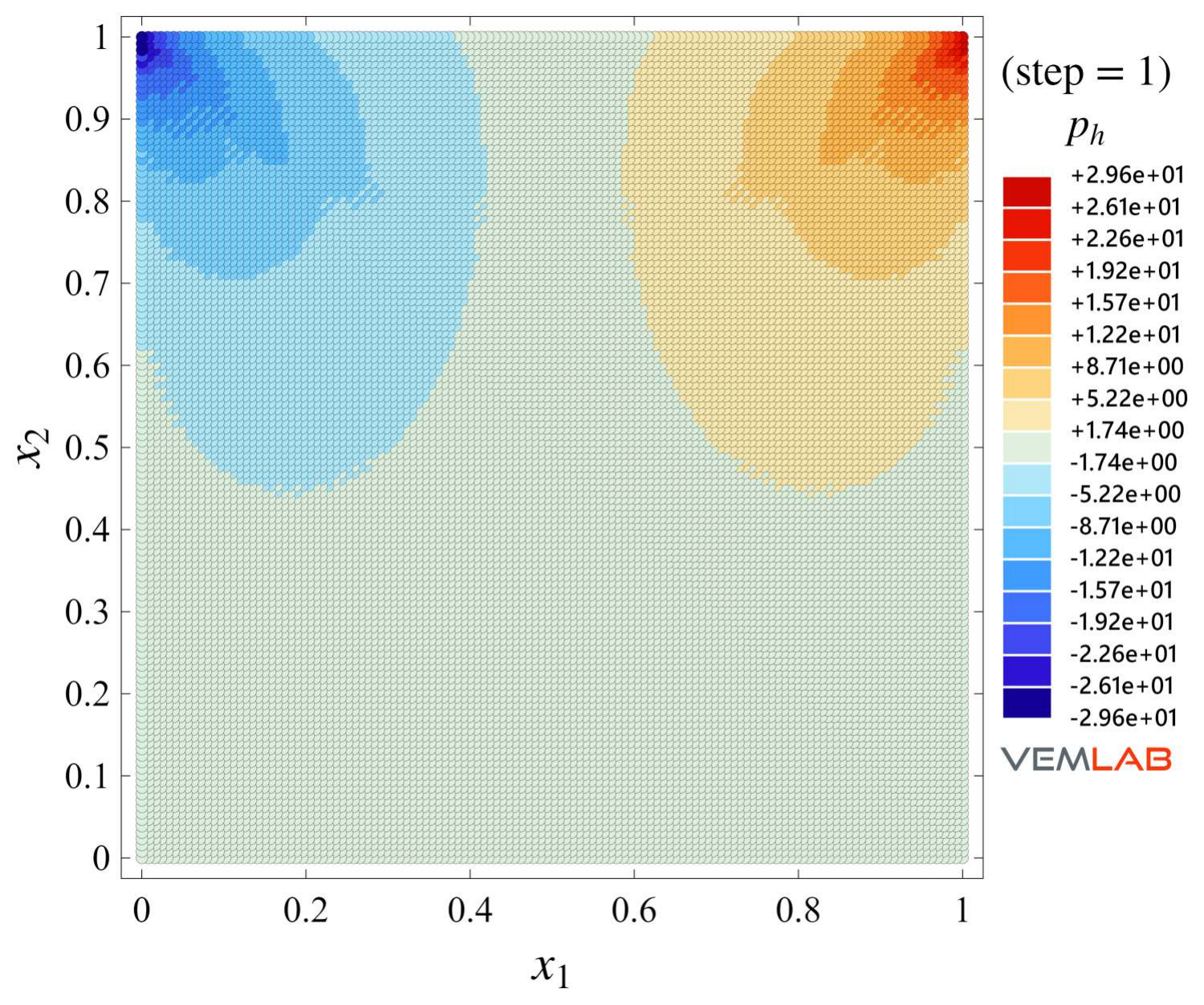}}
\subfigure[NVEM: distorted polygons]
{\includegraphics[width=0.49\linewidth]{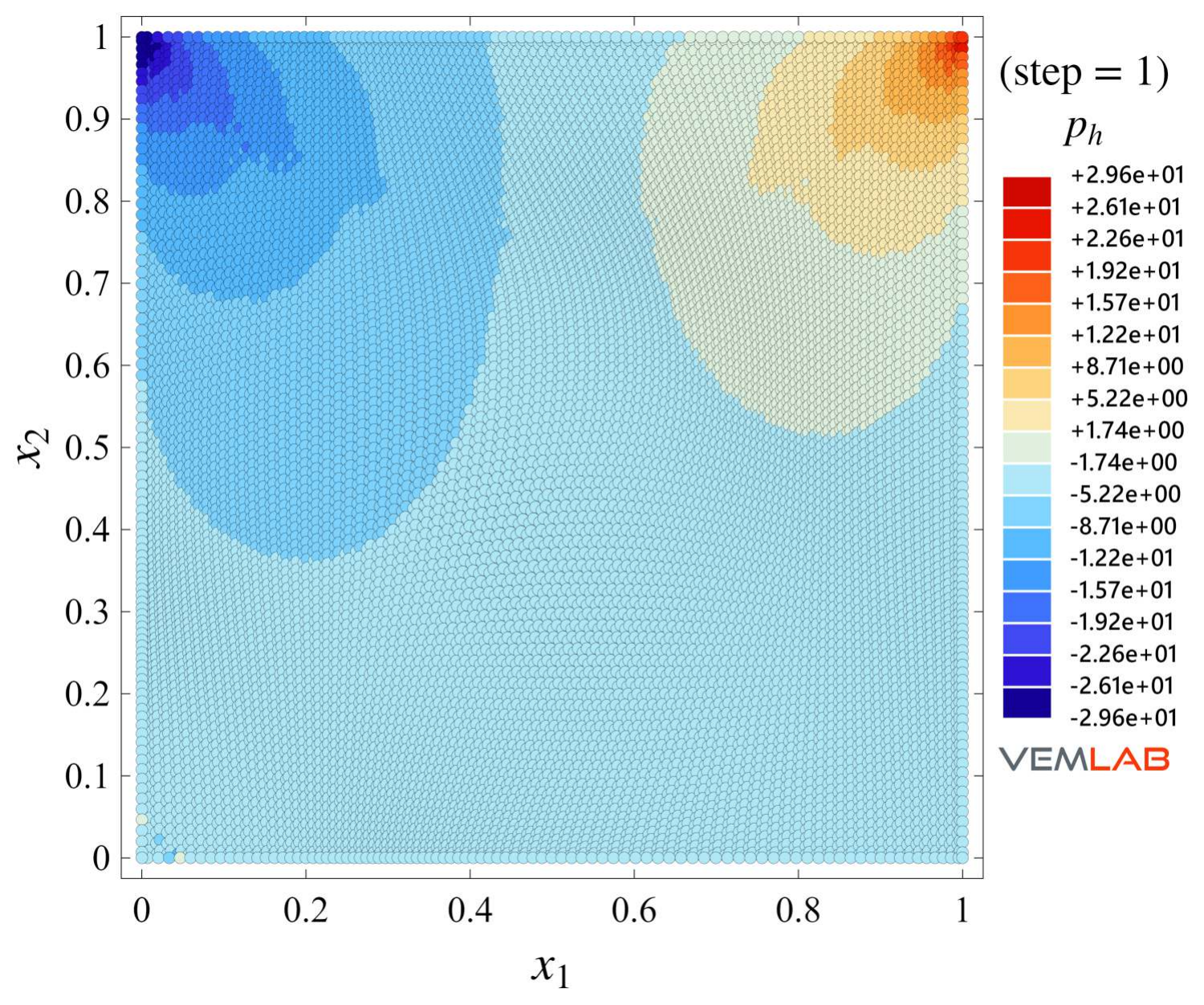}}
\subfigure[FEM Q9 $B$-bar: regular 9-node quadrilaterals]
{\includegraphics[width=0.49\linewidth]{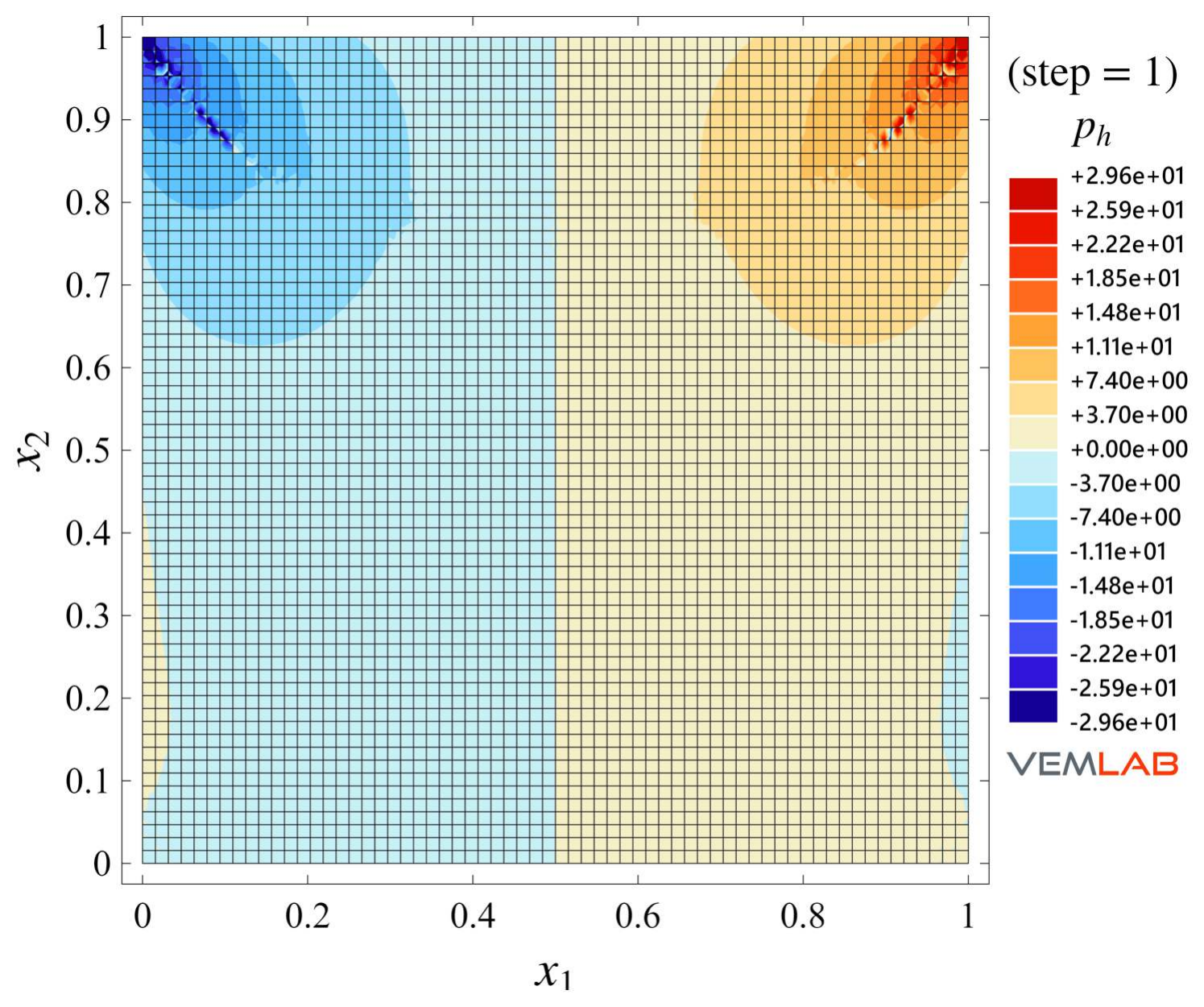}}
\caption{Pressure field $p_h$ for the converged solutions of the lid-driven cavity problem.}
\label{fig:cavity-pressure}
\end{figure}

\begin{figure}[!bth]
\centering
\includegraphics[width=0.49\linewidth]{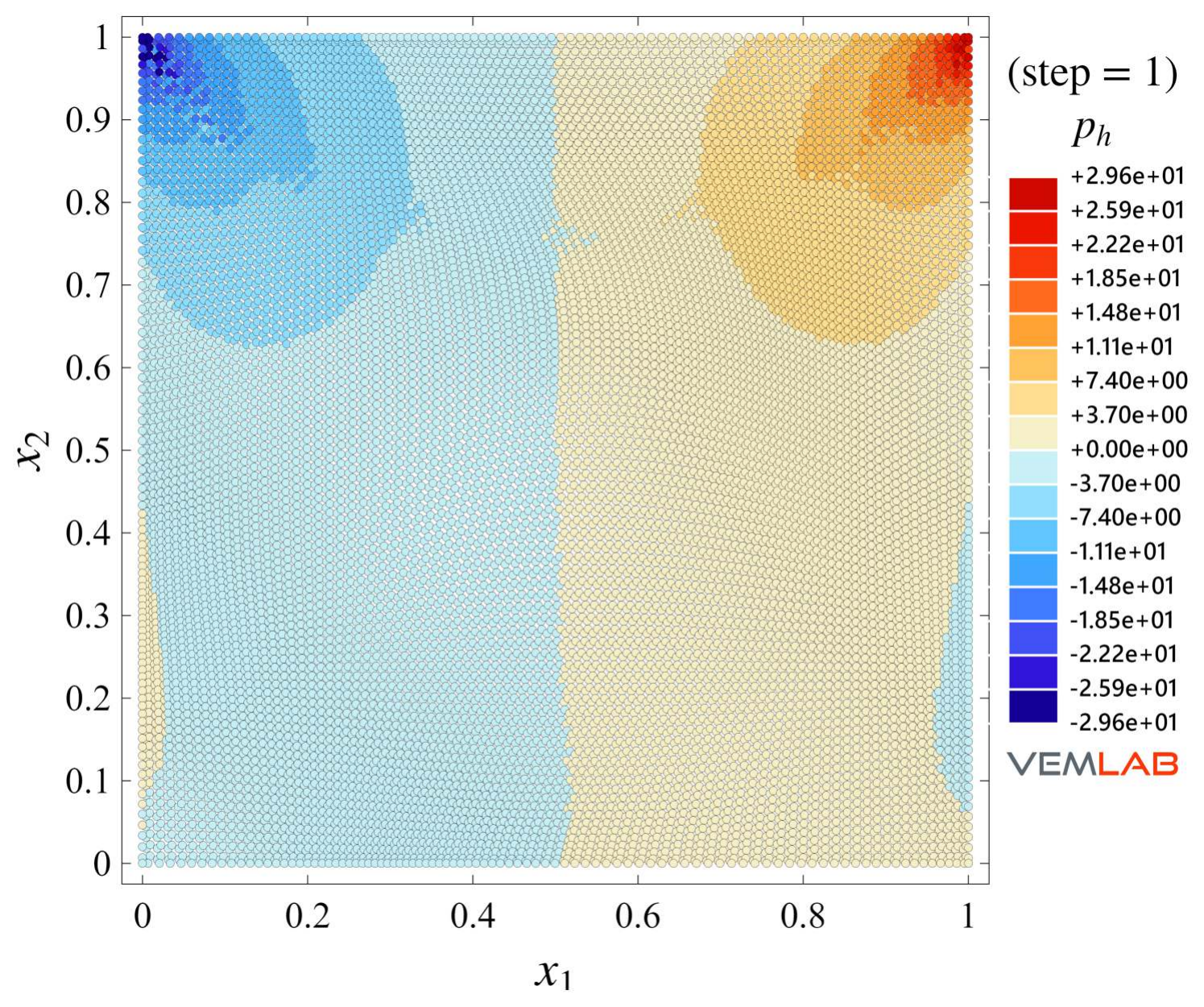}
\caption{Pressure field $p_h$ for the converged NVEM solution on the distorted mesh without
the singularity at the lid corners.}
\label{fig:cavity-pressure-no-singularity}
\end{figure}

\begin{figure}[!bth]
\centering
\subfigure[NVEM: $128\times128$ mesh]
{\includegraphics[width=0.49\linewidth]{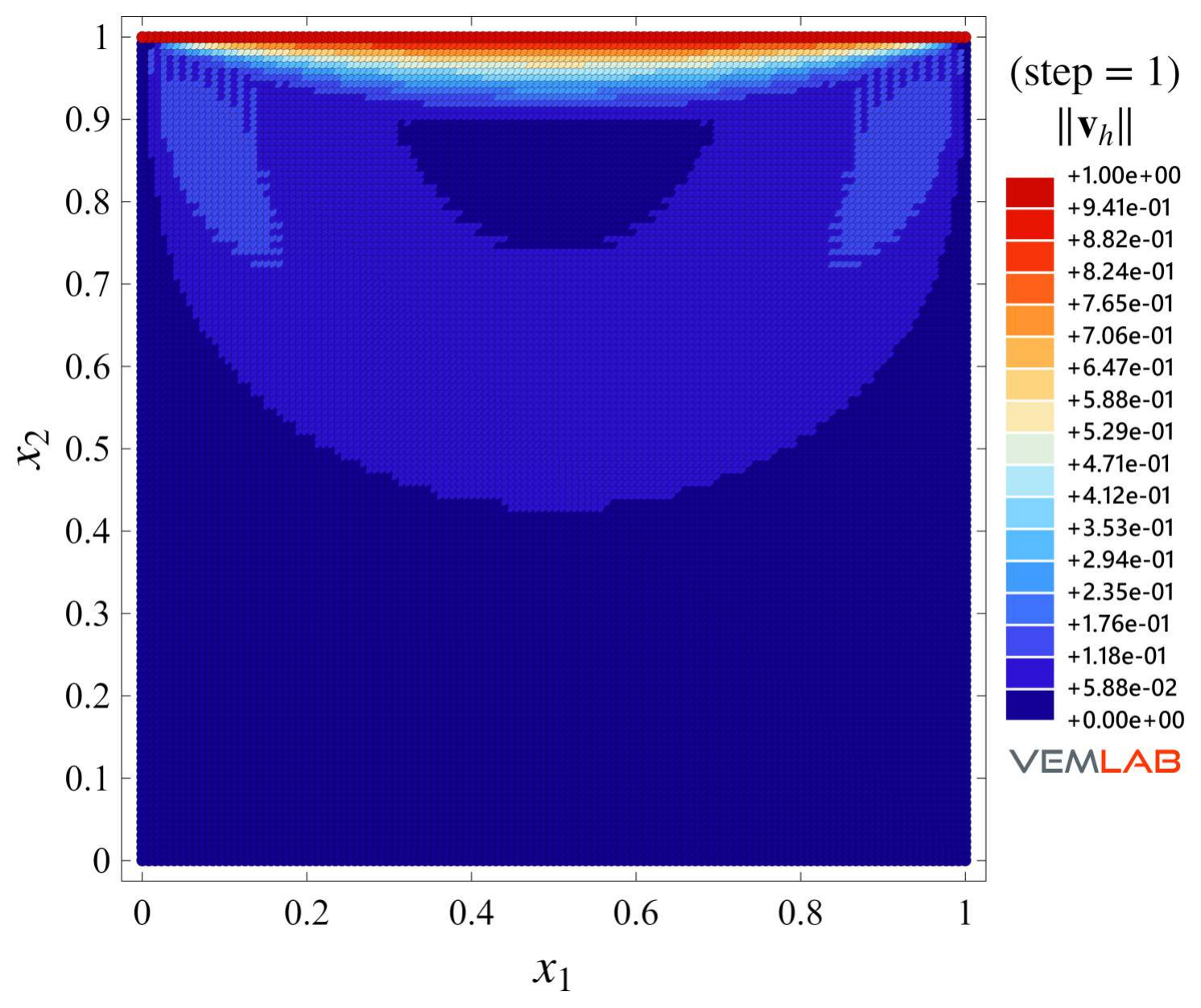}}
\subfigure[NVEM: distorted mesh]
{\includegraphics[width=0.49\linewidth]{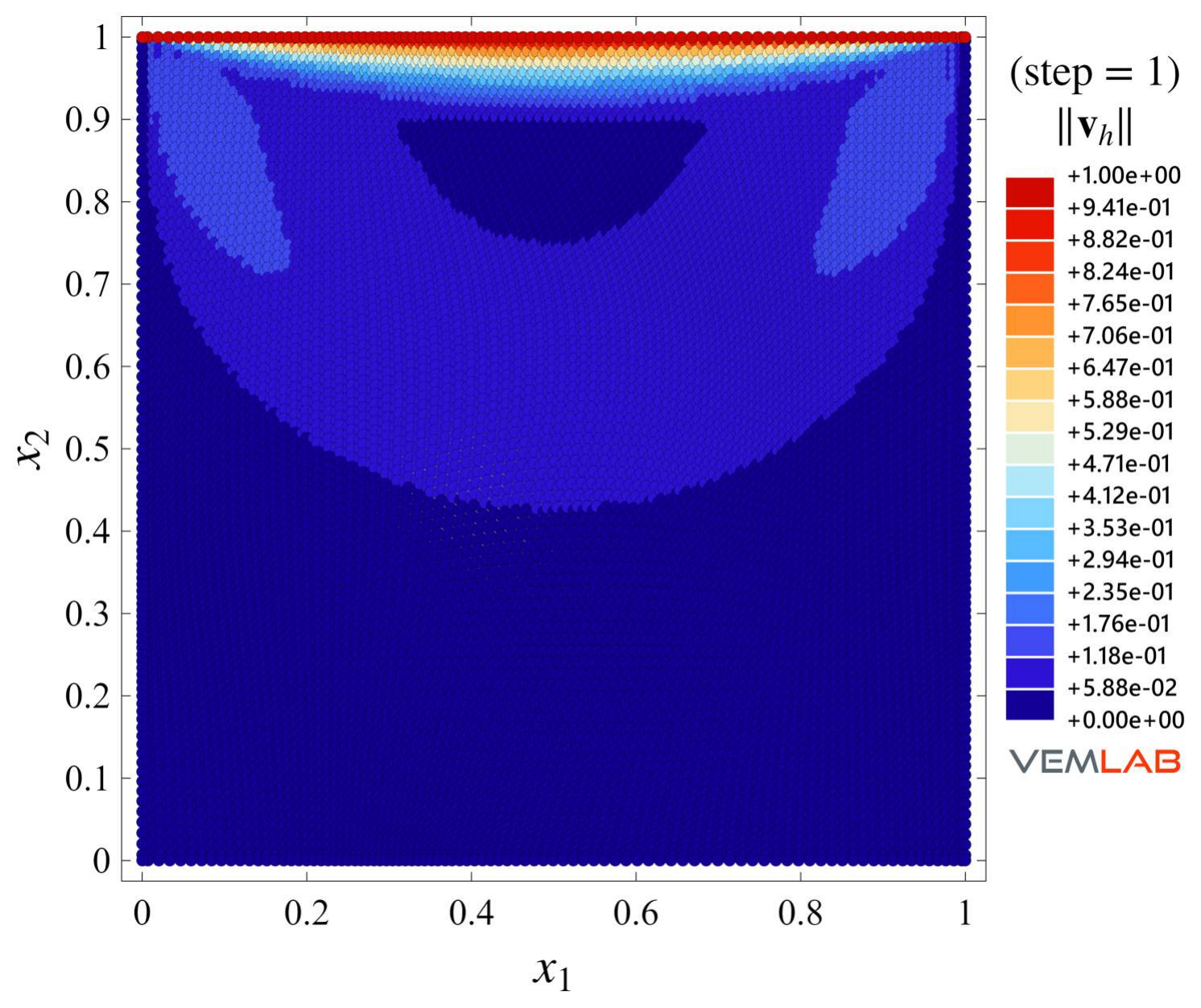}}

\subfigure[FEM Q9 $B$-bar: $64\times64$ mesh]
{\includegraphics[width=0.49\linewidth]{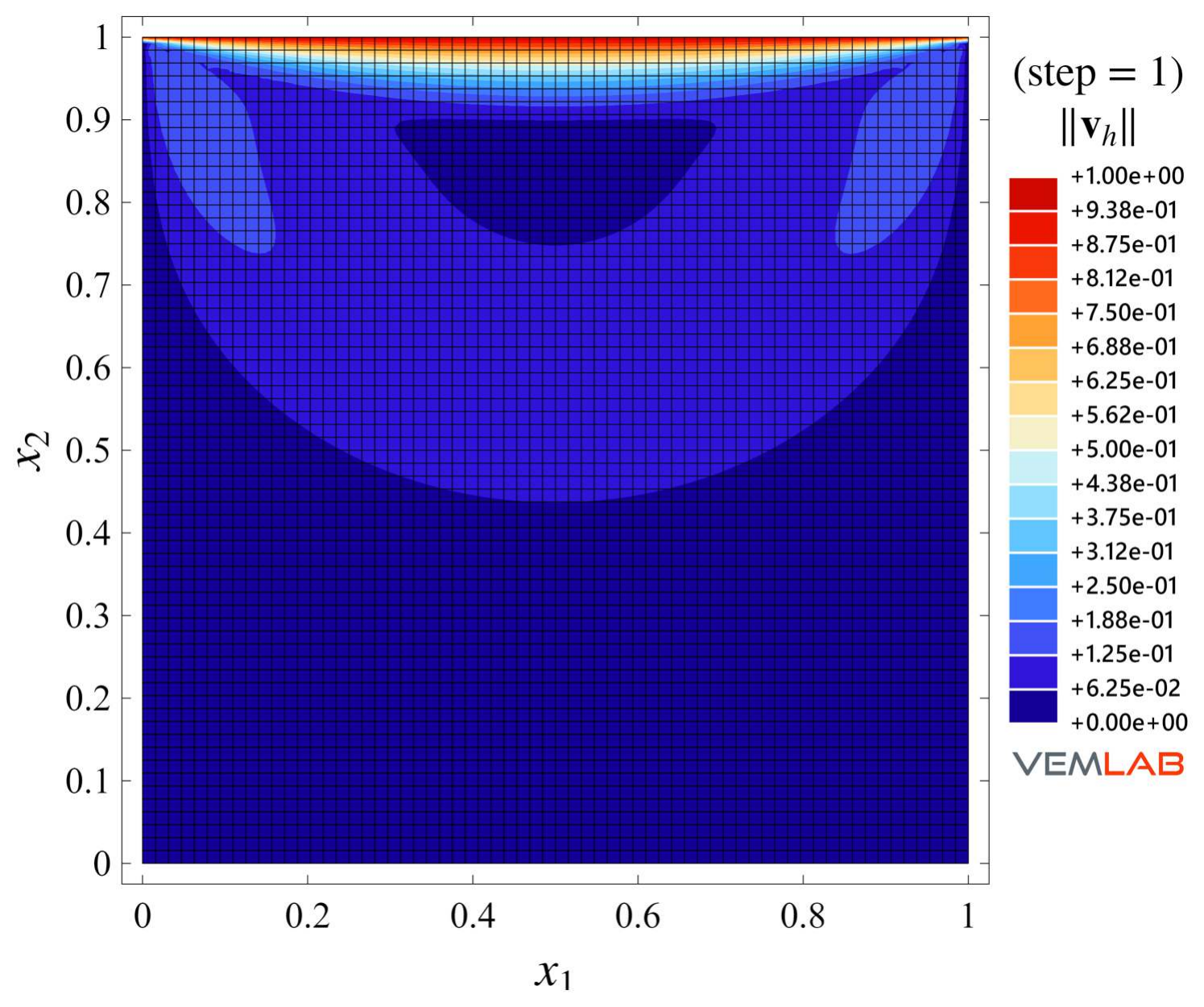}}
\caption{Velocity magnitude $\|\mathbf v_h\|$ for the converged solutions of the lid-driven cavity problem.}
\label{fig:cavity-velocity}
\end{figure}

\begin{figure}[!bth]
\centering
\includegraphics[width=0.65\linewidth]{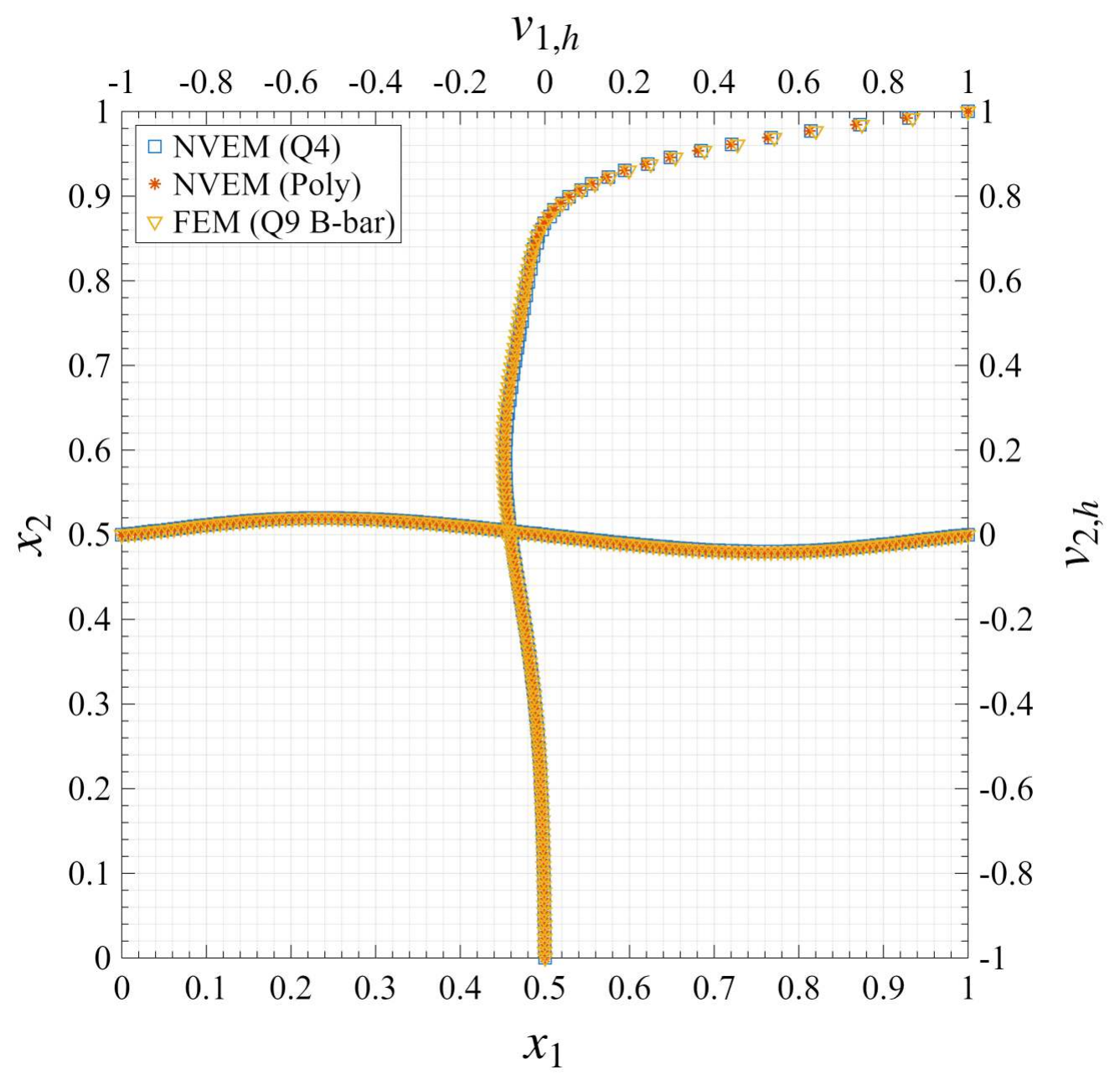}
\caption{Lid-driven cavity problem: horizontal velocity $v_{1,h}$
along the vertical centerline $x_1=1/2$ and vertical velocity $v_{2,h}$
along the horizontal centerline $x_2=1/2$.}
\label{fig:cavity-profiles}
\end{figure}

The converged solutions are compared in Figs.~\ref{fig:cavity-pressure}--\ref{fig:cavity-profiles}.
The pressure field is depicted in \fref{fig:cavity-pressure}.
On the regular mesh, the NVEM delivers a smooth pressure field, whereas the FEM Q9 $B$-bar
solution is mostly smooth but exhibits isolated spikes near the lid corners, which
correspond to the singular points of the problem.
On the distorted mesh, the NVEM pressure remains smooth and free of spikes,
although—unlike on the structured mesh—it is no longer antisymmetric about $x_1 = 1/2$.
This loss of antisymmetry is likely a consequence of the singularity at the lid
corners combined with element distortion. To confirm this cause, we imposed $\vm{v}=\vm{0}$
on the two upper corner nodes (as if they belonged to the no-slip walls), thereby
removing the singularity. The resulting pressure field, which recovers its antisymmetry
about $x_1 = 1/2$, is shown in \fref{fig:cavity-pressure-no-singularity}. The extreme
values at the corners are larger than in the singular case ($-56.0$ and $56.0$),
but we retained the same contour limits for direct comparison.

The velocity magnitude (\fref{fig:cavity-velocity}) is nearly identical across the
three discretizations. The motion is confined to a shallow region below the lid with
a small central vortex, as expected for a strongly shear-thinning fluid, and is largely
unaffected by mesh distortion. The centerline profiles of $v_{1,h}$ along $x_1 = 1/2$
and $v_{2,h}$ along $x_2 = 1/2$ (\fref{fig:cavity-profiles}) are practically
indistinguishable among the three models.

\subsection{Flow of a glacier over a frozen bed}
\label{sec:glacier}

\begin{figure}[!bth]
\centering
\includegraphics[width=0.8\linewidth]{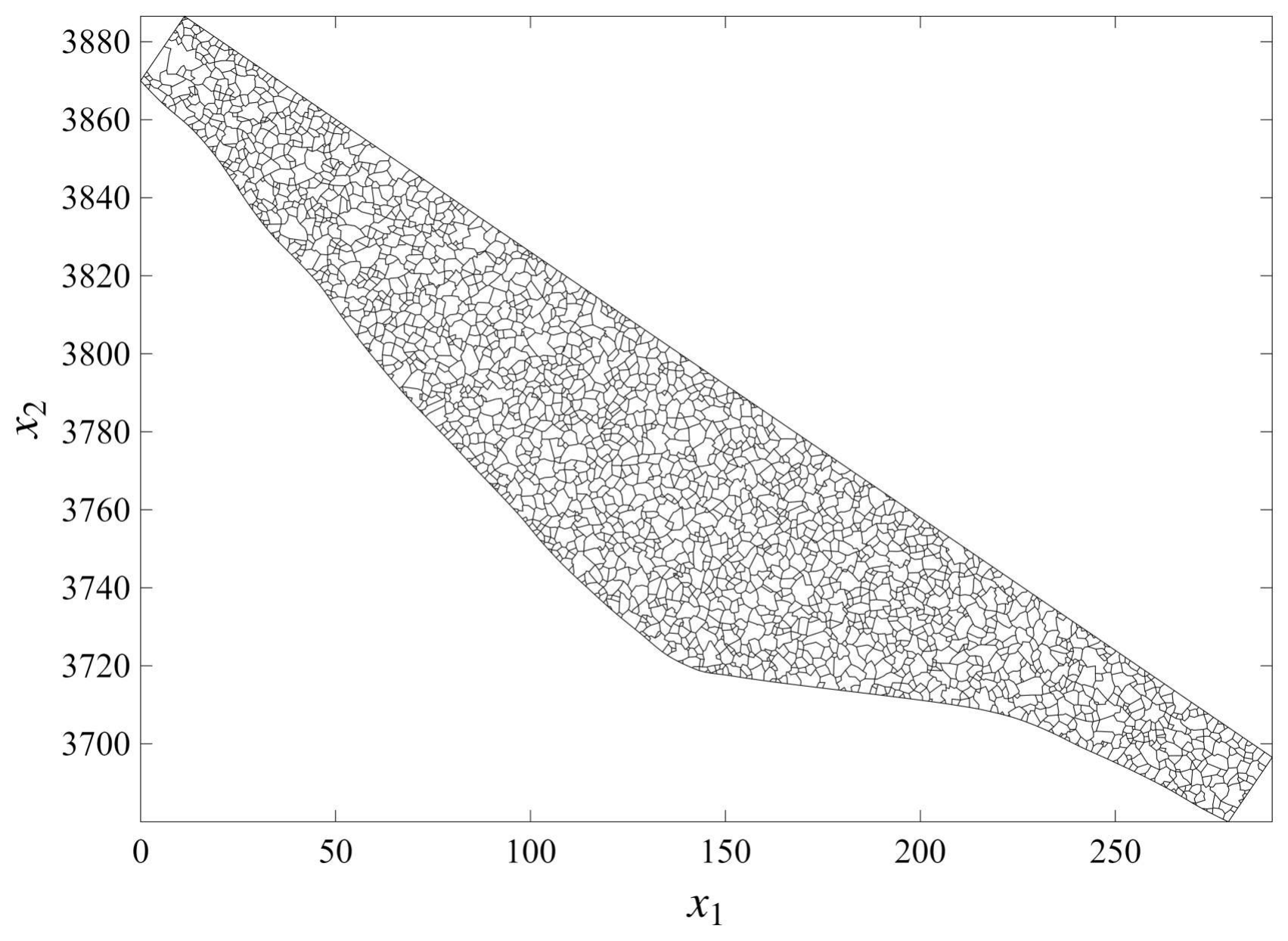}
\caption{Polylla mesh (2424 polygons and 7543 nodes) for the glacier domain. Dimensions in meters.}
\label{fig:glacier-mesh}
\end{figure}

This example is the steady flow of the ice of the Xue Mountain Glacial Cirque
No.~2 (Taiwan) along a longitudinal transect, which was studied by Lee and
Lee~\cite{Lee-Lee:2026} using a stabilized finite element method.
The domain of analysis, shown in \fref{fig:glacier-mesh} and meshed with the Polylla
algorithm~\cite{Salinas-Hitschfeld-Ortiz-Si:2022}, was obtained
from~\cite{Lee-Lee:2026} with the curved that defines the bed surface digitized.
The thickness of the ice grows from about $20$~m at both
ends of the transect to about $66$~m at its deepest point. The ice obeys to the
Glen--Nye constitutive model \eref{eqn:glen} with $n=3$. Lee and Lee~\cite{Lee-Lee:2026}
write the effective viscosity as $\eta=\tfrac12 A^{-1/n}\dot\gamma^{(1-n)/n}$ with
$\dot\gamma=\sqrt{2\,\bsym{\varepsilon}:\bsym{\varepsilon}}$, which coincides
with \eref{eqn:glen} for $B=A^{-1/n}\,4^{(1-n)/(2n)}$. The flow-rate factor is
$A=A_0\exp[-Q/(RT)]$, with $A_0=3.985\times10^{-13}$~Pa$^{-3}$\,s$^{-1}$,
$Q=60$~kJ/mol, $R=8.314$~J/(mol\,K) and temperature $T=-10^\circ$C, which gives
$B\approx0.253$~MPa\,a$^{1/3}$. The ice density is $918$~kg/m$^3$. The ice is frozen
to the bed, where $\mathbf v=\mathbf 0$, and the ice surface is traction free.

The two ends of the transect have a thickness $H=20$~m and are idealized as sections
in which the ice moves only perpendicular to them (the tangential velocity is zero)
and the normal traction on these ends is $\vm{t}=-p\,\vm{n}$, with the lithostatic
pressure $p = \rho g\,\bigl(z_{\text{top}}-z\bigr)$, where $\vm{n}$ is the
outward unit normal, $z_{\text{top}}$ is the elevation of the end surface corner,
and $z$ is the elevation of a point on the end. The weight of the ice is applied as
a body force $\rho g\,(0,-1)$. The units are meter, megapascal and
year.

The polygonal mesh used by the NVEM in this example comprises 2424 polygons and
7543 nodes, while the reference FEM Q9 $B$-bar mesh consists of $120\times 15$ elements
and 7471 nodes, ensuring that both meshes lead to systems of similar size for a
fair comparison

\begin{figure}[!bth]
\centering
\subfigure[NVEM]
{\includegraphics[width=0.77\linewidth]{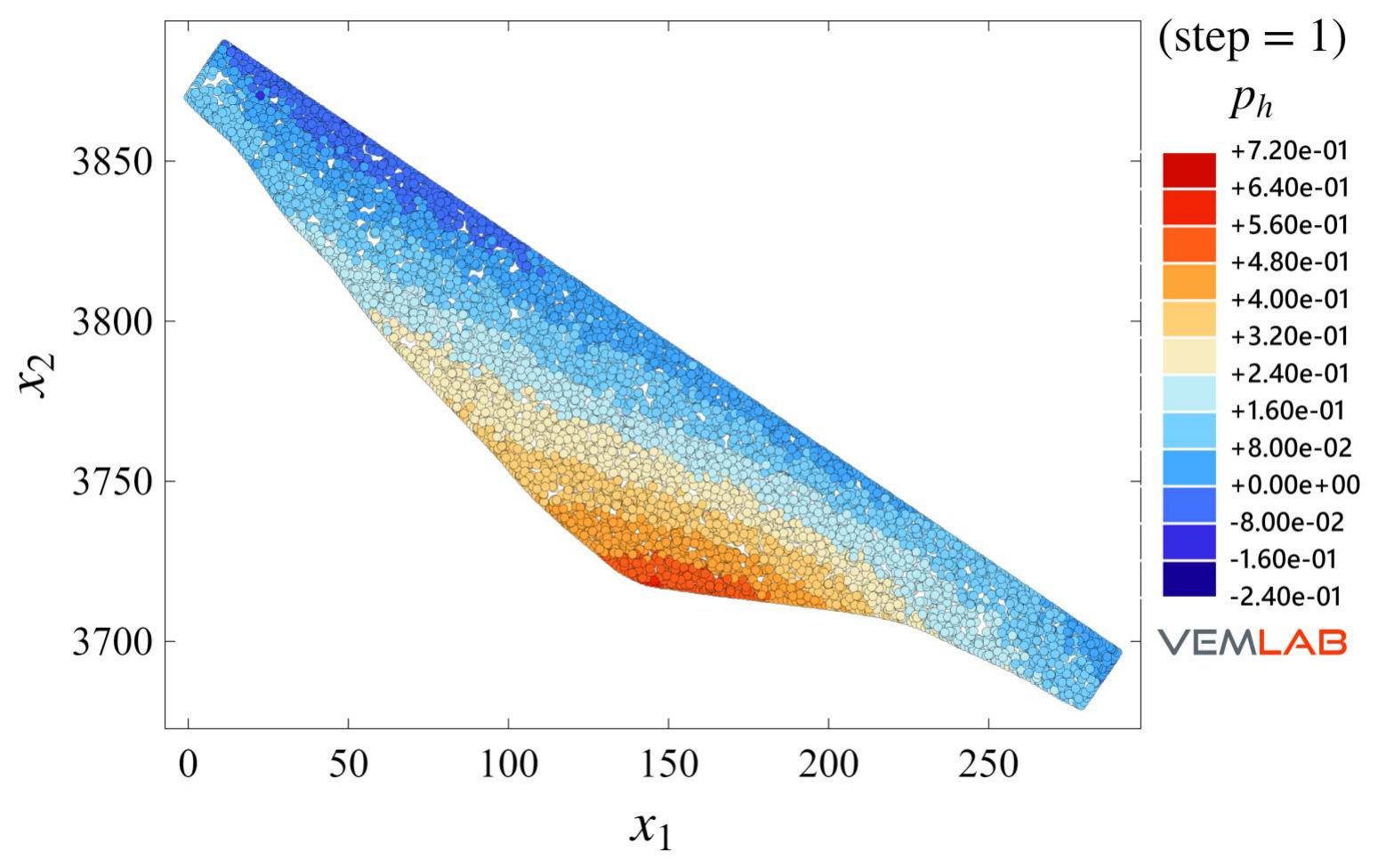}}
\subfigure[FEM Q9 $B$-bar]
{\includegraphics[width=0.77\linewidth]{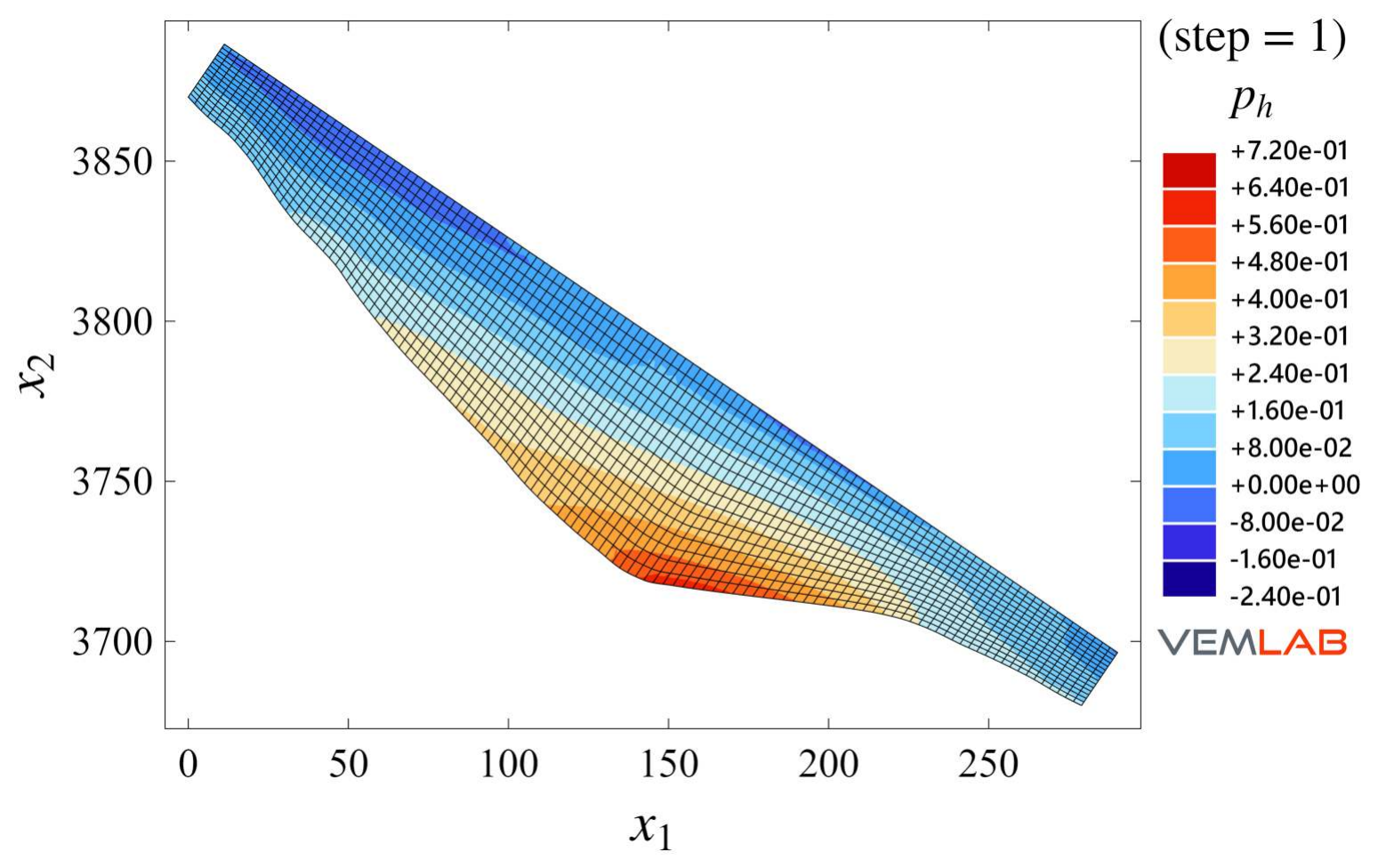}}
\caption{Pressure field $p_h$ (MPa) for the frozen-bed glacier.}
\label{fig:glacier-pressure}
\end{figure}

The two discretizations produce the same flow pattern and pressure field.
The pressure, depicted in \fref{fig:glacier-pressure}, increases with depth, as does
the lithostatic pressure, reaching about $0.7$~MPa at the deepest point. Both methods
deliver a smooth pressure field that is distributed quite similarly across the domain.

\begin{figure}[!bth]
\centering
\subfigure[NVEM]
{\includegraphics[width=0.77\linewidth]{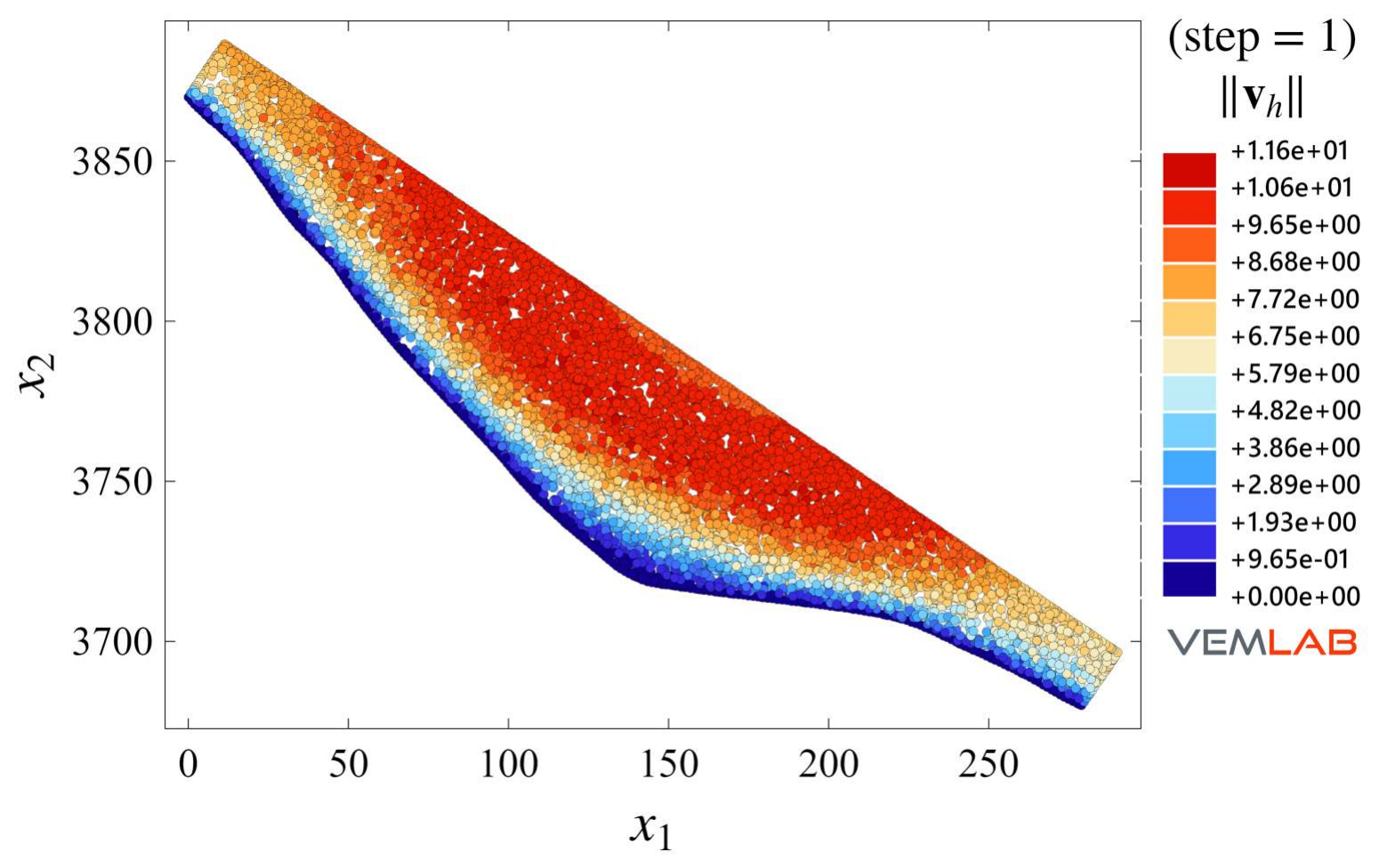}}
\subfigure[FEM Q9 $B$-bar]
{\includegraphics[width=0.77\linewidth]{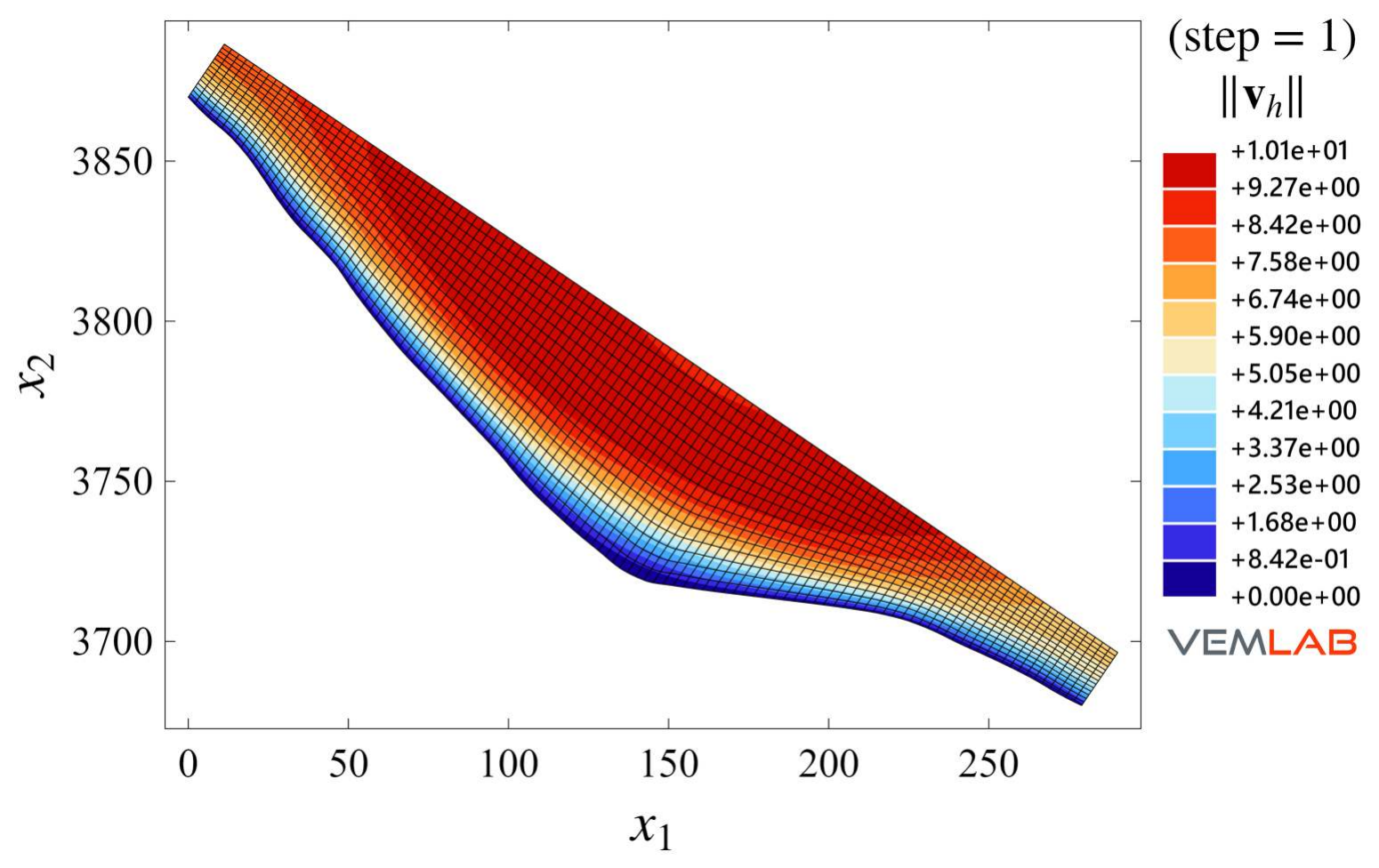}}
\caption{Velocity magnitude $\|\mathbf v_h\|$ (m/a) for the frozen-bed glacier.}
\label{fig:glacier-velocity}
\end{figure}

\fref{fig:glacier-velocity} presents the velocity field. We observe that the
ice is stationary at the bed, and that the total velocity grows toward the surface
through a shear layer that is concentrated near the bed. The maximum velocity reached
is about $11.6$~m/a for the NVEM and $10.1$~m/a for the FEM Q9 $B$-bar and occurs
at a distance of about $100$--$115$~m along the transect, after the slope of the
bed start to change. Lee and Lee~\cite{Lee-Lee:2026} report velocities that follow
the same pattern we obtain, but we have not been able to reproduce their reported maximum
velocity ($23.5$~m/a). This difference does not stem from our implementation of
the flow law. In fact, for a uniform slab of thickness $h$ on the same slope, with
the viscosity model and flow-rate factor of Lee and Lee, the surface velocity
is $2A(\rho g\sin\alpha)^3h^4$, where $\alpha=34.2^\circ$ is the transect descending
angle measured from the horizontal. In our code, the surface velocity is reproduced
to four digits ($0.6444$~m/a for $h=20$~m). We also repeated this computation using
the FEM Q9 $B$-bar element for other exponents $n$, adjusting $B$ in each case so that
the maximum surface velocity for $H=20$~m equals $23.5$~m/a. We then compared the velocities
for $H=1$, $10$ and $30$~m with those of Lee and Lee (approximately $8$, $13.5$ and $42$~m/a,
as they read from their figures and text). For $n=2$ we obtain $8.4$, $13.8$ and $40.4$~m/a,
whereas $n=3$ gives $5.6$, $10.9$ and $52.0$~m/a. The dependence of their velocities
on the thickness is therefore closer to that of an effective exponent of $2$ than of $3$.
We do not know the reason for this behavior, and we have not identified its cause
(it could lie in the flow law as implemented in their code, in the geometry, or in the
boundary conditions at the ends of the transect).

\subsection{Assessment of the nonlinear solvers}
\label{sec:solver-comparison}

We conclude the numerical examples section by assessing the seven solvers detailed
in \tref{tab:solvers-compared} across the previously introduced extrusion, lid-driven cavity,
and glacier benchmarks. In \tref{tab:solvers-compared}, the Illinois
method~\cite{Dowell-Jarratt:1971} and backtracking~\cite{Goldstein:1965,Armijo:1966}
represent two step-control/line-search strategies. All simulations are performed using a single
load step, and total iterations are recorded upon reaching convergence.

\begin{table}[!t]
\centering
\caption{Solvers considered in the solver assessment.}
\label{tab:solvers-compared}
\begin{tabular}{lll}
\toprule
Solver & Algorithm~\ref{alg:hybrid-picard-nr} with & Step-control/Line-search \\
\midrule
Newton                  & Newton stage only & none ($\tau = 1$) \\
Newton + Illinois       & Newton stage only & Illinois (regula falsi)\\
Newton + backtracking   & Newton stage only & backtracking on $\|\mathbf R_f\|$ \\
Picard                  & $f_{\mathrm{NR}} = 0$ (Picard stage only) & -- \\
Hybrid                  & $f_{\mathrm{NR}} = 10^{-2}/\mathrm{tol}_R$  & none ($\tau = 1$) \\
Hybrid + Illinois       & $f_{\mathrm{NR}} = 10^{-2}/\mathrm{tol}_R$  & Illinois (regula falsi)\\
Hybrid + backtracking   & $f_{\mathrm{NR}} = 10^{-2}/\mathrm{tol}_R$  & backtracking on $\|\mathbf R_f\|$\\
\bottomrule
\end{tabular}
\end{table}

\tref{tab:solver-comparison} summarizes the performance of each solver across the three
benchmark problems. For each problem, the two discretization methods (NVEM and the
reference FEM Q9 $B$-bar) are evaluated using all seven solvers, resulting in 42 distinct
simulations. All runs are executed sequentially on the same machine, and the reported CPU
timings represent the average of three independent runs. The results in \tref{tab:solver-comparison}
demonstrate that only the hybrid solvers achieve consistent, reliable convergence across all cases.
The standard Newton method failed to converge in every benchmark, confirming --- in agreement with
existing literature --- that it is unsuitable for strongly non-Newtonian fluid flows.
With only one exception (extrusion with NVEM using Newton with backtracking),
incorporating line-search/step-control strategies successfully restored convergence to the Newton
method; however, their computational times remain significantly higher than those of the hybrid
solvers. While Picard iteration alone is generally robust for non-Newtonian fluids --- failing only
in the NVEM extrusion case --- its linear convergence rate leads to uncompetitive execution times.
Within the NVEM framework, the hybrid solver combined with backtracking emerges as the top
performer in both iteration count and CPU time, closely followed by the hybrid solver with the
Illinois method. Nevertheless, the baseline hybrid solver without step control performs nearly
as well and remains a viable, simpler alternative.

\begin{table}[!t]
\centering
\caption{Assessment of the nonlinear solvers: number of iterations, running time $t$
in seconds, and time ratio $t/t_{\min}$, where $t_{\min}$ is the shortest running time
among the solvers on the same mesh (the fastest solver has ratio $1.00$ and is shown in bold).
$^{\dagger}$The solver did not converge.}
\label{tab:solver-comparison}
\footnotesize
\begin{tabular}{llrrr}
\toprule
Mesh & Solver & Iterations & $t$ (s) & $t/t_{\min}$ \\
\midrule
\multicolumn{5}{l}{\textit{Extrusion}} \\
\multirow{7}{*}{NVEM, 12\,960 polygons} & Newton & $100^{\dagger}$ & 201 & 7.65 \\
 & Newton + Illinois & 34 & 75.5 & 2.87 \\
 & Newton + backtracking & $100^{\dagger}$ & 247 & 9.39 \\
 & Picard & $100^{\dagger}$ & 65.9 & 2.51 \\
 & Hybrid & 38 & 37.1 & 1.41 \\
 & Hybrid + Illinois & 31 & 32.4 & 1.23 \\
 & Hybrid + backtracking & \textbf{20} & \textbf{26.3} & \textbf{1.00} \\
\addlinespace
\multirow{7}{*}{Q9 B-bar, $80\times80$} & Newton & $100^{\dagger}$ & 60.6 & 7.35 \\
 & Newton + Illinois & 16 & 11.8 & 1.43 \\
 & Newton + backtracking & 21 & 16.2 & 1.97 \\
 & Picard & 65 & 18.0 & 2.18 \\
 & Hybrid & \textbf{22} & \textbf{8.2} & \textbf{1.00} \\
 & Hybrid + Illinois & 22 & 8.6 & 1.05 \\
 & Hybrid + backtracking & 22 & 8.5 & 1.03 \\
\midrule
\multicolumn{5}{l}{\textit{Lid-driven cavity}} \\
\multirow{7}{*}{NVEM, 8464 distorted polygons} & Newton & $100^{\dagger}$ & 106 & 6.95 \\
 & Newton + Illinois & 53 & 63.2 & 4.14 \\
 & Newton + backtracking & 42 & 53.6 & 3.51 \\
 & Picard & 56 & 23.6 & 1.55 \\
 & Hybrid & 47 & 27.7 & 1.82 \\
 & Hybrid + Illinois & 39 & 27.5 & 1.80 \\
 & Hybrid + backtracking & \textbf{22} & \textbf{15.3} & \textbf{1.00} \\
\addlinespace
\multirow{7}{*}{Q9 B-bar, $64\times64$} & Newton & $100^{\dagger}$ & 34.0 & 6.00 \\
 & Newton + Illinois & 27 & 11.6 & 2.04 \\
 & Newton + backtracking & $100^{\dagger}$ & 71.6 & 12.62 \\
 & Picard & 58 & 9.1 & 1.61 \\
 & Hybrid & \textbf{29} & \textbf{5.7} & \textbf{1.00} \\
 & Hybrid + Illinois & 29 & 5.7 & 1.00 \\
 & Hybrid + backtracking & 29 & 5.7 & 1.01 \\
\midrule
\multicolumn{5}{l}{\textit{Glacier over a frozen bed}} \\
\multirow{7}{*}{NVEM, 2424 Polylla polygons} & Newton & $300^{\dagger}$ & 159 & 11.03 \\
 & Newton + Illinois & 48 & 33.0 & 2.30 \\
 & Newton + backtracking & 87 & 74.8 & 5.21 \\
 & Picard & 53 & 19.1 & 1.33 \\
 & Hybrid & 32 & 15.6 & 1.08 \\
 & Hybrid + Illinois & 25 & 15.2 & 1.06 \\
 & Hybrid + backtracking & \textbf{24} & \textbf{14.4} & \textbf{1.00} \\
\addlinespace
\multirow{7}{*}{Q9 B-bar, $120\times15$} & Newton & $300^{\dagger}$ & 35.4 & 16.87 \\
 & Newton + Illinois & \textbf{12} & \textbf{2.1} & \textbf{1.00} \\
 & Newton + backtracking & 16 & 2.6 & 1.25 \\
 & Picard & 28 & 2.6 & 1.22 \\
 & Hybrid & 22 & 2.7 & 1.29 \\
 & Hybrid + Illinois & 17 & 2.2 & 1.04 \\
 & Hybrid + backtracking & 19 & 2.4 & 1.16 \\
\bottomrule
\end{tabular}
\end{table}

\begin{figure}[!bth]
\centering
\subfigure[Newton (not converged)]
{\includegraphics[width=0.32\linewidth]{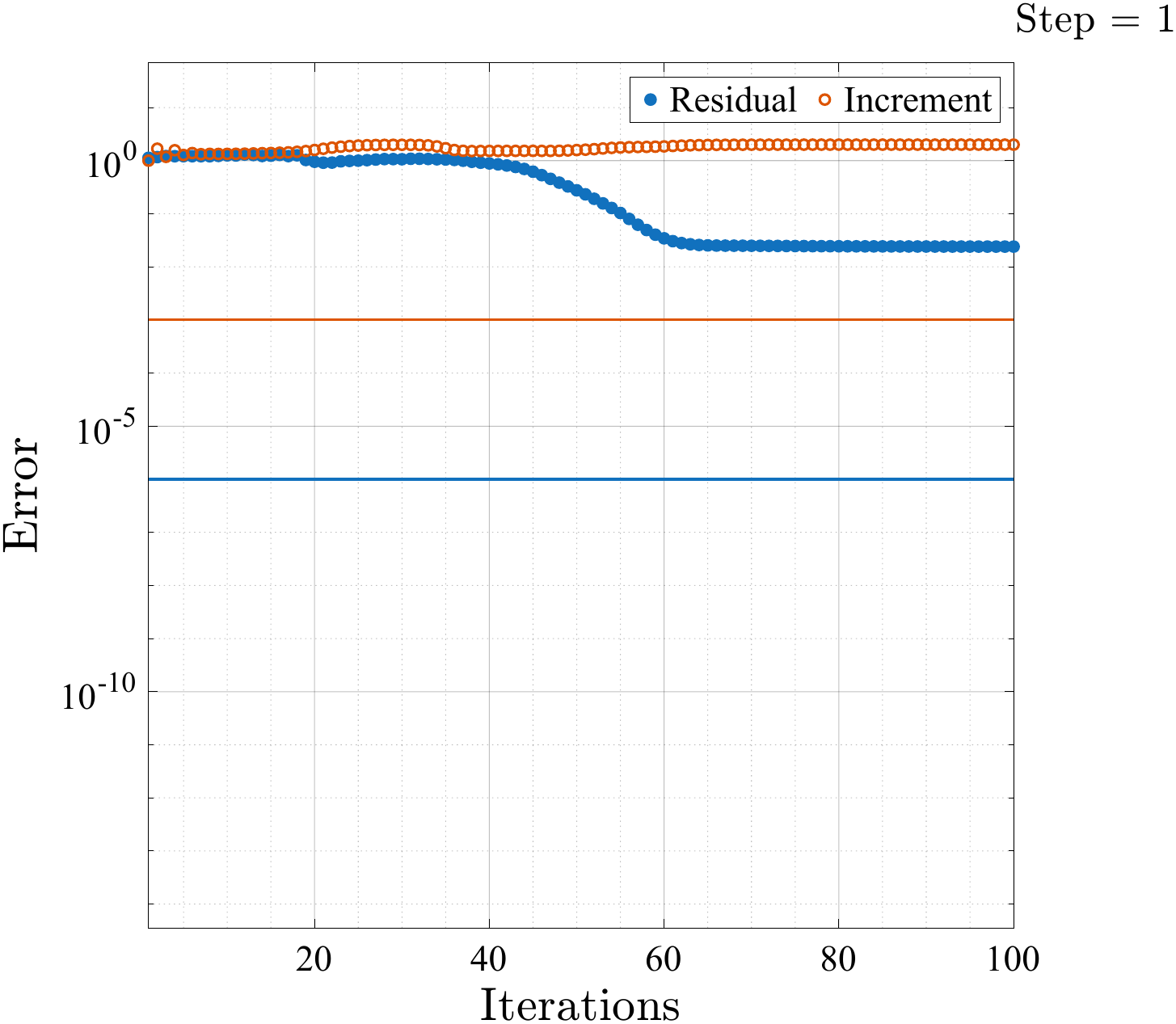}}
\subfigure[Newton + Illinois (53 iterations)]
{\includegraphics[width=0.32\linewidth]{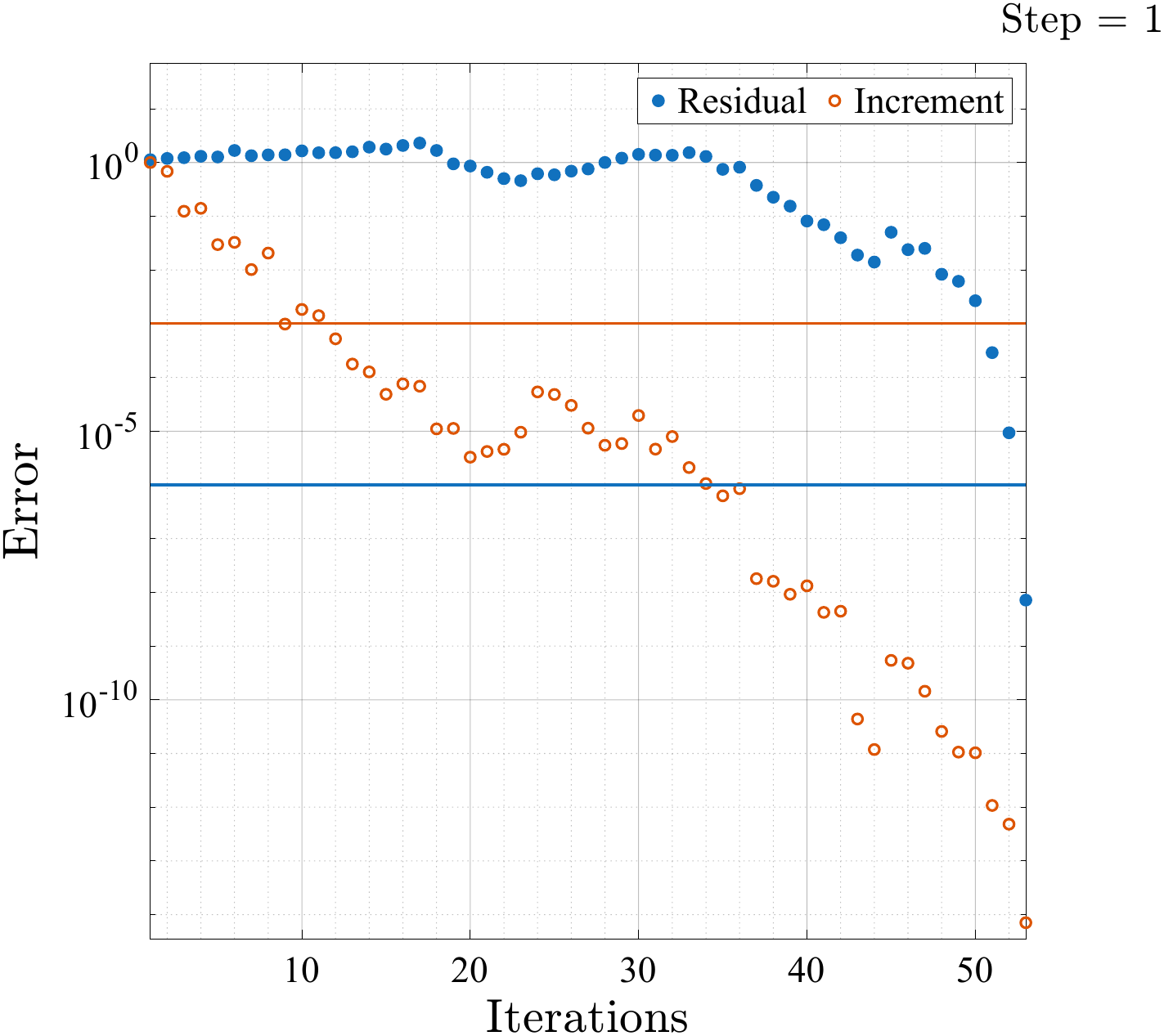}}
\subfigure[Newton + backtracking (42 iterations)]
{\includegraphics[width=0.32\linewidth]{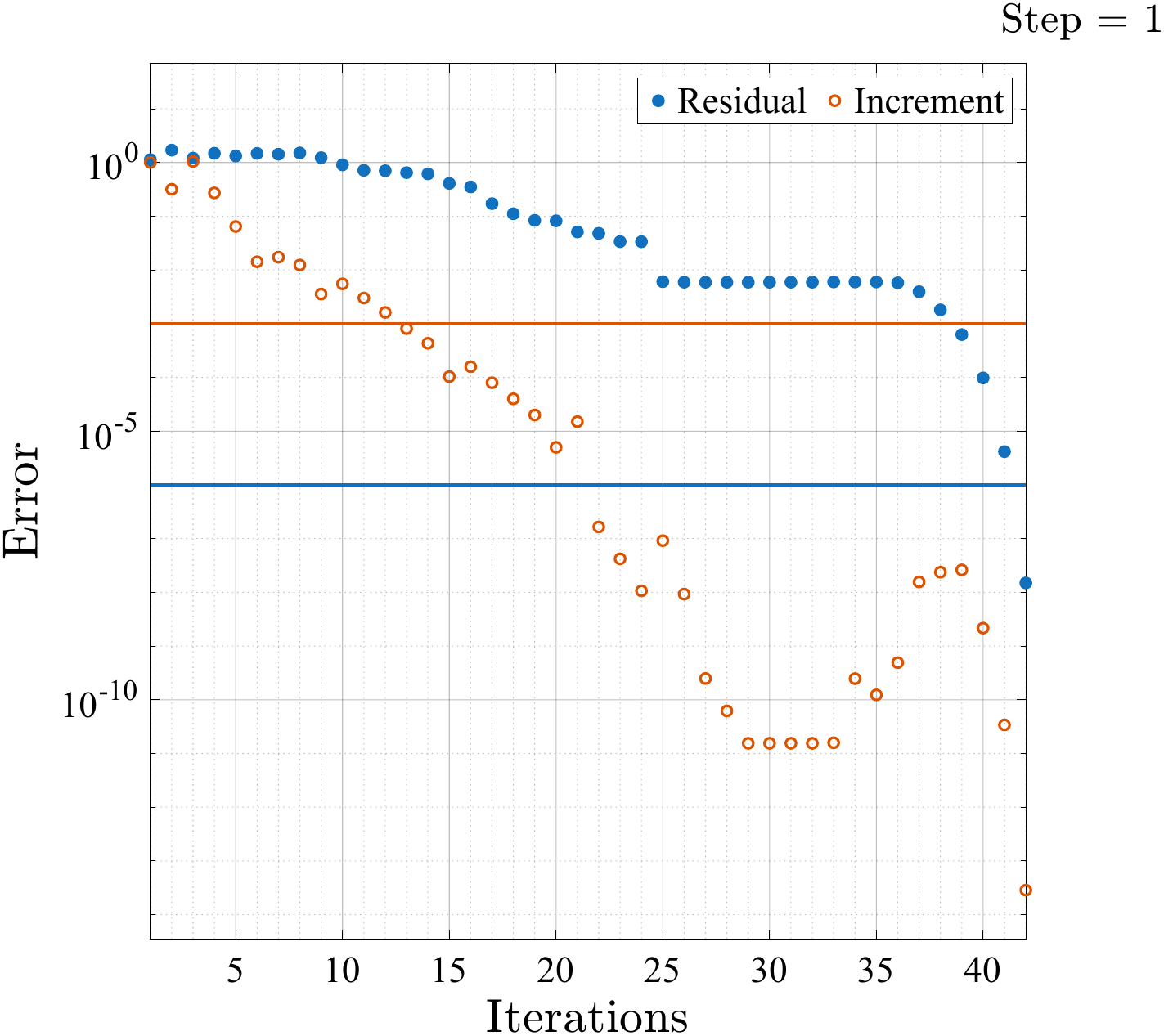}}

\subfigure[Picard (56 iterations)]
{\includegraphics[width=0.32\linewidth]{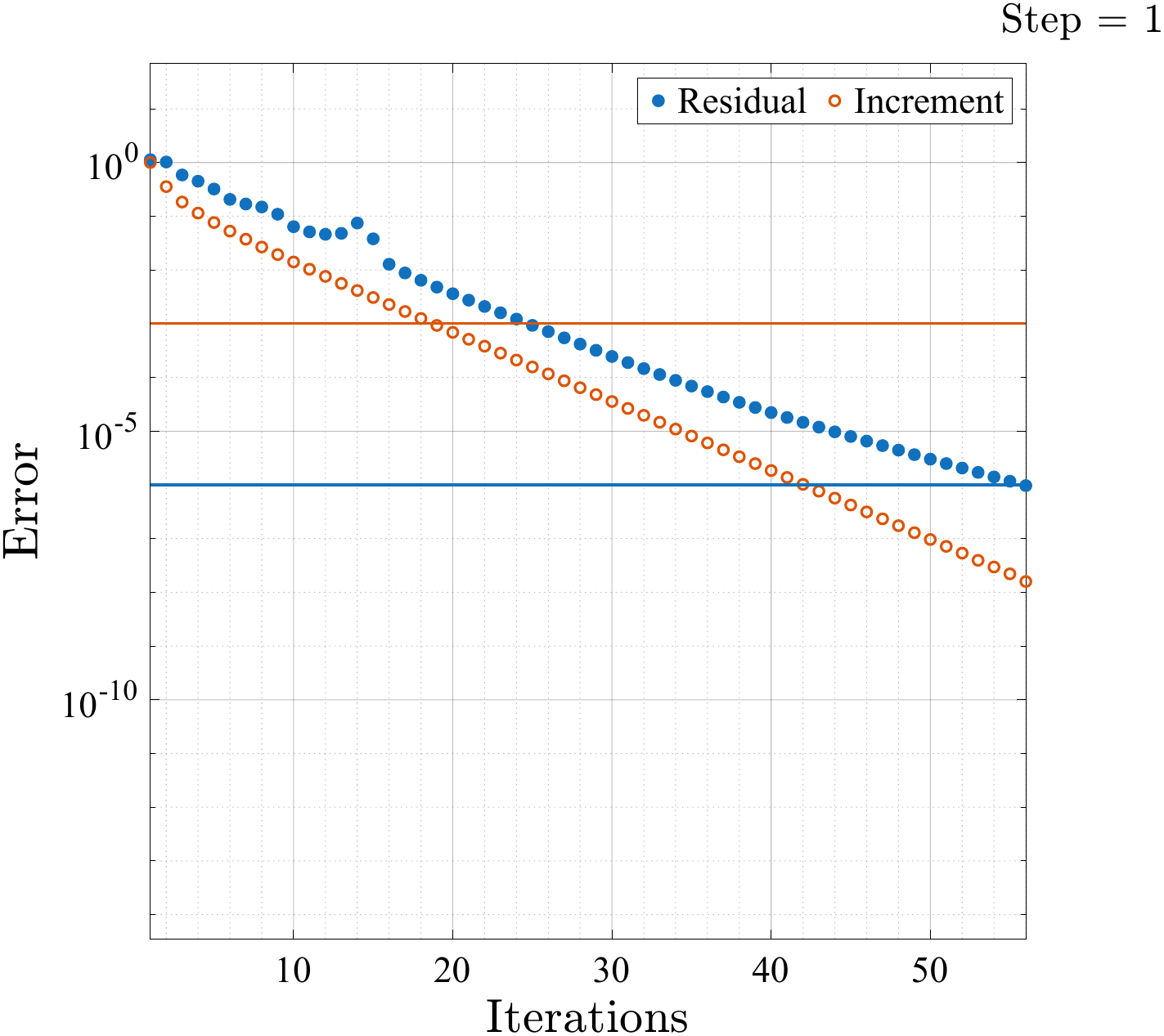}}
\subfigure[Hybrid (47 iterations)]
{\includegraphics[width=0.32\linewidth]{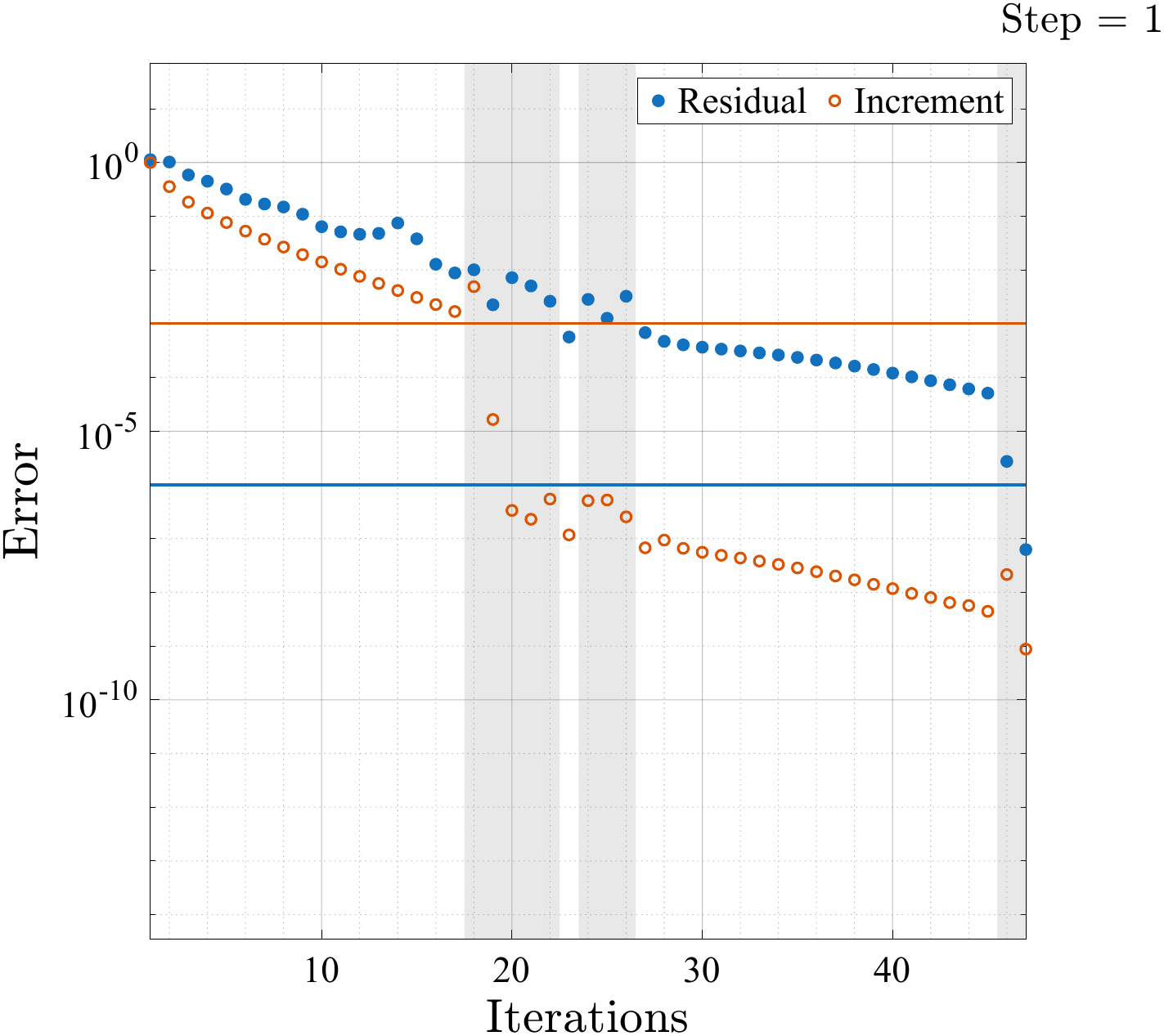}}
\subfigure[Hybrid + Illinois (39 iterations)]
{\includegraphics[width=0.32\linewidth]{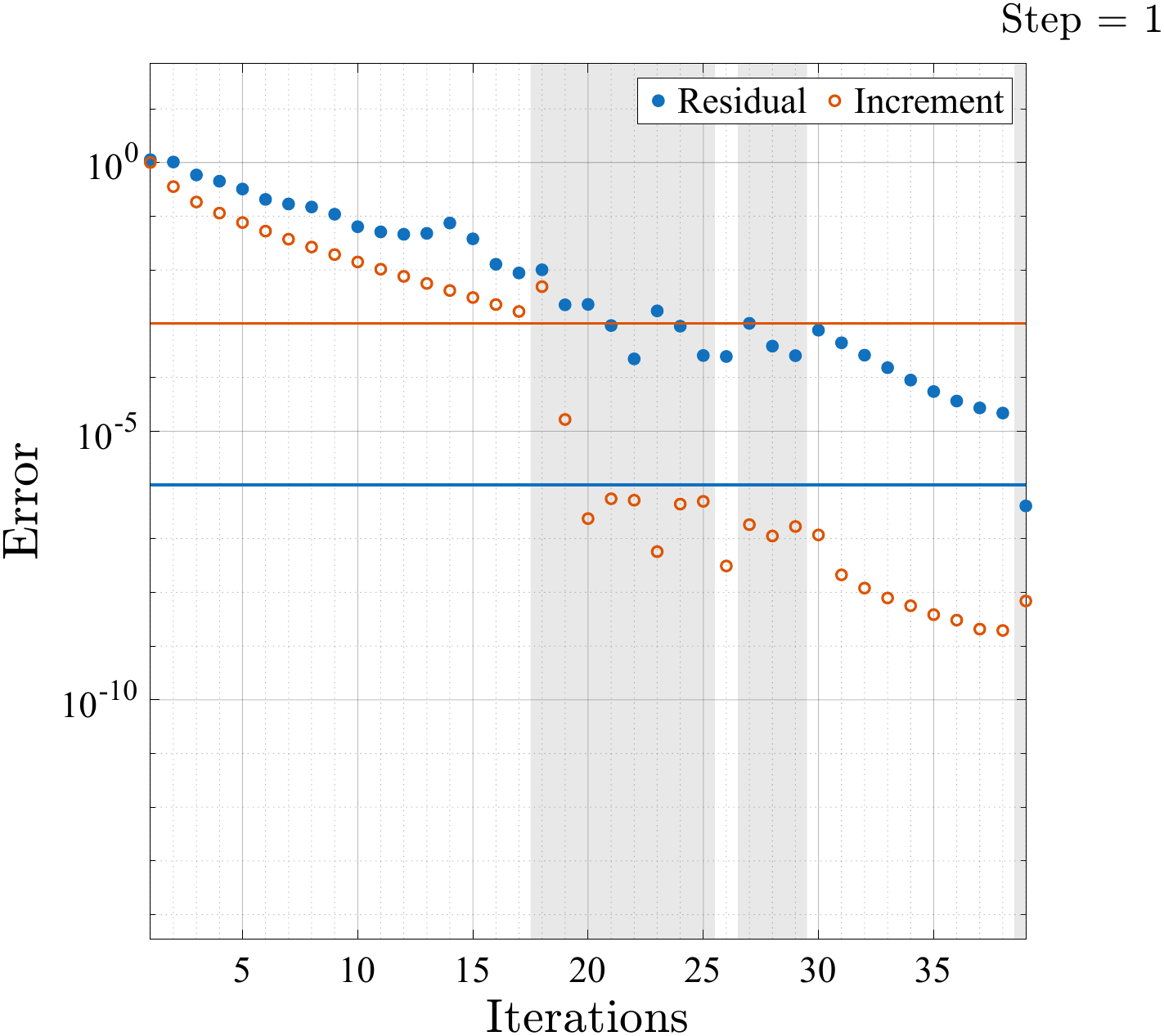}}

\subfigure[Hybrid + backtracking (22 iterations)]
{\includegraphics[width=0.32\linewidth]{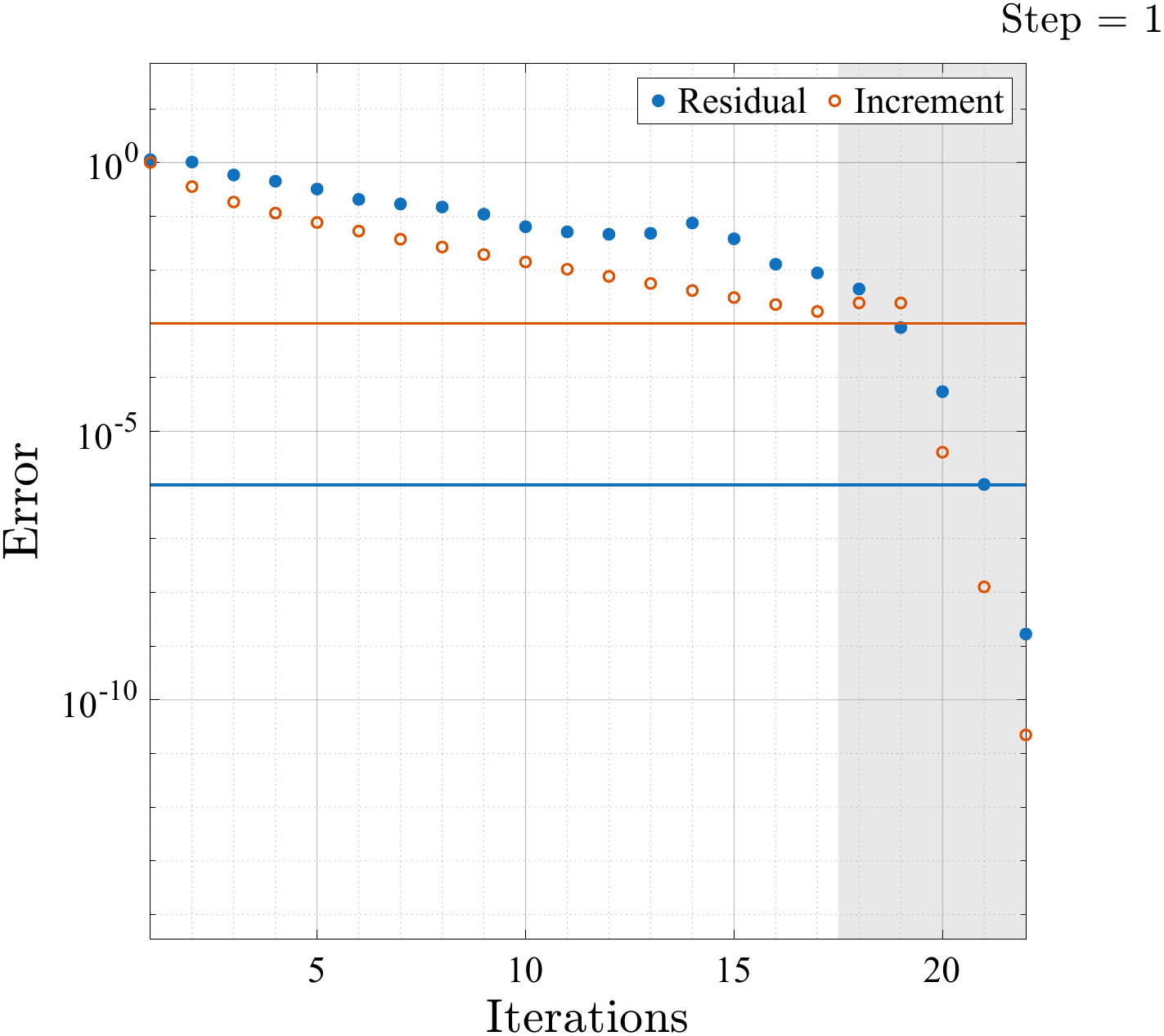}}
\caption{Error versus iterations history for the lid-driven cavity solved with the NVEM on the mesh of 8464 distorted polygons.
         The seven solvers of \tref{tab:solvers-compared} are reported. The horizontal lines are the tolerances
         $\mathrm{tol}_R=10^{-6}$ and $\mathrm{tol}_U=10^{-3}$. In the hybrid solvers, the shaded regions mark
          the Newton iterations; the remaining ones are Picard iterations.}
\label{fig:distorted-convergence}
\end{figure}

\fref{fig:distorted-convergence} illustrates the convergence history (error versus iteration count)
for the lid-driven cavity problem solved via NVEM on the distorted polygonal mesh, corresponding
to the first row of the lid-driven cavity entries in \tref{tab:solver-comparison}. In
\fref{fig:distorted-convergence}, the shaded regions denote Newton stages, whereas the unshaded
regions correspond to Picard stages. As shown, the baseline hybrid solver
(\fref{fig:distorted-convergence}(e)) requires three Picard-to-Newton switches to converge in
47 iterations, while the hybrid solver with the Illinois method (\fref{fig:distorted-convergence}(f))
requires the same number of switches to converge in 39 iterations. In contrast, the hybrid solver
with backtracking (\fref{fig:distorted-convergence}(g)) requires only a single Picard-to-Newton
switch and converges in 22 iterations.

\section{Summary and conclusions}
\label{sec:conclusions}

In this paper, we developed a node-based uniform strain virtual element method (NVEM)
for incompressible non-Newtonian Stokes flows. The proposed formulation offers three key
advantages: (i) geometric flexibility through the use of general polygonal meshes, including
highly irregular and distorted elements; (ii) a fully node-centered discretization in which
projection and stabilization operators are constructed over nodal patches, confining all
nonlinear constitutive evaluations to the mesh nodes; and (iii) a locking-free, purely
velocity-based formulation in the incompressible limit, with the pressure field recovered
directly via the penalty constraint. Achieving these features required several essential
ingredients: an analytically derived consistent tangent operator accommodating the Glen--Nye,
Norton--Hoff, and Carreau rheological models; a $D$-recipe stabilization built from the
viscous part of the constitutive matrix—along with its exact tangent contribution—specifically
tailored to prevent volumetric locking; and a unified nonlinear solver capable of switching
automatically between Picard and Newton iterations.

Numerical benchmarks confirm that the NVEM attains optimal convergence rates for smooth
solutions on both quadrilateral and general polygonal meshes. Across strongly shear-thinning
problems, the method produces velocity and pressure fields in close agreement with those of
the reference FEM Q9 $B$-bar element, while maintaining smooth pressure distributions even
on distorted meshes and near singular points where the reference element exhibits spurious
oscillations. Furthermore, solver assessments demonstrate that while standard Newton iterations
fail to converge across all benchmarks, the hybrid Picard--Newton scheme equipped with
backtracking achieves convergence in every case with the lowest iteration count and CPU time.
Collectively, these results establish the NVEM as an accurate and robust framework for
generalized Stokes flows of practical engineering and geophysical interest, ranging
from metal forming to glacier dynamics.

\backmatter

\bibliography{References}

\end{document}